\documentclass[a4paper]{amsart}
\usepackage{amsmath,amsthm,amssymb,latexsym,epic,comment,mathrsfs}
\usepackage{graphicx,enumerate,xcolor,color}
\newcommand{\mmax}{\mathbf{m}}
\newcommand{\env}{\mathrm{en}}
\usepackage[all,2cell]{xy}
\xyoption{2cell}
\usepackage{tikz-cd}
\theoremstyle{plain}
\newtheorem{thm}{Theorem}
\newtheorem*{thm*}{Theorem}
\newtheorem{thmA}{Theorem}

\newtheorem{thmB}{Theorem}

\newtheorem{thmC}{Theorem}

\newtheorem{lem}[thm]{Lemma}
\newtheorem{prop}[thm]{Proposition}
\newtheorem{cor}[thm]{Corollary}
\theoremstyle{definition}
\newtheorem{df}[thm]{Definition}
\theoremstyle{remark}
\newtheorem{rem}[thm]{Remark}
\newtheorem{ex}[thm]{Example}

\newcommand{\tto}{\twoheadrightarrow}

\newcommand{\Hom}{\operatorname{Hom}}

\usepackage[unicode,bookmarks=false]{hyperref}
\newcommand{\mc}{\mathcal}
\newcommand{\mf}{\mathfrak}
\newcommand{\C}{\mathbb C}

\newcommand{\oa}{{\bar 0}}
\newcommand{\ob}{{\bar 1}}

\newcommand{\g}{\mathfrak{g}}
\newcommand{\tg}{\widetilde{\mathfrak{g}}}
\newcommand{\tn}{\widetilde{\mathfrak{n}}}
\newcommand{\tp}{\widetilde{\mathfrak{p}}}
\newcommand{\tu}{\widetilde{\mathfrak{u}}}
\newcommand{\tm}{\widetilde{\mathfrak{m}}}
\newcommand{\tO}{\widetilde{\mathcal{O}}}
\newcommand{\tN}{\widetilde{\mathcal{N}}}

\def\la{\lambda}

\def\ov{\overline}
\newcommand{\ch}{\mathrm{ch}}
\newcommand{\h}{\mathfrak{h}}
\newcommand{\N}{\mathbb{Z}_{\geq 0}}
\newcommand{\Z}{{\mathbb Z}}

\def\mod{\operatorname{-mod}\nolimits}
\def\Mod{\operatorname{-Mod}\nolimits}
\newcommand{\sMod}{\operatorname{-sMod}\nolimits}
\newcommand{\rMod}{\mathrm{Mod}\text{-}}
\newcommand{\rsMod}{\mathrm{sMod}\text{-}}

\def\Hom{\operatorname{Hom}\nolimits}
\def\End{\operatorname{End}\nolimits}
\def\Res{\operatorname{Res}\nolimits}
\def\Ind{\operatorname{Ind}\nolimits}
\def\Ext{\operatorname{Ext}\nolimits}

\def\id{\operatorname{id}\nolimits}

\def\Spin{\operatorname{Spin}\nolimits}

\def\gr{\operatorname{gr}}

\def\ep{\epsilon}

\newcommand{\ad}{\mathrm{ad}}

\newcommand{\fl}{\mathfrak{l}}
\newcommand{\fv}{\mathfrak{v}}
\newcommand{\fp}{\mathfrak{p}}
\newcommand{\fu}{\mathfrak{u}}

\newcommand{\Coind}{\operatorname{Coind}}

\newcommand{\op}{{\text{op}}}

\begin{document}
\title[Whittaker categories and finite $W$-(super)algebras]{Some homological properties of Whittaker categories and finite $W$-(super)algebras}

\author[Chen]{Chih-Whi Chen} \address{Department of Mathematics, National Central University, Chung-Li 32054, Taiwan \\ National Center for Theoretical Sciences,
	Taipei 10617, Taiwan} \email{cwchen@math.ncu.edu.tw}
\author[Wang]{Yongjie Wang} \address{School of Mathematics, Hefei University of Technology, Hefei, Anhui, 230009, China} \email{wyjie@mail.ustc.edu.cn}

\begin{abstract}
 We study homological properties of the Whittaker category $\tN(\zeta)$ for a class of quasi-reductive Lie superalgebras $\tg$ and of the associated finite $W$-superalgebras, where $\zeta$ is a character of the nilradical associated with a fixed triangular decomposition of $\mathfrak g:=\tg_\oa$. When $\tg$ is a reductive Lie algebra or a basic classical Lie superalgebra and the Levi subalgebra of $\mathfrak g$ determined by $\zeta$ is a Levi subalgebra of $\tg$, we reduce the problem of determining
the linkage principle of the Whittaker category $\tN(\zeta)$ to the composition multiplicity problem for Verma modules in the corresponding BGG category.

Furthermore, for any nilpotent element $e\in\mathfrak g$, we construct a filtered free bimodule resolution of the finite $W$-algebra $U(\mathfrak g,e)$ associated with the pair $(\mathfrak g,e)$, providing an analogue of the classical Chevalley--Eilenberg resolution. We show that the global dimension of the finite $W$-algebra $U(\mathfrak g,e)$ and, when $\tg$ is a basic classical Lie superalgebra, the finitistic dimension of the finite $W$-superalgebra $U(\widetilde{\mathfrak g},e)$ both equal the dimension $\dim\mathfrak g^e$ of  the centralizer $\mathfrak g^e$ of $e$ in $\mathfrak g$. For $e$ principal in the Levi subalgebra determined by $\zeta$, we prove that the Whittaker category $\mathcal N(\zeta)$ of the even subalgebra $\mathfrak g$ embeds, via an equivalence of Losev, as an extension full subcategory of the category of $U(\mathfrak g,e)$-modules. Consequently, the global dimension of $\mathcal N(\zeta)$ and the finitistic dimension of the corresponding super Whittaker category $\widetilde{\mathcal N}(\zeta)$ both equal $\dim\mathfrak g^e$.
 
\end{abstract}

\maketitle



\vspace{5mm}
	\tableofcontents
\section{Introduction}

\subsection{Background}

Let $\g$ be a complex
reductive Lie algebra with a  triangular decomposition $\g = \mf n \oplus \mf h \oplus \mf n^-$ with Cartan subalgebra $\h$ and nilradicals $\mf n$ and $\mf n^-$. Associated with this datum, the {\em Whittaker modules} over $\g$ are the finitely generated $\g$-modules on which both $Z(\g)$ 
and $U(\mf n)$ act locally finitely. The study of Whittaker modules was pioneered by Kostant
in his seminal work \cite{Ko78} and subsequently developed
in a more general framework by McDowell \cite{Mc85}
and Mili{\v{c}}i{\'c}--Soergel \cite{MS97}. The category $\mc N$ of Whittaker modules  decomposes as
\[
\mc N = \bigoplus_{\zeta \in \ch\mf n} \mc N(\zeta),
\]
where $\ch\mf n$ denotes the
space of characters of $\mf n$ and $\mc N(\zeta)$ consists of modules on which
$x-\zeta(x)$ acts locally nilpotently for every $x\in\mf n$. Two special cases admit familiar descriptions.   The category $\mc N(0)$ is the thick version of the
Bernstein--Gelfand--Gelfand (BGG) category $\mc O$
\cite{BGG76}.
For non-singular $\zeta$,  the category 
  $\mc N(\zeta)$ is equivalent to  the category of finite-dimensional $Z(\g)$-modules \cite{Ko78}. 
 
 Of particular importance are the \emph{standard Whittaker
modules} $M(\lambda,\zeta)$, where
$(\lambda,\zeta)\in\mf h^\ast\times\ch\mf n$.
These modules recover Kostant's simple Whittaker modules
\cite{Ko78} when $\zeta$ is
non-singular, that is, when $\zeta$ does not vanish
on any simple root vector.
In general, the standard Whittaker modules
$M(\lambda,\zeta)$ are parabolically induced from
Kostant's simple Whittaker modules over the
maximal Levi subalgebra $\mf l_\zeta\subseteq\g$
for which the restriction of $\zeta$ to
$\mf n\cap\mf l_\zeta$ is non-singular.
In particular, they reduce to the usual Verma modules
when $\zeta=0$. Each $M(\lambda,\zeta)$ has a unique simple quotient,
denoted by $L(\lambda,\zeta)$, and these quotients
exhaust the simple Whittaker modules in $\mc N(\zeta)$, up to isomorphism, as $\la$ ranges over $\h^\ast$.  
In  \cite{B97}, Backelin reduced the computation of composition
multiplicities of standard Whittaker modules to that of
Verma modules in category $\mc O$.
Therefore, these multiplicities can be computed in terms of Kazhdan--Lusztig polynomials
for arbitrary weights, which extends the earlier work of
Mili{\v{c}}i{\'c}--Soergel \cite{MS97} for integral weights.

In recent years, an analogous framework has been developed for finite-dimensional quasi-reductive Lie superalgebras $\tg = \tg_\oa \oplus \tg_\ob$; see, e.g., \cite{BCW14, C21, C21b, CC22, CC23_2, CCM23, CCS25} and references therein. Given a triangular decomposition $\tg = \tn \oplus \mf h \oplus \tn^-$ extending that of the even reductive subalgebra $\g := \tg_\oa$, each character $\zeta : \mf n \to \C$ of the even nilradical $\mf n := \tn_\oa$ defines the super analogue of the McDowell--Mili{\v{c}}i{\'c}--Soergel Whittaker category $\tN(\zeta)$ of $\tg$-modules. This category has proven to be a rich source of connections between Lie superalgebra representations, quantum symmetric pairs \cite{CC22}, categorification \cite{CCM23}, and finite $W$-superalgebras \cite{CC25, CC23_2, CW25}.

In the present paper, we study the block decompositions and
homological dimensions of these Whittaker categories. For semisimple Lie algebras, Coulembier and Mazorchuk
\cite{CM15} initiated a study of the homological properties of Whittaker categories.
They proved that the full category $\mc N$ is extension full
in the category of $\g$-modules and has global dimension $\dim\g$.
While the composition multiplicities of standard Whittaker
modules are by now well understood in various settings,
the homological properties of the individual categories
$\mc N(\zeta)$ and their super analogues $\tN(\zeta)$
require further investigation.  These categories do not, in general, have enough projective or
injective objects. Following the approach of \cite{CM15}, we work with Yoneda
extension groups and compare them with extensions in larger
module categories. Moreover, the \emph{global dimension} of $\tN(\zeta)$ can be infinite  in the super
setting. Therefore, we consider the \emph{finitistic
dimension}, defined as the supremum
of the projective dimensions of objects having finite
projective dimension, as in the work of the first author
and Mazorchuk \cite{CM23}.
We refer to Section~\ref{subsec::hom-dim} for the precise
definitions.

\subsection{Connections with finite $W$-algebras and finite $W$-superalgebras} \label{subsec::W-intro} 
For a reductive Lie algebra $\g$ and a nilpotent element $e \in [\g, \g]$, the finite $W$-algebra $U(\g, e)$ \cite{GG02, Ko78, Pr02} serves as a quantization of the Poisson structure on the Slodowy slice $\mc S = e + \g^f$, where $\{e,h,f\}\subset\g$ is an $\mf{sl}(2)$-triple containing $e$ and $\g^f$ denotes the centralizer of $f$ in $\g$. It generalizes the universal enveloping algebra $U(\g)=U(\g,0)$ and has been extensively studied due to its connections with other areas of mathematics and mathematical physics; see, e.g., \cite{BK08, BT93, Los10a, Los10b, RS99, SZ22, Wa11}. By Skryabin's equivalence \cite{Skr}, the category of $U(\g,e)$-modules is equivalent to the category $\g\operatorname{-Wmod}^\chi$ of generalized Whittaker $\g$-modules associated with the linear functional $\chi=(e|\_)$ on $\g$ defined by $e$ and a non-degenerate invariant bilinear form $(\_|\_)$; see Section~\ref{subsec::WUge}. Moreover, when $e$ is chosen as a regular nilpotent element in a Levi subalgebra $\mf l_\zeta \subseteq \g$, Losev \cite{Los12} established a categorical equivalence
\begin{align} \label{eq::Losev-intro}
&\mc N(\zeta) \simeq \mc O^{\rm fin}(\theta, e),
\end{align}
where $\mc O^{\rm fin}(\theta, e)$ is the full subcategory of finite-length modules in the thick version $\mc O(\theta, e)$ of the Brundan--Goodwin--Kleshchev (BGK) category of $U(\g, e)$-modules from \cite{BGK08}, defined with respect to an integral element $\theta$ of the center of $\mf l_\zeta$; see Section~\ref{subsec::setup-Phi}. Together with Backelin's theorem \cite{B97}, this equivalence gives
Kazhdan--Lusztig formulas for the composition multiplicities
of Verma modules over finite $W$-algebras of principal
Levi type; see also \cite[Theorems~4.1 and~4.3]{Los12}.

In this paper, for an associative superalgebra $A$,
we consider the category $A\Mod$ of ordinary $A$-modules
and the category $A\sMod$ of $\Z_2$-graded $A$-modules
with even morphisms. We denote the parity-change functor
by $\Pi$; see Section~\ref{subsec::rep-catO}
for these conventions.

In the super setting, let $\tg = \g \oplus \tg_\ob$ be a basic classical Lie superalgebra and $e \in \g$ be an even nilpotent element equipped with a good $\Z$-grading $\tg = \bigoplus_{k \in \Z} \tg(k)$. Two distinct families of finite $W$-superalgebras naturally emerge in the literature:
\begin{itemize}
\item The finite $W$-superalgebra 
$U(\tg,e)$ defined via Whittaker models  is a super analogue of the construction introduced
by Premet \cite{Pr02} for Lie algebras. It is defined using
a Lagrangian subspace of $\tg(-1)$; see also \cite{BBG13, PS16, SX20, ZS15, ZS17, Zh14}. A super analogue of Skryabin's equivalence
$U(\tg,e)\sMod \simeq \tg\operatorname{-Wmod}^\chi$ holds.
Moreover, for $\tg=\mf{gl}(m|n)$ or $\mf{osp}(m|2n)$ and $e$ principal nilpotent in a purely even Levi subalgebra of $\tg$, Cheng and Wang \cite[Theorem 6.11]{CW25}
extended Losev's equivalence \eqref{eq::Losev-intro}
to the super setting, obtaining
\begin{align}
&\tN(\zeta) \simeq \tO^{\rm fin}(\theta,e),
\label{eq::superLosev-intro}
\end{align} where $\tO^{\rm fin}(\theta,e)$ is the super analogue of $\mc O^{\rm fin}(\theta,e)$ for $U(\tg,e)$-modules; see Lemma~\ref{lem::super-Losev-finite-length}.
\item The finite $W$-superalgebra
$\mc W=\mc W_\fv$ defined via isotropic subspaces is a super analogue of the construction
introduced by Gan and Ginzburg \cite{GG02} for Lie algebras.
It is defined using an arbitrary isotropic subspace
$\fv\subseteq\tg(-1)$
\cite{CCS26b, DSK06, G24, GSS25, KRW03, KW04, Suh16}. For  $\fv = 0$, $\mc W$ is isomorphic to the Zhu algebra of the affine $W$-superalgebra obtained via quantum Hamiltonian reduction; see, e.g., \cite{DDDH06, DSK06, Zhu96}.  
\end{itemize}

Whereas these two constructions always yield isomorphic algebras for reductive Lie algebras (see \cite{DDDH06, GG02}), the recent work \cite{CCS26b} of the first author, Cheng, and Suh demonstrated that for basic classical Lie superalgebras their relationship is dictated by the parity of $r := \dim \tg(-1)$. Specifically, $U(\tg, e)$ and $\mc W$ are isomorphic when $r$ is even. When $r$ is odd, they are not isomorphic, and we have $U(\tg, e) \cong \mc W \otimes \mc C\ell(1)$, where $\mc C\ell(1)$ denotes the rank-one Clifford superalgebra.

\subsection{Description of main results}  Throughout, unless stated otherwise, $\tg$ is a reductive
Lie algebra, a basic classical Lie superalgebra $\mf{gl}(m|n)$, $\mf{osp}(m|2n)$, $D(2,1;\alpha)$, $G(3)$ or $F(4)$  from
\eqref{Kac::list1}, or a periplectic Lie superalgebra
$\mf{pe}(n)$. We retain the triangular decompositions
fixed above, with purely even Cartan subalgebra $\mf h$,
and write $\g:=\tg_\oa$.
For $\zeta\in\ch\mf n$, let $\tN(\zeta)$ and $\mc N(\zeta)$
denote the corresponding Whittaker categories for $\tg$
and $\g$, respectively.

\subsubsection{Block decomposition of $\tN(\zeta)$} \label{subsubsec::intro-blocks}
In this part, we assume that the Levi subalgebra $\mf l_\zeta \subseteq \g$ associated with $\zeta$ is a Levi subalgebra of $\tg$ in a parabolic decomposition $\tg = \tu^- \oplus \mf l_\zeta \oplus \tu$ compatible with $\tg = \tn^- \oplus \mf h \oplus \tn$; see Section~\ref{subsec::MMS} and \cite[Section 1.2]{CC22}. Let $W$ be the Weyl group of $\g$, and let
$W_\zeta\subseteq W$ be the Weyl group of $\mf l_\zeta$. The construction of the standard Whittaker modules and their simple tops then admits a natural super analogue over $\tg$. By abuse of notation, we still denote them by $M(\la, \zeta)$ and $L(\la, \zeta)$ in this paper.

Let $\sim$ be the minimal equivalence relation on $\mf h^\ast$ such that $\la \sim \mu$ whenever $[M(\la, \zeta) : L(\mu, \zeta)] \neq 0$. For $\la\in\mf h^\ast$, let $[\la]$ denote the $\sim$-equivalence class of $\la$. We denote by $\tN(\zeta)_{[\la]}$ and $\Pi\tN(\zeta)_{[\la]}$ the Serre subcategories of $\tN(\zeta)$ generated by $\{L(\mu, \zeta) \mid \mu \in [\la]\}$ and $\{\Pi L(\mu, \zeta) \mid \mu \in [\la]\}$, respectively.
The following is our first main result, which will be proved in Section~\ref{sec::proof-thmA}:
\begin{thmA} \label{main::thmA}
Let $\tg$ be a reductive Lie algebra or a basic classical Lie superalgebra. Suppose that $\mf l_\zeta$ is a Levi subalgebra of $\tg$ as in \eqref{eq::parabolic-decomp}. Then the full subcategories $\tN(\zeta)_{[\la]}$ and $\Pi\tN(\zeta)_{[\la]}$, for $[\la] \in \mf h^\ast/\sim$, constitute all the indecomposable blocks of $\tN(\zeta)$.
\end{thmA}

As a consequence, Theorem~\ref{main::thmA} reduces the
problem of determining indecomposable blocks and linkage classes
in $\tN(\zeta)$ to the composition multiplicity problem
for Verma modules in category $\tO$.
Whenever the super Losev equivalence
\eqref{eq::superLosev-intro} is available, the same reduction
applies to $\tO^{\rm fin}(\theta,e)$;
see Section~\ref{subsec::BGK}.

Let $\Phi=\Phi_\oa\sqcup\Phi_\ob$ be the set of roots of $\tg$,
with its even and odd parts, and write $\Z\Phi$ and
$\Z\Phi_\oa$ for the corresponding root lattices.
We use the Weyl vector $\rho$ of $\tg$, the dot action of $W$,
and the bilinear form $\langle\_,\_\rangle$ as specified
in Section~\ref{subsec::Lie-super}. For $\nu\in\mf h^\ast$, let $L(\nu)$ denote the simple
highest weight $\tg$-module of highest weight $\nu$.
Write $\chi_\nu:Z(\tg)\to\C$ for its central character
and $W_\nu$ for the integral Weyl group of $\nu$. The following explicit block
descriptions for reductive Lie algebras and basic classical
Lie superalgebras are consequences of Theorem~\ref{main::thmA}:

\begin{cor} \label{cor::thmA-blocks}
Maintain the assumptions of Theorem~\ref{main::thmA}.
 Let $\la,\mu\in \h^\ast$. Suppose that one of the following conditions holds:
\begin{enumerate}[(i)]
\item $\tg$ is a reductive Lie algebra or $\mf{gl}(m|n)$.
\item $\tg$ is an arbitrary basic classical Lie superalgebra,
and $\la,\mu\in \h^\ast$ are integral weights.
\end{enumerate}
Then the following are equivalent:  
\begin{enumerate}[(a)]
\item $L(\la, \zeta) \sim L(\mu, \zeta)$ in $\tN(\zeta)$;
\item $\chi_\la = \chi_\mu$ and $\la - \mu' \in \Z\Phi$ for some $\mu' \in W_\zeta \cdot \mu$;
\item there exist $w \in W_\zeta W_\la$, $k_1, \dots, k_\ell \in \Z$, and mutually orthogonal isotropic odd roots $\alpha_1, \dots, \alpha_\ell \in \Phi_\ob$ with $\langle \la + \rho, \alpha_i \rangle = 0$, for $1 \le i \le \ell$, such that
\[
\mu = w \cdot \left(\la - \sum_{i=1}^\ell k_i \alpha_i\right).
\]
\end{enumerate}
In particular, when $\la, \mu$ belong to the set $\mc P$ of integral weights (see Section~\ref{subsec::Lie-super}), $W_\zeta W_\la = W = W_\la$ and $\mu - \mu' \in \Z\Phi_\oa \subseteq \Z\Phi$ for all $\mu' \in W_\zeta \cdot \mu$, so one may take $\mu' = \mu$ in (b).
\end{cor}

The proof of Corollary~\ref{cor::thmA-blocks} will be given in Section~\ref{sec::proof-thmA}. We refer to \cite[Theorem~C]{C21b} for a description of certain blocks of $\tN(\zeta)$ in the case when $\tg$ is either $\mf{gl}(m|n)$,  $\mf{osp}(2|2n)$, or $\mf{pe}(n)$.

\subsubsection{Homological dimensions of finite $W$-algebras and finite $W$-superalgebras} For an abelian category $\mc C$ considered in this paper,
we write $\operatorname{gl{.}dim}(\mc C)$ and $\operatorname{fin{.}dim}(\mc C)$
for its global dimension and finitistic dimension,
respectively; see Section~\ref{subsec::hom-dim}
for the definitions. 
Set $d:=\dim\g^e$. Premet's PBW theorem identifies the associated graded algebra of $U(\g,e)$ with respect to the Kazhdan filtration with the symmetric algebra $S(\g^e)$. By lifting the Koszul resolution of the diagonal $S(\g^e)$-bimodule, we construct in Theorem~\ref{thm::bimod-res} a strict filtered free bimodule resolution $K_\bullet\to U(\g,e)$ of length $d$ with terms
\[
K_k:=U(\g,e)\otimes_\C\Lambda^k(\g^e)\otimes_\C U(\g,e),
\text{ for }0\le k\le d,
\]
which provides an analogue of the classical Chevalley--Eilenberg resolution. For every left $U(\g,e)$-module $M$, the complex $K_\bullet\otimes_{U(\g,e)}M\to M$ is then a free resolution of $M$ which is functorial in $M$. For $e=0$, the lifts may be chosen to give the bimodule Chevalley--Eilenberg resolution of $U(\g)$, and for $e$ principal in $\g$, they may be chosen to give the Koszul resolution of the polynomial algebra $U(\g,e)\cong Z(\g)$; see Remark~\ref{rem::CE-Koszul}.  Since non-zero finite-dimensional $U(\g,e)$-modules exist by \cite{Los10b,Pre07b}, our second main result shows, in particular, that the global dimension of $U(\g,e)$ is attained by every such module.

\begin{thmB}[Theorems~\ref{thm::Wmod-extfull}, \ref{thm::gldim-Uge0}, \ref{thm::bimod-res}, and \ref{thm::global-dim}] \label{main::thmB}
Let $\tg$ be a reductive Lie algebra or a basic classical Lie superalgebra with even part $\g = \tg_\oa$, and let $e \in [\g,\g]$ be a nilpotent element. Then we have
\[
\operatorname{fin{.}dim}\, U(\tg,e) = \operatorname{fin{.}dim}\, \mc W = \operatorname{gl{.}dim}\, U(\g, e) = \dim \g^e.
\] Moreover, for every non-zero finite-dimensional
$U(\g,e)$-module $M$, the complex
$K_\bullet\otimes_{U(\g,e)}M\to M$
is a free resolution of minimal possible length
$\dim\g^e$. In particular, we have 
\[
\operatorname{pd}_{U(\g,e)\Mod}M=\dim\g^e.
\]
\end{thmB}

To relate the homological invariants of the finite $W$-superalgebras $U(\tg, e)$ and $\mc W$ in the case when $r = \dim \tg(-1)$ is odd, we use the fact that $U(\tg,e)\cong\mc W\otimes\mc C\ell(1)$ is a free $\mc W$-module of rank two. Combining this fact with \cite[Lemma 12]{CCS26b}, we show that the induction and restriction functors between $\mc W\sMod$ and $U(\tg, e)\sMod$ preserve projective dimensions. Since $U(\tg,e)$ is a Frobenius extension of $\mc W$, they preserve injective dimensions as well.

\subsubsection{Extension fullness and homological dimensions of Whittaker categories $\mc N(\zeta)$ and $\tN(\zeta)$}
The final piece of motivation for the present paper is to determine the homological dimensions of the Whittaker categories $\mc N(\zeta)$ and $\tN(\zeta)$. To put this into context, recall following \cite{CM15, CM15b} that a full abelian subcategory $\mc C'$ of an abelian category $\mc C$ with exact inclusion functor $\mc C' \hookrightarrow \mc C$ is called \emph{extension full} in $\mc C$ if the induced map
\[
\Ext^d_{\mc C'}(M, N) \to \Ext^d_{\mc C}(M, N)
\]
of Yoneda extension groups is an isomorphism for all $M, N \in \mc C'$ and all $d \ge 0$. The notion of extension fullness serves as an important tool throughout this paper. For instance, we show that, when $\tg$ is a reductive Lie algebra or a basic classical Lie superalgebra, the category $\tg\operatorname{-Wmod}^\chi$ of generalized Whittaker modules is extension full in $\tg\sMod$, for an arbitrary good grading; see Theorem~\ref{thm::Wmod-extfull}(i).

In \cite{CM15}, Coulembier and Mazorchuk proved that for a semisimple Lie algebra $\g$, the full Whittaker category $\mc N = \bigoplus_{\zeta \in \ch \mf n} \mc N(\zeta)$ is extension full in the category of $\g$-modules 
and that $\operatorname{gl{.}dim}\, \mc N = \dim \g$ \cite[Corollary 5]{CM15}. This value is attained on  the block with trivial central character and $\zeta = 0$, and they remarked that most of the other blocks are expected to have smaller global dimension \cite[Remark 2]{CM15}. Since $\mc N(\zeta)$ is extension full in the category of $\g$-modules (see Lemma~\ref{lem::extfull}), its global dimension is at most $\dim\g$. To determine the precise value, we compare $\mc N(\zeta)$ with the category of modules over the finite $W$-algebra $U(\g,e)$ associated with a regular nilpotent element $e$ in $\mf l_\zeta$. Our third main result is the following:

\begin{thmC}[Theorem~\ref{app::thm-main}] \label{main::thmC}
Let $\g$ be a reductive Lie algebra. For each character $\zeta : \mf n \to \C$, let $e \in \mf l_\zeta \cap \mf n^-$ be the corresponding regular nilpotent element in the Levi subalgebra $\mf l_\zeta \subseteq \g$ determined by $\zeta$. Then the category $\mc O^{\rm fin}(\theta, e)$ is extension full in the category of $U(\g,e)$-modules. Equivalently, via Losev's categorical equivalence \eqref{eq::Losev-intro}, the Whittaker category $\mc N(\zeta)$ embeds as an extension full subcategory into the category of $U(\g,e)$-modules.
\end{thmC}

Our strategy for proving Theorem~\ref{main::thmC} is to combine the results of \cite{BLPW16} on quantizations of conical symplectic resolutions, applied to the resolved nilpotent Slodowy slice, with a lifting of projective objects to the quotients of $U(\g,e)$ by powers of maximal ideals of its center and with translation functors. The proof will be given in Section~\ref{subsec::ext-full-proof}.

Recall from Theorem~\ref{main::thmB} that the global dimension of $U(\g,e)$ equals $\dim\g^e$. Combining this equality with Theorem~\ref{main::thmC}, we confirm the expectation of \cite[Remark 2]{CM15} and determine the corresponding homological dimensions:

\begin{cor}[Theorem~\ref{thm::mainC-body} and Corollary~\ref{cor::BGK-dim}] \label{main::corC}
Let $\tg$ be a quasi-reductive Lie superalgebra as above with even part $\g = \tg_\oa$, and let $\zeta$ and $e$ be as in Theorem~\ref{main::thmC}. Then we have
\[
\operatorname{fin{.}dim}\, \tN(\zeta) = \operatorname{gl{.}dim}\, \mc N(\zeta) = \operatorname{gl{.}dim}\, \mc O^{\rm fin}(\theta, e) = \dim \g^e,
\]
and when $\tg = \mf{gl}(m|n)$ or $\mf{osp}(m|2n)$  and $\mf l_\zeta$ is a Levi subalgebra of $\tg$ as in \eqref{eq::parabolic-decomp}, we also have $\operatorname{fin{.}dim}\, \tO^{\rm fin}(\theta, e) = \dim \g^e$, where $\theta$ is chosen as in Section~\ref{subsec::BGK}.
\end{cor}

Notice that Corollary~\ref{main::corC} interpolates between the two boundary cases. When $\zeta = 0$, $\mc N(0)$ and $\tN(0)$ are the thick versions of the categories $\mc O$ and $\tO$, respectively. Then we obtain $\operatorname{fin{.}dim}\, \tN(0) = \operatorname{gl{.}dim}\, \mc N(0) = \dim \g$, recovering the formula of \cite[Corollary 17]{CM15b}. The equality for $\tN(0)$ follows by the comparison of \cite[Theorem 12]{CM23}, now applied to the thick Whittaker categories. When $\zeta$ is non-singular, that is, $\mf l_\zeta = \g$ and $e$ is regular nilpotent in $\g$, we obtain $\operatorname{fin{.}dim}\, \tN(\zeta) = \operatorname{gl{.}dim}\, \mc N(\zeta) = \operatorname{rk}\, \g = \dim \mf h$, as follows from Kostant's equivalence \cite{Ko78} and Hilbert's Syzygy Theorem for $Z(\g)$.

In Section~\ref{subsec::BGK}, we also determine homological  dimensions of structural modules. In particular, non-zero finite-dimensional $U(\g, e)$-modules attain the maximal  injective dimension $\dim \g^e$ in $\mc O^{\rm fin}(\theta, e)$, whereas, under a dominance condition on the highest weight $\la$, standard Whittaker modules $M(\la,\zeta)$ and the corresponding BGK standard modules
have projective dimension $\dim\mf h$;
see Theorem~\ref{thm::pd-standard}. In the super case, this condition forces $\la$ to be typical; see Remark~\ref{rem::pd-standard-hyp}.   

\subsection{Structure of the paper}
The paper is organized as follows. In Section~\ref{sect::pre}, we set up the notation and recall the necessary background on category $\tO$, the Whittaker category $\tN(\zeta)$ and the Backelin functor. Section~\ref{sec::proof-thmA} contains the proofs of Theorem~\ref{main::thmA} and Corollary~\ref{cor::thmA-blocks}. In Section~\ref{sect::gldimfd}, we study the homological dimensions of the finite $W$-superalgebras $U(\tg,e)$ and $\mc W$ and prove Theorem~\ref{main::thmB}. Section~\ref{sec::appendix} contains the proofs of Theorem~\ref{main::thmC} and Corollary~\ref{main::corC}. Appendix~\ref{sec::app-filtered} collects the results on discretely filtered algebras that are used in Sections~\ref{subsec::gldim-Uge0} and~\ref{subsec::proof-thmC}.

\medskip
\noindent
{\bf Acknowledgement}. C.-W. Chen is partially supported by National Science and Technology Council grants of the R.O.C.\ and further acknowledges support from the National Center for Theoretical Sciences. Y. Wang is partially supported by the National Natural Science Foundation of China (No. 12471025), the Anhui Provincial Natural Science Foundation 2308085MA01, and the Fundamental Research Funds for the Central Universities JZ2025HGTG0251.  The paper was partially written up during the first author visit to HFUT in May 2025, from which we gratefully acknowledge the support and excellent working environment. The authors would like to thank Shun-Jen Cheng, Kevin Coulembier and Volodymyr Mazorchuk for helpful discussions and comments.

\medskip
\noindent
\textbf{Declaration on the Use of Generative AI:} The authors used ChatGPT Astra to assist with the proof of Theorem~\ref{app::thm-main}, whose statement evolved over the past few months. They also used  AI as an  aid in language editing, manuscript revision, and checking arguments and references. The authors are responsible for verifying all mathematical statements, proofs, and references and for the final version of the manuscript. All AI-generated suggestions were independently checked and revised by the authors, who assume full responsibility for the correctness and content of the paper.

\medskip
\noindent
\textbf{Data Availability Statement:} Not applicable.

\medskip
\noindent
\textbf{Conflicts of Interest:} The authors have no conflicts of interest to declare that are relevant to this article.

\section{Preliminaries} \label{sect::pre}
The goal of this section is to set up the basic notation and provide the necessary background on quasi-reductive Lie superalgebras, category $\tO$ and Whittaker categories that will be used throughout the paper.

\subsection{Lie superalgebras and root systems}\label{subsec::Lie-super}

Recall from \cite{S11} that a finite-dimensional complex Lie superalgebra $\tg = \tg_\oa \oplus \tg_\ob$ is called \emph{quasi-reductive} if $\tg_\oa$ is a reductive Lie algebra and the adjoint action of $\tg_\oa$ on $\tg_\ob$ is semisimple.  
Building on Kac's classification \cite{K77}, beyond reductive Lie algebras we are mainly interested in the following primary examples of quasi-reductive Lie superalgebras with purely even Cartan subalgebras, that is, the \emph{basic classical} series
\begin{align} \label{Kac::list1}
\mf{gl}(m|n),\quad \mf{osp}(m|2n),\quad D(2,1;\alpha),\quad G(3),\quad \text{and}\quad F(4),
\end{align}
each of which carries an even non-degenerate invariant supersymmetric bilinear form, as well as the \emph{periplectic} Lie superalgebras $\mf{pe}(n)$.\footnote{As is customary in the representation theory of Lie superalgebras, we work with $\mf{gl}(m|n)$ and $\mf{pe}(n)$ rather than their subquotients $\mf{sl}(m|n)$, $\mf{psl}(n|n)$, and $[\mf{pe}(n), \mf{pe}(n)]$ in Kac's list \cite{K77}. Indeed, most representation-theoretic problems for the latter reduce to those for $\mf{gl}(m|n)$ and $\mf{pe}(n)$, whereas working with $\mf{gl}(m|n)$ and $\mf{pe}(n)$ ensures the existence of a parity grading element in $\mf h$ and simplifies the notation; see also Example~\ref{ex::parity-grading}.}

Throughout this paper, we let $\tg=\tg_\oa\oplus \tg_\ob$ be a finite-dimensional quasi-reductive Lie superalgebra over $\C$ \cite{S11} that is either a reductive Lie algebra, a {\em basic classical} Lie superalgebra from \eqref{Kac::list1} (cf.\ \cite{CW12, K77}), or a periplectic Lie superalgebra $\mf{pe}(n)$.
We set
\begin{align} \label{eq::even-part}
\g := \tg_\oa.
\end{align} We fix a triangular decomposition of $\tg$ in the sense of \cite[Subsection 2.4]{Maz14}:
\begin{align} \label{eq::tridec}
\tg = \tn \oplus \mf h \oplus \tn^-,
\end{align}
with a purely even Cartan subalgebra $\mf h \subseteq \g$ and nilradicals $\tn$ and $\tn^-$, extending the triangular decomposition of the even part $\g = \tg_\oa$:
\begin{align} \label{eq::tridec-even}
\g = \mf n \oplus \mf h \oplus \mf n^-, \qquad \text{where } \mf n := \tn_\oa \text{ and } \mf n^- := \tn^-_\oa.
\end{align}
Let $\Phi\subset \mathfrak{h}^\ast \setminus \{0\}$ denote the set of roots of $\tg$ with respect to $\mf h$, and denote by $Q := \Z\Phi \subset \mf h^\ast$ the root lattice of $\tg$. For any root $\alpha \in \Phi$, denote by $\tg^\alpha := \{x \in \tg \mid [h, x] = \alpha(h)x \text{ for all } h \in \mathfrak{h}\}$ the corresponding root space, and for an $\mf h$-stable subspace $\mf a\subseteq \tg$, denote by $\Phi(\mf{a})$ the set of roots of $\mf{a}$. Let $\Phi^+:=\Phi(\tn)$ and $\Phi^- := \Phi(\tn^-)$ be the sets of positive and negative roots, respectively. We set 
$\Phi_{\bar{0}}^{+} := \Phi(\mf n) \quad \text{and} \quad\Phi_{\bar{1}}^{+} := \Phi(\tn_{\bar{1}})$. Also, define $\Phi^-_\oa:= \Phi(\mf n^-)$, $\Phi^-_\ob:= \Phi(\tn^-_{\bar{1}})$, $\Phi_\oa := \Phi^+_\oa \cup \Phi^-_\oa$, and $\Phi_\ob := \Phi^+_\ob \cup \Phi^-_\ob$. Note that $\Phi = \Phi_\oa \sqcup \Phi_\ob$ is a disjoint union. We denote by $\Sigma_\oa$ the set of simple roots in $\Phi_\oa^+$.

We denote by $\rho$ the Weyl vector $\rho := \rho_\oa - \rho_\ob$, where $\rho_\oa$ and $\rho_\ob$ are the respective half-sums of the positive even and odd roots. We fix a $W$-invariant non-degenerate bilinear form $\langle \_, \_ \rangle$ on $\h^\ast$, where $W$ denotes the Weyl group of $\g$, which we assume to be induced from an invariant non-degenerate bilinear form on $\tg$ if the latter exists. Let $\alpha^\vee := 2\alpha / \langle \alpha, \alpha \rangle$ for $\alpha \in \Phi_\oa$. A root $\beta \in \Phi_\ob$ is called \emph{isotropic} if $\langle \beta, \beta \rangle = 0$. The Weyl group $W$ acts naturally on $\mf h^\ast$. The \textit{dot action} of $W$ on $\mathfrak{h}^*$ is defined by $w \cdot \lambda := w(\lambda + \rho) - \rho,$ for any $w\in W$ and $\lambda \in \mathfrak{h}^*$. For any $\alpha \in \Phi_\oa^+$, let $s_\alpha \in W$ denote the corresponding reflection. Recall that $\langle \rho_\oa, \alpha^\vee \rangle \in \Z$ for all $\alpha \in \Phi_\oa$, whereas $\langle \rho, \alpha^\vee \rangle \in \Z$ if $\frac{1}{2}\alpha \notin \Phi_\ob$ and $\langle \rho, \alpha^\vee \rangle \in \frac{1}{2} + \Z$ if $\frac{1}{2}\alpha \in \Phi_\ob$. For $\la \in \mf h^\ast$, we define the \emph{integral Weyl group} of $\la$ with respect to the even part $\g$ by
\[
W_\la :=  \{w \in W \mid w\la - \la \in \Z\Phi_\oa\},
\]
which is generated by the reflections $s_\alpha$, for $\alpha \in \Phi_\oa^+$, such that $\langle \la + \rho_\oa, \alpha^\vee \rangle \in \Z$, or equivalently, $\langle \la, \alpha^\vee \rangle \in \Z$.   Note that $w \cdot \la - \la \in Q$ for all $w \in W_\la$. Let $\mc P := \{\la \in \mf h^\ast \mid \langle \la, \alpha^\vee \rangle \in \Z \text{ for all } \alpha \in \Phi_\oa\}$ denote the set of integral weights.

\subsection{Representation categories} \label{subsec::rep-catO}

\subsubsection{Modules, (co-)induction and restriction functors}
Throughout this paper, for any superspace $V = V_\oa \oplus V_\ob$, we denote by $|v| \in \Z_2 = \{\oa, \ob\}$ the parity of a $\Z_2$-homogeneous element $v \in V_{|v|}$. We denote by $U(\tg)$ the universal enveloping superalgebra of $\tg$ and by $Z(\tg)$ its center. For any associative superalgebra $A = A_\oa \oplus A_\ob$ and $\Z_2$-graded left $A$-modules $M, N$, we denote by $\Hom_A(M, N) = \Hom_A(M, N)_\oa \oplus \Hom_A(M, N)_\ob$ the internal $\Z_2$-graded space of $A$-linear maps, where $\Hom_A(M, N)_\epsilon$  consists of homogeneous maps $f : M \to N$ of parity $\epsilon$ satisfying $f(am) = (-1)^{\epsilon |a|} a f(m)$ for homogeneous $a \in A, m \in M$. We set $\End_A(M) := \Hom_A(M, M)$. The \emph{parity-change functor} $\Pi$ assigns to $M$ the same underlying vector space with opposite $\Z_2$-grading $(\Pi M)_{\ov{i}} := M_{\ov{i}+\ob}$ for $\ov{i} \in \Z_2$ and left $A$-action $a \cdot m := (-1)^{|a|} am$ for homogeneous $a \in A, m \in M$.

For any associative superalgebra $A=A_\oa\oplus A_\ob$, we write $A\Mod$ and $\rMod A$ for the categories of
ordinary left and right modules over the underlying associative algebra
of $A$. We denote by $A\sMod$ and $\rsMod{}A$ the abelian categories of
$\Z_2$-graded left and right $A$-modules with even morphisms, respectively. Thus
\[
\Hom_{A\sMod}(M,N)=\Hom_A(M,N)_\oa.
\]
For purely even  $A$, ordinary modules are identified with $\Z_2$-graded modules
concentrated in even parity, and
\[
A\sMod\simeq A\Mod\oplus\Pi(A\Mod).
\]

For a Lie superalgebra $\mf a$, we write
$\mf a\Mod:=U(\mf a)\Mod$ and
$\mf a\sMod:=U(\mf a)\sMod$,
and use analogous notation for right modules. For a category $\mc C$ of graded modules over a purely
even algebra, we write $\mc C_\oa$ for its full
subcategory of purely even objects.

For any subalgebra $\mf a \subseteq \tg$, we denote the induction, coinduction, and restriction functors respectively by
\[
\Ind_{\mf a}^{\tg}(\_) := U(\tg) \otimes_{U(\mf a)} \_, \qquad \Coind_{\mf a}^{\tg}(\_) := \Hom_{U(\mf a)}(U(\tg), \_), \qquad \Res_{\mf a}^{\tg}(\_).
\]

\subsubsection{Category $\tO$}
For any $\tg$-module $M \in \tg\sMod$ and $\la \in \mf h^\ast$, let $M_\la := \{m \in M \mid hm = \la(h)m \text{ for all } h \in \mf h\}$ be the weight space of weight $\la$. Recall that the BGG category $\tO$ of $\tg$-modules  is the full subcategory of $\tg\sMod$  consisting of all finitely generated modules $M$ that are semisimple over $\mf h$ and locally finite over $U(\tn)$; see, e.g., \cite{CW12, Maz14}. Denote by $\mc O$ the corresponding BGG category in $\g\sMod$. 

To study the block decomposition of $\tO$, we adapt the approach of \cite[Section~2.5]{CL10}; see also \cite[Section~5.2]{CLW11}.
An element $h_0 \in \mf h$ is called a \emph{parity grading element} for $(\tg, \mf h)$ if
\begin{equation}\label{appC::eq-grading-element}
\alpha(h_0) \in 2\Z \quad \text{ for all } \alpha \in \Phi_\oa \qquad \text{and} \qquad \alpha(h_0) \in 2\Z + 1 \quad \text{ for all } \alpha \in \Phi_\ob.
\end{equation}
Any such $h_0 \in \mf h$ induces a well-defined group homomorphism $d: Q \to \Z_2$ on the root lattice $Q = \Z\Phi$, called the \emph{parity homomorphism}, via
\begin{equation}\label{appC::eq-parity-hom}
d(\gamma) := \gamma(h_0) \bmod 2, \text{ for }\gamma \in Q,
\end{equation}
which satisfies $d(\alpha) = \oa$ for all $\alpha \in \Phi_\oa$ and $d(\alpha) = \ob$ for all $\alpha \in \Phi_\ob$.

\begin{ex}\label{ex::parity-grading}
Every $\tg$ considered in this paper admits an explicit parity grading element $h_0 \in \mf h$. When $\tg$ is a reductive Lie algebra, we take $h_0=0$. Below we briefly review the standard matrix realizations and root system notation for the remaining cases, fixing a triangular decomposition as in \eqref{eq::tridec}. We refer the reader to \cite[Sections 1.1--1.2]{CW12} and \cite[Chapter 2]{Mu12} for more details.
\begin{enumerate}[(1)]
    \item {\em The general linear Lie superalgebras $\tg = \mf{gl}(m|n)$.} Let $m, n \ge 1$.
    In the standard $(m|n)$-block matrix realization of $\mf{gl}(m|n)$, denote by $E_{ij}$, for $1 \le i, j \le m+n$, the elementary matrix with $1$ in the $(i, j)$-position and $0$ elsewhere. Let $\mf h = \bigoplus_{i=1}^{m+n} \C E_{ii} \subset \mf{gl}(m|n)_\oa$ be the Cartan subalgebra of diagonal matrices, and let $\{\ep_1, \dots, \ep_m, \delta_1, \dots, \delta_n\} \subset \mf h^\ast$ be the dual basis of $\{E_{11}, \dots, E_{mm}, E_{m+1, m+1}, \dots, E_{m+n, m+n}\}$. The root system is given by
    \begin{gather*}
    \Phi_\oa = \{ \ep_i - \ep_j \mid i \neq j \} \cup \{ \delta_k - \delta_l \mid k \neq l \}, \\ \Phi_\ob = \{ \pm(\ep_i - \delta_k) \mid 1 \le i \le m, \, 1 \le k \le n \}.
    \end{gather*}
    Then $h_0 := \sum_{k=1}^n E_{m+k, m+k} \in \mf h$ is a parity grading element for $\mf{gl}(m|n)$.

    \item {\em The ortho-symplectic Lie superalgebras $\tg = \mf{osp}(m|2n)$.} Let $m, n \ge 1$. Under the standard matrix realization of $\mf{osp}(m|2n) \subset \mf{gl}(m|2n)$ with diagonal Cartan subalgebra $\mf h$, let $r = \lfloor m/2 \rfloor$ and identify $\mf h^\ast$ with the span of the standard orthogonal basis $\{\ep_1, \dots, \ep_r, \delta_1, \dots, \delta_n\}$. The even and odd root systems satisfy
    \begin{gather*}
    \Phi_\oa = \{ \pm\ep_i \pm \ep_j \ (i \neq j), \, \pm\ep_i, \, \pm\delta_k \pm \delta_l \ (k \neq l), \, \pm 2\delta_k \}, \\
    \Phi_\ob =\{ \pm\ep_i \pm \delta_k, \, \pm\delta_k \},
    \end{gather*} where $\pm\ep_i$ and $\pm\delta_k$ are omitted when $m = 2r$ is even.
    Let $h_0 \in \mf h$ be the unique element satisfying $\ep_i(h_0) = 0$ for $1 \le i \le r$ and $\delta_k(h_0) = 1$ for $1 \le k \le n$. Then $h_0$ is a parity grading element for $\mf{osp}(m|2n)$.

    \item {\em The exceptional basic classical Lie superalgebras $D(2,1;\alpha)$ for $\alpha \in \C \setminus \{0, -1\}$, $G(3)$, and $F(4)$.}
    In each case, the even subalgebra decomposes as a direct sum of ideals $\g = \mf{sl}(2) \oplus \mf k$, and the odd part decomposes as an external tensor product $\tg_\ob \cong V(1) \boxtimes E$, where $V(1)$ is the $2$-dimensional natural representation of $\mf{sl}(2)$:
    \begin{itemize}
        \item For $D(2,1;\alpha)$, we have $\g =  \mf{sl}(2) \oplus \mf{sl}(2) \oplus \mf{sl}(2)$ and $\tg_\ob \cong V(1) \boxtimes V(1) \boxtimes V(1)$, with $\Phi_\oa = \{\pm 2\ep_1, \pm 2\ep_2, \pm 2\ep_3\}$ and $\Phi_\ob = \{\pm\ep_1 \pm \ep_2 \pm \ep_3\}$ in the standard basis $\{\ep_1, \ep_2, \ep_3\}$ of $\mf h^\ast$.
        \item For $G(3)$, we have $\g =  \mf{sl}(2) \oplus \mf{g}_2$ and $\tg_\ob \cong V(1) \boxtimes L_{\mf{g}_2}(\omega_1)$, where $L_{\mf{g}_2}(\omega_1)$ is the $7$-dimensional fundamental representation of $\mf{g}_2$.
        \item For $F(4)$, we have $\g =  \mf{sl}(2) \oplus \mf{so}(7)$ and $\tg_\ob \cong V(1) \boxtimes \Spin_7$, where $\Spin_7$ is the $8$-dimensional spin representation of $\mf{so}(7)$.
    \end{itemize}
    Correspondingly, $\mf h = \mf h_{\mf{sl}(2)} \oplus \mf h_{\mf k}$. Let $H \in \mf h_{\mf{sl}(2)}$ be the standard coroot of $\mf{sl}(2)$. Then $h_0 := (H, 0) \in \mf h_{\mf{sl}(2)} \oplus \mf h_{\mf k} = \mf h$ is a parity grading element in all three exceptional cases.

    \item \emph{The periplectic Lie superalgebras $\tg = \mf{pe}(n)$.} Let $n \ge 1$. Recall that $\mf{pe}(n) \subset \mf{gl}(n|n)$ consists of block matrices
    \[
    \mf{pe}(n) = \left\{ \begin{pmatrix} A & B \\ C & -A^t \end{pmatrix} \;\middle|\; A, B, C \in M_n(\C), \; B^t = B, \; C^t = -C \right\},
    \]
    with even part $\g = \mf{pe}(n)_\oa \cong \mf{gl}(n)$ and Cartan subalgebra $$\mf h = \bigoplus_{i=1}^n \C (E_{ii} - E_{n+i, n+i}) \subset \mf{pe}(n)_\oa.$$
    Let $\{\ep_1, \dots, \ep_n\} \subset \mf h^\ast$ be the dual basis of $\{E_{ii} - E_{n+i, n+i}\}_{i=1}^n$. The root system is
    \begin{gather*}
        \Phi_\oa = \{ \ep_i - \ep_j \mid 1 \le i \neq j \le n \}, \\
    \Phi_\ob = \{ \ep_i + \ep_j \mid 1 \le i \le j \le n \} \cup \{ -(\ep_i + \ep_j) \mid 1 \le i < j \le n \}.
    \end{gather*}
    Then $h_0 := \frac{1}{2}\sum_{i=1}^n (E_{ii} - E_{n+i, n+i}) \in \mf h$ is a parity grading element for $\mf{pe}(n)$.
\end{enumerate}
\end{ex}

For each $\tg$ considered in this paper, we fix the parity grading element $h_0 \in \mf h$ from Example~\ref{ex::parity-grading} once and for all. For each root-lattice coset $\Lambda \in \mf h^\ast/Q$, we fix a coset representative $\la_\Lambda \in \Lambda$. Then for every weight $\la \in \Lambda$, we define $i_\la \in \{0, 1\}$ to be the unique index satisfying
\begin{equation}\label{eq::i-la-def}
i_\la \equiv d(\la - \la_\Lambda) \equiv (\la - \la_\Lambda)(h_0) \pmod{2}.
\end{equation}
For each $\la \in \mf h^\ast$, let $\C_\la$ be the one-dimensional purely even $(\mf h \oplus \tn)$-module on which $\mf h$ acts via $\la$ and $\tn$ acts trivially. We define the \emph{Verma module} over $\tg$ of highest weight $\la$ by
\[
M(\la) := \Pi^{i_\la} \Ind_{\mf h \oplus \tn}^{\tg} \C_\la,
\]
and denote its unique simple quotient by $L(\la)$. We denote by $\chi_\la : Z(\tg) \to \C$ the central character of $U(\tg)$ associated with $M(\la)$ and $L(\la)$.

Following the argument of \cite[Section 2.5]{CL10}, we have the following decomposition of $\tO$:

\begin{lem}\label{lem::catO-parity-decomp}
The category $\tO$ decomposes into a direct sum of full abelian subcategories:
\begin{equation}\label{eq::catO-parity-decomp}
\tO = \bigoplus_{\Lambda \in \mf h^\ast/Q} \Big( \tO^{(\Lambda, \oa)} \oplus \tO^{(\Lambda, \ob)} \Big),
\end{equation}
where, for each coset $\Lambda \in \mf h^\ast/Q$, $\tO^{(\Lambda, \oa)}$ is the Serre subcategory of $\tO$ generated by the simple modules $\{L(\la) \mid \la \in \Lambda\}$, while $\tO^{(\Lambda, \ob)} := \Pi\big(\tO^{(\Lambda, \oa)}\big)$ is the Serre subcategory generated by $\{\Pi L(\la) \mid \la \in \Lambda\}$. In particular, for every $\la \in \mf h^\ast$, $L(\la)$ and $\Pi L(\la)$ never belong to the same indecomposable block of $\tO$.
\end{lem}

\begin{proof}
For $M\in\tO$, $\Lambda\in\mf h^\ast/Q$ and $\ep\in\Z_2$, we set
$M^{(\Lambda, \ep)} := \bigoplus_{\mu \in \Lambda} (M_\mu)_{\ep + d(\mu - \la_\Lambda)},$
where $(M_\mu)_{\ov{i}}$ denotes the homogeneous component of parity $\ov{i}\in\Z_2$ of the weight space $M_\mu$. Since every element of $\tg^\alpha$, for $\alpha\in\Phi\cup\{0\}$, has parity $d(\alpha)$ and $d : Q \to \Z_2$ is a group homomorphism, it follows that each $M^{(\Lambda, \ep)}$ is a $\tg$-submodule of $M$ and that $M$ is the direct sum of these submodules. Since morphisms in $\tO$ are even and preserve weights, they respect this decomposition. Therefore, the full subcategories $\tO^{(\Lambda, \ep)} := \{M \in \tO \mid M = M^{(\Lambda, \ep)}\}$ give the decomposition \eqref{eq::catO-parity-decomp} with $\tO^{(\Lambda, \ob)} = \Pi\big(\tO^{(\Lambda, \oa)}\big)$; see also \cite[Section~2.5]{CL10}. Finally, for $\la\in\Lambda$, the $\la$-weight space of $M(\la)$, and hence of its simple quotient $L(\la)$, has parity $\ov{i}_\la = d(\la - \la_\Lambda)$ by \eqref{eq::i-la-def}, where $\ov{i}_\la\in\Z_2$ denotes the class of $i_\la$. It follows that $L(\la) \in \tO^{(\Lambda, \oa)}$ and $\Pi L(\la) \in \tO^{(\Lambda, \ob)}$, which completes the proof.
\end{proof}

Since $\Pi\big(\tO^{(\Lambda, \oa)}\big)$ is an isomorphic copy of $\tO^{(\Lambda, \oa)}$, we denote the selected summand in \eqref{eq::catO-parity-decomp} by
\[
\tO^+ := \bigoplus_{\Lambda \in \mf h^\ast/Q} \tO^{(\Lambda, \oa)}.
\]
Then $\tO=\tO^+\oplus\Pi\tO^+$, and $\{L(\la)\mid\la\in\mf h^\ast\}$ is a complete set of pairwise non-isomorphic simple objects in $\tO^+$. We may note that the objects in $\tO^+$ are not necessarily purely even. For $M \in \tO$, we denote by $[M : L(\mu)]$ the multiplicity of $L(\mu)$ in a composition series of $M$. Recall that when $\tg$ is a reductive Lie algebra or a basic classical Lie superalgebra, the block decomposition of $\tO^+$ is determined by the minimal equivalence relation on $\mf h^\ast$ such that $\la$ and $\mu$ are equivalent whenever $[M(\la) : L(\mu)] \neq 0$.  The remaining blocks of $\tO$ are their parity shifts.

\subsection{McDowell--Mili{\v{c}}i{\'c}--Soergel category $\tN(\zeta)$ and standard Whittaker modules} \label{subsec::MMS}
Let $\mathrm{ch}\mathfrak{n} = (\mathfrak{n} / [\mathfrak{n}, \mathfrak{n}])^*$ denote the set of all Lie algebra characters of $\mathfrak{n} = \tn_\oa$. For each character $\zeta:\mf n \rightarrow \C$, the associated \emph{McDowell--Mili{\v{c}}i{\'c}--Soergel category} for $\tg$ from \cite{C21,Mc85,MS97}, denoted by $\tN(\zeta)$, is the full subcategory of $\tg\sMod$ consisting of all finitely generated $U(\tg)$-modules $M$ that are locally finite over $Z(\g)$ and on which $x - \zeta(x)$ acts locally nilpotently for all $x \in \mf n$.  We denote by $\mc N(\zeta)\subseteq\g\sMod$ the corresponding category of $\g$-modules. In particular, $\tN(\zeta)=\mc N(\zeta)$ when $\tg=\g$. For any $M \in \tg\sMod$, we denote its subspace of {\em Whittaker vectors} associated with $\zeta$ by
$$\operatorname{Wh}_\zeta(M):=\{m\in M \mid xm=\zeta(x)m,~\text{for any }x\in \mf n\}.$$

For any character $\zeta \in \mathrm{ch}\mathfrak{n}$, we define a subset $\Sigma_\zeta \subseteq \Sigma_\oa$ by
\[
\Sigma_\zeta := \{ \alpha \in \Sigma_\oa \mid \zeta(\g^\alpha) \neq 0 \}.
\]
Let $\mf l_\zeta \subseteq \g$ denote the Levi subalgebra generated by $\g^{\pm \alpha}$, for $\alpha \in \Sigma_\zeta$, and $\mathfrak{h}$, and let $W_\zeta \subseteq W$ be the Weyl group of $\mf l_\zeta$, which is generated by the reflections $s_\alpha$ for $\alpha \in \Sigma_\zeta$. A weight $\mu \in \mf h^\ast$ is said to be \emph{$\mf l_\zeta$-antidominant} if $\langle \mu + \rho_\oa, \alpha^\vee \rangle \notin \Z_{>0}$ for all $\alpha \in \Phi^+(\mf l_\zeta)$, where $\Phi^+(\mf l_\zeta):=\Phi(\mf l_\zeta)\cap\Phi^+$.

To define standard Whittaker modules over $\tg$, in the remainder of Section~\ref{sect::pre} and throughout Section~\ref{sec::proof-thmA}, unless mentioned otherwise, we assume that $\mf l_\zeta$ is a Levi subalgebra of $\tg$ in a parabolic decomposition in the sense of \cite[Section 2.4]{Maz14} and \cite[Section 1.2]{CC22}:
\begin{align}\label{eq::parabolic-decomp}
\tg = \tu^- \oplus \mf l_\zeta \oplus \tu,
\end{align}
which is compatible with the triangular decomposition \eqref{eq::tridec}, namely $\tu \subseteq \tn$ and $\tu^- \subseteq \tn^-$. Let $\tp = \tp_\zeta := \mf l_\zeta \oplus \tu = \mf l_\zeta + \tn$ be the corresponding parabolic subalgebra of $\tg$ with even part $\fp = \mf l_\zeta \oplus \fu \subseteq \g$, where $\fu:=\tu_\oa$, and $\mf n_{\mf l_\zeta} := \mf n \cap \mf l_\zeta$. We also write $\tp^-:=\mf l_\zeta\oplus\tu^-$ for the opposite parabolic subalgebra.
\begin{lem}\label{lem::compatible-parity-representatives}
For $w\in W_\zeta$ and $\Lambda\in\mf h^*/Q$, the set $w\cdot\Lambda:=\{w\cdot\la\mid\la\in\Lambda\}$ is again a coset of $Q$.
The representatives $\la_\Lambda\in\Lambda$ for $\Lambda\in\mf h^*/Q$ can be chosen so that
\[
\la_{w\cdot\Lambda}-w\cdot\la_\Lambda\in\Z\Phi(\mf l_\zeta)\qquad\text{for all } w\in W_\zeta \text{ and all } \Lambda\in\mf h^*/Q.
\]
For any such choice, $i_{w\cdot\la}=i_\la$ for all $w\in W_\zeta$ and all $\la\in\mf h^*$.
\end{lem}
\begin{proof}
We first show that every root in $\Sigma_\zeta$ is a simple root of $\tg$ with respect to the triangular decomposition \eqref{eq::tridec}. Suppose that $\alpha=\beta+\gamma$, for some $\alpha\in\Sigma_\zeta$ and $\beta,\gamma\in\Phi^+$. Since a grading element defining \eqref{eq::parabolic-decomp} has degree zero on $\mf l_\zeta$ and positive degrees on $\tu$, it follows that $\beta$ and $\gamma$ are roots of $\mf l_\zeta$, which contradicts the simplicity of $\alpha$ in $\Phi^+(\mf l_\zeta)$. When $\tg$ is a reductive Lie algebra or a basic classical Lie superalgebra, the simple roots of $\tg$ form a $\Z$-basis of $Q$. When $\tg=\mf{pe}(n)$, we have $Q\subseteq\Z^n$ in the standard coordinates, and $\Phi(\mf l_\zeta)$ consists of differences of coordinates within the blocks of $\mf l_\zeta$. We may note that an integral vector in $\C\Phi(\mf l_\zeta)$ has coordinate sum zero on each block, and hence it is an integral combination of these differences. Therefore, in all cases, we have
\[
\C\Phi(\mf l_\zeta)\cap Q=\Z\Phi(\mf l_\zeta).
\]
Moreover, $\tn_\ob=\tu_\ob$ is stable under $\mf l_\zeta$, so $W_\zeta$ fixes $\rho_\ob$ and its dot action agrees with the even dot action. Choose one coset $\Lambda_0$ in each $W_\zeta$-orbit in $\mf h^*/Q$, and choose $\la_0\in\Lambda_0$. If $w$ stabilizes $\Lambda_0$, then $w\cdot\la_0-\la_0$ lies both in $Q$ and in $\C\Phi(\mf l_\zeta)$, hence in $\Z\Phi(\mf l_\zeta)$. For each $\Lambda$ in the $W_\zeta$-orbit of $\Lambda_0$, fix $w_\Lambda\in W_\zeta$ with $w_\Lambda\cdot\Lambda_0=\Lambda$ and put $\la_\Lambda:=w_\Lambda\cdot\la_0$. Given $w\in W_\zeta$, the element $u:=(ww_\Lambda)^{-1}w_{w\cdot\Lambda}$ stabilizes $\Lambda_0$, so $\kappa:=u\cdot\la_0-\la_0\in\Z\Phi(\mf l_\zeta)$, and therefore
\[
\la_{w\cdot\Lambda}-w\cdot\la_\Lambda=(ww_\Lambda)\cdot(\la_0+\kappa)-(ww_\Lambda)\cdot\la_0=(ww_\Lambda)\kappa\in\Z\Phi(\mf l_\zeta).
\]
Thus these representatives have the required compatibility. Finally, $w\gamma-\gamma\in\Z\Phi(\mf l_\zeta)$ for $\gamma\in Q$ and every root is an integral weight for the even part. Since the parity homomorphism vanishes on this even root lattice, \eqref{eq::i-la-def} gives $i_{w\cdot\la}=i_\la$.
\end{proof}

Let $\chi^{\mf l}_\la : Z(\mf l_\zeta)\rightarrow \C$ be the central character of the Verma $\mf l_\zeta$-module $M_{\mf l_\zeta}(\la)$ with highest weight $\la\in \h^\ast$. Following \cite[Section 3.1]{C21} and incorporating the parity shift $i_\la \in \{0, 1\}$ from \eqref{eq::i-la-def}, we define the \emph{standard Whittaker module} over $\tg$ by
\begin{align}
&M(\la,\zeta): = \Pi^{i_\la}\Ind_{\tp}^{\tg}Y(\zeta,\chi^{\mf l}_\la),
\end{align}
where $Y(\zeta,\chi^{\mf l}_\la): = \Ind_{U(\mf n_{\mf l_\zeta})Z(\mf l_\zeta)}^{U(\mf l_\zeta)}\C_{\zeta,\chi^{\mf l}_\la}$ denotes Kostant's simple Whittaker $\mf l_\zeta$-module from \cite{Ko78} viewed as a purely even module, extended to a $\tp$-module via $\tu \cdot Y(\zeta, \chi^{\mf l}_\la) = 0$. Here, $\C_{\zeta,\chi^{\mf l}_\la}$ denotes the one-dimensional purely even $Z(\mf l_\zeta)U(\mf n_{\mf l_\zeta})$-module associated with $\zeta|_{\mf n_{\mf l_\zeta}}$ and $\chi^{\mf l}_\la$. Every object in $\tN(\zeta)$ has finite length. Let $L(\la,\zeta)$ denote the unique simple top of $M(\la,\zeta)$. 
We use the compatible representatives from Lemma~\ref{lem::compatible-parity-representatives}.   With these parity conventions, \cite[Theorem 6]{C21} gives, for any $\la,\mu\in\mf h^*$, \begin{align} \label{eq::clsstdWhittaker}
&L(\lambda, \zeta) \cong L(\mu, \zeta) \Leftrightarrow M(\lambda, \zeta) \cong M(\mu, \zeta) \Leftrightarrow \chi^{\mf l}_\la = \chi^{\mf l}_\mu \Leftrightarrow W_\zeta \cdot \lambda = W_\zeta \cdot \mu.
\end{align}
By \cite[Theorem 6]{C21}, $\{L(\la, \zeta), \Pi L(\la, \zeta) \mid \la \in \mf h^\ast\}$ is a complete set of simple objects in $\tN(\zeta)$. Moreover, $L(\la,\zeta)$ is not isomorphic to $\Pi L(\mu,\zeta)$, for any $\la,\mu\in\mf h^\ast$. Indeed, a grading element defining \eqref{eq::parabolic-decomp} has degree zero on $\mf l_\zeta$ and positive degrees on $\tu$. It follows by the PBW theorem that this element acts semisimply on $L(\la,\zeta)$ and that its eigenspace for the highest eigenvalue is isomorphic to $\Pi^{i_\la}Y(\zeta,\chi^{\mf l}_\la)$ as an $\mf l_\zeta$-module. Therefore, an isomorphism $L(\la,\zeta)\cong\Pi L(\mu,\zeta)$ would imply that $\chi^{\mf l}_\la=\chi^{\mf l}_\mu$ and $i_\la\neq i_\mu$, which contradicts \eqref{eq::clsstdWhittaker} and Lemma~\ref{lem::compatible-parity-representatives}.

\subsection{The Backelin functor $\Gamma_\zeta$} \label{subsec::Backelin}
For any $\tg$-module $M \in \tg\sMod$, we define the $\tg$-submodule
\[
M_\zeta := \{m \in M \mid \text{for any } x \in \mf n,\ (x - \zeta(x))^k m = 0 \text{ for } k \gg 0\},
\]
consisting of all vectors in $M$ on which $x - \zeta(x)$ acts locally nilpotently for all $x \in \mf n$. In this subsection, we recall the exact \textit{Backelin functor} $\Gamma_\zeta(\_) : \tO \to \tN(\zeta)$ introduced in \cite[Section 3]{B97} for reductive Lie algebras and extended to Lie superalgebras in \cite[Section 5.2]{C21} and \cite[Section 3.1]{CC22}.

For a module $M\in \tO$, denote by $\ov{M} := \prod_{\la \in \h^\ast} M_\la$
the completion of $M$ with respect to its weight spaces, which naturally carries a $\tg$-module structure. The \emph{Backelin functor} $\Gamma_\zeta : \tO \to \tN(\zeta)$ is then defined on objects by $\Gamma_\zeta(M) := (\ov{M})_\zeta.$ Under $\tO=\tO^+\oplus\Pi\tO^+$, this functor acts componentwise and satisfies $\Gamma_\zeta(\Pi M)\cong\Pi\Gamma_\zeta(M)$. The following lemma summarizes the fundamental properties of $\Gamma_\zeta$ from \cite[Section 5.2]{C21} and \cite[Proposition 4 and Theorem 6]{CC22}:
\begin{lem} \label{lem::BackelinF}
The functor $\Gamma_\zeta : \tO \to \tN(\zeta)$ is exact, and satisfies the following properties for all $\la, \mu \in \mf h^\ast$:
\begin{enumerate}[(i)]
\item For any $w \in W_\zeta$, there is an isomorphism
\begin{align*}
\Gamma_\zeta(M(w\cdot \lambda)) &\cong M(\lambda, \zeta).
\end{align*}
\item On simple modules $L(\mu) \in \tO$, we have
\[
\Gamma_\zeta(L(\mu)) \cong \begin{cases}
L(\mu, \zeta), & \text{if } \mu \text{ is } \mf l_\zeta\text{-antidominant}, \\
0, & \text{otherwise}.
\end{cases}
\]
\item[(iii)] For any $\la, \mu \in \h^\ast$, we have
\begin{align} \label{eq::BackelinF2}
[M(\la,\zeta): L(\mu,\zeta)] = \sum_{\substack{\nu \in W_\zeta \cdot \mu \\ \nu \text{ } \mf l_\zeta\text{-antidominant}}} [M(\la): L(\nu)].
\end{align}
\end{enumerate}
\end{lem}

\subsection{Indecomposable blocks of $\tN(\zeta)$} \label{subsec::blocks}
Retaining the notation and setup from Section~\ref{subsec::MMS}, we recall the equivalence relation $\sim$ on $\h^\ast$, the equivalence classes $[\la]$ and the Serre subcategories $\tN(\zeta)_{[\la]}$ and $\Pi\tN(\zeta)_{[\la]}$ of $\tN(\zeta)$ from Section~\ref{subsubsec::intro-blocks}. For $\la,\mu\in\h^\ast$, we write $\la \leadsto \mu$ if $[M(\la,\zeta): L(\mu, \zeta)]\neq 0$. In this notation, $\sim$ is the minimal equivalence relation on $\h^\ast$ such that $\la \sim \mu$ whenever $\la \leadsto \mu$. We also write $L(\la, \zeta) \sim L(\mu, \zeta)$ whenever $\la \sim \mu$.

\subsection{Extensions in abelian categories and Tor/Ext functors} \label{subsect::11}
For objects $M, N$ of a $\C$-linear abelian category $\mc C$, we denote by $\Ext^d_{\mc C}(M,N)$ the Yoneda extension group of degree $d$, formed by the equivalence classes of exact sequences $0 \to N \to X_1 \to \cdots \to X_d \to M \to 0$ in $\mc C$ under the Baer sum. If $\mc C$ has enough projective objects, it is computed by $\Hom_{\mc C}(P_\bullet, N)$ for any projective resolution $P_\bullet \to M$; see, e.g., \cite[Section 3.4]{W94}.

Recall that, for a Lie superalgebra $\mf a$, we define $\mf a\sMod:=U(\mf a)\sMod$ and
$\rsMod{}\mf a:=\rsMod{}U(\mf a)$.
For $d\in\Z_{\ge0}$, we use the functors
\begin{align}
&\operatorname{Tor}_d^{\mf a}(\_,\_):
\rsMod{}\mf a\times\mf a\sMod\longrightarrow\C\sMod,\\
&\Ext^d_{\mf a}(\_,\_):=\Ext^d_{\mf a\sMod}(\_,\_):
(\mf a\sMod)^{\rm op}\times\mf a\sMod\longrightarrow\mathrm{Vect}_{\C}.
\end{align}
Here $\mathrm{Vect}_{\C}$ denotes the category of complex vector spaces. We may note that $\operatorname{Tor}_d^{\mf a}$ takes values in $\Z_2$-graded vector spaces, whereas $\Ext^d_{\mf a}$ is computed with even morphisms. For an associative algebra $A$, we denote by $\Ext_A$ and $\operatorname{Tor}^A$ the usual functors for ordinary $A$-modules; see \cite[Chapter 3]{W94}.

While $\tN(\zeta)$ has a rich representation theory, it fails in general to possess enough projective objects. Our primary strategy for proving Theorem~\ref{main::thmA} and studying higher extensions in $\tN(\zeta)$ is to reduce the computation of extension groups in $\tN(\zeta)$ to those in $\tg\sMod$ via the following extension fullness result, which follows from \cite[Corollary 13]{CC23_2} by restricting to the direct summand $\tN(\zeta)$ of the Whittaker category considered there:
\begin{lem} \label{lem::extfull}
The category $\tN(\zeta)$ is extension full in $\tg\sMod$, that is, for all $M,N\in \tN(\zeta)$ and all $d\in \Z_{\geq 0}$, we have a canonical isomorphism
\begin{align}
&\Ext^d_{\tN(\zeta)}(M,N) \cong \Ext^d_{\tg}(M,N).
\end{align}
\end{lem} When $\tg=\g$ is a semisimple Lie algebra, this result has been proved by Coulembier and Mazorchuk in \cite[Theorem~2]{CM15}. For $\zeta=0$ and $\tg$ a basic classical Lie superalgebra, it was established in \cite[Theorem~25]{CM15b}.

When $\tg$ is a reductive Lie algebra or a basic classical Lie superalgebra, to compute $\Ext^d_{\tg}$ via $\operatorname{Tor}_d^{\tg}$, let $\tau: \tg\rightarrow \tg$ be the Chevalley   super anti-automorphism of $\tg$ satisfying $\tau|_{\mf h} = \id_{\mf h}$ and $\tau(\tg^\alpha) = \tg^{-\alpha}$ for all $\alpha \in \Phi$.
It induces a super anti-automorphism $\tau: U(\tg)\rightarrow U(\tg)$ acting as the identity on $Z(\tg)$ and $Z(\g)$. Also, we let $S: U(\tg)\rightarrow U(\tg)$ denote the {\em antipode} of $U(\tg)$ induced by the principal super anti-automorphism $x\mapsto -x$ for $x\in \tg$.

For any $M\in \tg\sMod$, we set $M^\ast: = \Hom_\C(M,\C)$ to be the full dual representation of $M$ with action of homogeneous $r\in U(\tg)$ given by $(rf)(m) = (-1)^{|r||f|}f(S(r)m)$ for homogeneous $f\in M^\ast$ and $m\in M$. Also, let $M^t\in \rsMod{}\tg$ denote the right $\tg$-module with the same underlying superspace as $M$, equipped with the right $U(\tg)$-action given by $m\cdot r=(-1)^{|m||r|}S(r)m$ for homogeneous $r\in U(\tg)$ and $m\in M$. Finally, we define $M^\omega$ to be the left $\tg$-module with the same underlying superspace and the new $U(\tg)$-action twisted by the even automorphism $S\circ \tau$, that is, $x\cdot m= -\tau(x)m$ for any $x\in \tg$ and $m\in M^\omega$. Note that for $M = \bigoplus_{\nu \in \mf h^\ast} M_\nu \in \tO$, the restricted dual $M^\vee := \bigoplus_{\nu \in \mf h^\ast} (M^\omega_\nu)^\ast \subset M^{\omega, \ast}$ belongs to $\tO$ and has the same composition factors as $M$. In particular, $M(\mu)^\vee$ is the dual Verma module in $\tO$ with simple socle $L(\mu)$, and its weight-space completion is $\ov{M(\mu)^\vee} = \prod_{\nu \in \mf h^\ast} (M(\mu)^\omega_\nu)^\ast = M(\mu)^{\omega, \ast}$.

We shall use the following standard dualities.
\begin{lem} \label{lem::ExtTor}
Suppose that $\tg$ is a reductive Lie algebra or a basic classical Lie superalgebra. Let $M,N\in \tg\sMod$ and $d\in \Z_{\geq 0}$. Then we have isomorphisms
\begin{align}
&\operatorname{Tor}^{\tg}_d(M^t,N)\cong \operatorname{Tor}^{\tg}_d(\C,M\otimes N)\cong \operatorname{Tor}^{\tg}_d(N^t,M), \\
&\operatorname{Tor}^{\tg}_d(M^{\omega,t},N)\cong \operatorname{Tor}^{\tg}_d(M^t,N^{\omega}), \\
&{\Ext}_{\tg}^d(M,N^\ast)\cong \big(\operatorname{Tor}^{\tg}_d(M^t,N)_\oa\big)^\ast.
\end{align}
\end{lem}
For Lie algebras, the first and the third lines of Lemma~\ref{lem::ExtTor} are \cite[Lemma~3.1.13(1) and~(3)]{Ku02}, and the second line follows by \cite[Lemmas~3.1.9 and~3.3.3]{Ku02}. The same arguments apply in the $\Z_2$-graded setting. For the first line, we may note that $M^t\otimes_{U(\tg)}N$ is the space of $\tg$-coinvariants of $M\otimes N$ and that $P\otimes N$ is projective in $\tg\sMod$ for every projective object $P$. For the second line, we use in addition that the square of the automorphism $S\circ\tau$ of $U(\tg)$ sends every homogeneous element $x\in\tg$ to $(-1)^{|x|}x$, so that the twists of a module by $S\circ\tau$ and by its inverse are isomorphic. The third line follows by applying the tensor-Hom adjunction
\[
\Hom_{\tg\sMod}(P_\bullet, N^\ast) \cong \Hom_{\C}\big((P_\bullet^t \otimes_{U(\tg)} N)_\oa, \C\big)
\]
to a projective resolution $P_\bullet \to M$ in $\tg\sMod$. In particular, the even part of $\operatorname{Tor}$ appears in the third line, since $\Ext^d_{\tg}$ is computed with even morphisms.

\section{Blocks and linkages in the Whittaker category $\tN(\zeta)$} \label{sec::proof-thmA}
This section is devoted to the proofs of Theorem~\ref{main::thmA} and Corollary~\ref{cor::thmA-blocks}. Throughout this section, we assume that $\tg$ is a reductive Lie algebra or a basic classical Lie superalgebra, and retain the notation and setup from Section~\ref{subsec::MMS}. In particular, we assume that $\mf l_\zeta$ is a Levi subalgebra of $\tg$ as in \eqref{eq::parabolic-decomp}.

\subsection{An $\Ext^1$-vanishing result}
The goal of this subsection is to establish an $\Ext^1$-vanishing result for standard Whittaker modules and completed dual Verma modules. We begin with the following lemma.
\begin{lem} \label{lem::maxN}
For any $\mu\in \h^\ast$, the $\tg$-module $M(\mu)^{\omega,\ast}$ contains a unique maximal submodule belonging to $\tN(\zeta)$. Moreover,  $M(\mu)_\zeta^{\omega,\ast} = \Gamma_\zeta(M(\mu)^\vee)$ has the same composition factors as $M(\mu, \zeta)$. If $\mu$ is $\mf l_\zeta$-antidominant, then $M(\mu)^{\omega, \ast}_\zeta$ contains a submodule isomorphic to $L(\mu, \zeta)$.
\end{lem}
\begin{proof}
Since the weight-space completion of the dual Verma module $M(\mu)^\vee \in \tO$ is $\ov{M(\mu)^\vee} = M(\mu)^{\omega, \ast}$, the maximal submodule $M(\mu)^{\omega, \ast}_\zeta$ of $M(\mu)^{\omega, \ast}$ on which $x - \zeta(x)$ acts locally nilpotently for all $x \in \mf n$ coincides with $\Gamma_\zeta(M(\mu)^\vee)$, which lies in $\tN(\zeta)$ by Lemma~\ref{lem::BackelinF}; see also \cite{B97, CC22}. Since $M(\mu)^\vee$ and $M(\mu)$ have the same composition factors in $\tO$ and $\Gamma_\zeta$ is exact, $M(\mu)^{\omega, \ast}_\zeta = \Gamma_\zeta(M(\mu)^\vee)$ and $M(\mu, \zeta) \cong \Gamma_\zeta(M(\mu))$ have the same composition factors in $\tN(\zeta)$. Finally, if $\mu$ is $\mf l_\zeta$-antidominant, applying the exact functor $\Gamma_\zeta$ to the socle embedding $L(\mu) \hookrightarrow M(\mu)^\vee$ yields an embedding $L(\mu, \zeta) \cong \Gamma_\zeta(L(\mu)) \hookrightarrow \Gamma_\zeta(M(\mu)^\vee) = M(\mu)^{\omega, \ast}_\zeta$ by Lemma~\ref{lem::BackelinF}(ii); see also the proof of \cite[Theorem 6]{CC22}.
\end{proof}

\begin{prop} \label{prop::incluExt}
For $\la,\mu\in\h^*$ and $s\in\{0,1\}$, we have an inclusion
\begin{align}
&\Ext^1_{\tg}(M(\la,\zeta),\Pi^s M(\mu)^{\omega,\ast}_\zeta) \hookrightarrow \Ext^1_{\tg}(M(\la,\zeta),\Pi^s M(\mu)^{\omega,\ast}).
\end{align}
\end{prop}

\begin{proof}
Put $B=M(\mu)^{\omega,*}$, $B_\zeta=\Gamma_\zeta(M(\mu)^\vee)$, and $C_\mu=B/B_\zeta$. Since $\tN(\zeta)$ is closed under extensions in $\tg\sMod$, it follows by Lemma~\ref{lem::maxN} that no non-zero submodule $T\subset C_\mu$ belongs to $\tN(\zeta)$. The same is true after applying $\Pi^s$. Consequently, $\Hom_{\tg\sMod}(M(\la,\zeta),\Pi^s C_\mu)=0$, and the long exact sequence of $0\to\Pi^s B_\zeta\to\Pi^s B\to\Pi^s C_\mu\to0$ gives the asserted injection.
\end{proof}

The following is the first main result in this subsection:
\begin{thm} \label{thm::ExtMM}
Let $\la,\mu\in\h^*$ be arbitrary. Then we have
\begin{align}
&\Ext^1_{\tg}(M(\la,\zeta), \Pi M(\mu)^{\omega,\ast}) = 0,
\end{align}
and if $\chi^{\mf l}_\la\neq \chi^{\mf l}_\mu$, then we also have
\begin{align}
&\Ext^1_{\tg}(M(\la,\zeta), M(\mu)^{\omega,\ast})= 0.
\end{align}
\end{thm}
\begin{proof}
First, assume that $\tg = \g = \mf l_\zeta$ is a reductive Lie algebra, that $\zeta$ is non-singular and that $\chi^{\mf l}_\la\neq \chi^{\mf l}_\mu$. In this case, we have $\mf l_\zeta =\g$, $M(\la,\zeta) = Y(\zeta, \chi^{\mf l}_\la) = L(\la,\zeta)$, and $M(\mu)$ is the Verma module of highest weight $\mu$. Let $R=U(\mf n)Z(\g)\subseteq U(\g)$. Then $R\cong U(\mf n)\otimes Z(\g)$ and any finite-dimensional simple $R$-module of Whittaker type $\zeta$ is of the form $\C_{\zeta,\xi}$, for some central character $\xi$ of $U(\g)$. By \cite[Proposition 9]{CM15}, applied to the semisimple Lie algebra $[\g,\g]$, the algebra $U([\g,\g])$ is free both as a left and a right module over $U(\mf n)Z([\g,\g])$. Since $U(\g)\cong U([\g,\g])\otimes U(\mf z(\g))$ and $R\cong U(\mf n)Z([\g,\g])\otimes U(\mf z(\g))$, it follows that $U(\g)$ is free both as a left and a right $R$-module. Therefore, the induction functor $\Ind_R^{U(\g)}(\_): R\sMod\rightarrow U(\g)\sMod$ is exact. We calculate
$$\begin{array}{rcl}
\Ext^1_\g(L(\la,\zeta), M(\mu)^{\omega,\ast}) &
\overset{\text{by Lemma~\ref{lem::ExtTor}}}{\cong} & \operatorname{Tor}_1^\g(L(\la,\zeta)^t, M(\mu)^{\omega})^\ast \\
&\overset{\text{by adjunction}}{\cong}&\operatorname{Tor}_1^R(\C_{\zeta,\chi^{\mf l}_\la}^t, \Res^{U(\g)}_{R}M(\mu)^{\omega})^\ast.
\end{array}$$

We shall show that $\operatorname{Tor}_1^R(\C_{\zeta,\chi^{\mf l}_\la}^t, \Res^{U(\g)}_{R}M(\mu)^{\omega})=0$. Define the maximal ideals $I_\la:= \ker(\chi^{\mf l}_\la\circ S)$ and $I_\mu:= \ker(\chi^{\mf l}_\mu\circ S)$ of $Z(\g)$, and let $\C_{-\zeta}$ denote the one-dimensional right $U(\mf n)$-module given by $\zeta \circ S = -\zeta$. Then $\C_{\zeta,\chi^{\mf l}_\la}^t\cong \C_{-\zeta}\otimes Z(\g)/I_\la$, and since $\tau$ acts trivially on $Z(\g)$,
\[
\Res^{U(\g)}_{R} M(\mu)^\omega\cong U(\mf n)\otimes Z(\g)/I_\mu \cong R\otimes_{Z(\g)} Z(\g)/I_\mu.
\]
As $R$ is free over $Z(\g)$, applying $R\otimes_{Z(\g)}-$ to a projective resolution of $Z(\g)/I_\mu$ over $Z(\g)$ yields a projective resolution of $R\otimes_{Z(\g)} Z(\g)/I_\mu$ over $R$, whence
\[
\operatorname{Tor}_n^R\big(\C_{\zeta,\chi^{\mf l}_\la}^t,\, R\otimes_{Z(\g)} Z(\g)/I_\mu\big)\cong \operatorname{Tor}_n^{Z(\g)}\big(Z(\g)/I_\la,\, Z(\g)/I_\mu\big), \text{ for }n \ge 0.
\]
The right-hand side is annihilated by $I_\la+I_\mu$. Since $I_\la$ and $I_\mu$ are distinct maximal ideals, we have $I_\la+I_\mu=Z(\g)$, and so the right-hand side vanishes. This proves the second assertion in the case when $\tg = \g = \mf l_\zeta$ is a reductive Lie algebra and $\zeta$ is non-singular.

Now, we return to a general $\tg$ and an arbitrary character $\zeta$. Let $M_{\mf l_\zeta}(\mu)$ be the purely even Verma module over the reductive Lie algebra $\mf l_\zeta \subseteq \g$ with highest weight $\mu$. Note that since $\tau(\tu) = \tu^-$ and $\Res_{\tp^-}^{\tg} M(\mu) \cong \Ind_{\mf l_\zeta}^{\tp^-}(\Pi^{i_\mu} M_{\mf l_\zeta}(\mu))$, we have
\[
\Res_{\tp}^{\tg} M(\mu)^\omega \cong \Ind_{\mf l_\zeta}^{\tp}\big(\Pi^{i_\mu} M_{\mf l_\zeta}(\mu)^\omega\big).
\]
The inducing module $Y(\zeta,\chi^{\mf l}_\la)$ is regarded as a $\tp$-module with trivial action of $\tu$. For $s\in\{0,1\}$, we calculate
\begin{align*}
\operatorname{Ext}^1_{\tg}\big(M(\lambda, \zeta), \Pi^s M(\mu)^{\omega, \ast}\big)
&\overset{\text{Lemma~\ref{lem::ExtTor}}}{\cong} \Big(\operatorname{Tor}_1^{\tg} \big(M(\lambda, \zeta)^t, \Pi^s M(\mu)^\omega\big)_\oa\Big)^\ast \\
&\overset{\text{adjunction}}{\cong} \Big(\operatorname{Tor}_1^{\tp} \big((\Pi^{i_\la} Y(\zeta,\chi^{\mf l}_{\lambda}))^t, \Res^{\tg}_{\tp} \Pi^s M(\mu)^\omega\big)_\oa\Big)^\ast \\
&\overset{\text{adjunction}}{\cong} \Big(\operatorname{Tor}_1^{\mf l_{\zeta}} \big((\Pi^{i_\la} Y( \zeta, \chi^{\mf l}_\la))^t, \Pi^{s + i_\mu} M_{\mathfrak{l}_{\zeta}}(\mu)^\omega\big)_\oa\Big)^\ast.
\end{align*}
When $\chi^{\mf l}_\la \neq \chi^{\mf l}_\mu$, the right-hand side vanishes for both $s = 0$ and $s = 1$ by the special case established above for $\mf l_\zeta$-modules. When $\chi^{\mf l}_\la = \chi^{\mf l}_\mu$ and $s = 1$, we have $W_\zeta \cdot \la = W_\zeta \cdot \mu$ and hence $i_\la = i_\mu$. Since $U(\mf l_\zeta)$ is purely even while $(\Pi^{i_\la} Y(\zeta, \chi^{\mf l}_\la))^t$ and $\Pi^{1 + i_\la} M_{\mf l_\zeta}(\mu)^\omega$ are concentrated in opposite parities $\ov{i}_\la$ and $\ov{i}_\la + \ob$, the space $\operatorname{Tor}_1^{\mf l_\zeta}\big((\Pi^{i_\la} Y(\zeta, \chi^{\mf l}_\la))^t, \Pi^{1 + i_\la} M_{\mf l_\zeta}(\mu)^\omega\big)$ is concentrated in odd parity and therefore has zero even part. This completes the proof.
\end{proof}

The following is an immediate consequence of Proposition~\ref{prop::incluExt} and Theorem~\ref{thm::ExtMM}.
\begin{cor} \label{cor::ExtMM}
Let $\la,\mu\in\h^*$ be arbitrary. Then $\Ext^1_{\tg}(M(\la,\zeta), \Pi M(\mu)^{\omega,\ast}_\zeta) = 0.$ Moreover, if $\chi^{\mf l}_\la\neq \chi^{\mf l}_\mu$, then we have $\Ext^1_{\tg}(M(\la,\zeta), M(\mu)^{\omega,\ast}_\zeta)= 0.$
\end{cor}

\subsection{Linkages and blocks in $\tN(\zeta)$} In this subsection, we apply Theorem~\ref{thm::ExtMM} to study the linkage relation in $\tN(\zeta)$ and establish Theorem~\ref{main::thmA} and Corollary~\ref{cor::thmA-blocks}. Recall from \eqref{eq::clsstdWhittaker} that $L(\la,\zeta)\cong L(\sigma\cdot\la,\zeta)$, for $\sigma\in W_\zeta$, so that every simple object of $\tN(\zeta)$ is isomorphic to $L(\la,\zeta)$ or $\Pi L(\la,\zeta)$ for some $\mf l_\zeta$-antidominant weight $\la$. Since every object of $\tN(\zeta)$ has finite length and each standard Whittaker module $M(\la, \zeta)$ is indecomposable, Theorem~\ref{main::thmA} is a direct consequence of the following $\Ext^1$-vanishing theorem between simple objects from distinct $\sim$-equivalence classes:
\begin{thm} \label{thm::ExtLL}
Let $\la, \mu\in \h^\ast$ be $\mf l_\zeta$-antidominant. Then $\Ext^1_{\tN(\zeta)}(L(\la,\zeta), \Pi L(\mu,\zeta)) = 0.$ Moreover, if $\mu \notin [\la]$, then we have $\Ext^1_{\tN(\zeta)}(L(\la,\zeta), L(\mu,\zeta))= 0.$
\end{thm}
\begin{proof}
By Lemma~\ref{lem::maxN}, the maximal submodule $M(\mu)^{\omega,\ast}_\zeta = \Gamma_\zeta(M(\mu)^\vee)$ of $M(\mu)^{\omega,\ast}$ belonging to $\tN(\zeta)$ contains a submodule isomorphic to $L(\mu, \zeta)$ and has the same composition factors as $M(\mu, \zeta)$. Since $M(\mu), M(\mu)^\vee \in \tO^+$, it follows that all of these composition factors are of the form $L(\nu, \zeta)$. 
For $s \in \{0, 1\}$, consider the short exact sequences
\begin{gather*}
0\rightarrow X\rightarrow M(\la,\zeta) \rightarrow L(\la,\zeta)\rightarrow 0,\\
0\rightarrow \Pi^s L(\mu,\zeta)\rightarrow \Pi^s M(\mu)^{\omega,\ast}_\zeta\rightarrow \Pi^s Y\rightarrow 0
\end{gather*}
in $\tg\sMod$. Suppose either that $s = 1$ with $\la, \mu$ arbitrary or that $s = 0$ and $\mu \not\in [\la]$. In both cases, $M(\la,\zeta)$ and $\Pi^s M(\mu)^{\omega, \ast}_\zeta$ share no common composition factors and $\chi^{\mf l}_\la \neq \chi^{\mf l}_\mu$ when $s = 0$ by \eqref{eq::clsstdWhittaker}, so $\Hom_{\tg\sMod}(L(\la,\zeta), \Pi^s Y) = \Hom_{\tg\sMod}(X, \Pi^s M(\mu)^{\omega,\ast}_\zeta) = 0$. The associated long exact sequences therefore give injections
\[
\begin{aligned}
\Ext^1_{\tg}(L(\la,\zeta),\Pi^s L(\mu,\zeta)) &\hookrightarrow \Ext^1_{\tg}(L(\la,\zeta),\Pi^s M(\mu)^{\omega,\ast}_\zeta) \\
&\hookrightarrow \Ext^1_{\tg}(M(\la,\zeta),\Pi^s M(\mu)^{\omega,\ast}_\zeta),
\end{aligned}
\]
and the last group vanishes by Corollary~\ref{cor::ExtMM}. Hence, by Lemma~\ref{lem::extfull},
\[
\Ext^1_{\tN(\zeta)}(L(\la,\zeta),\Pi^s L(\mu,\zeta)) = \Ext^1_{\tg}(L(\la,\zeta),\Pi^s L(\mu,\zeta)) = 0.
\]
This completes the proof.
\end{proof}

\begin{lem}\label{lem::Levi-antidominant-descent}For every $\nu\in\mf h^*$ there exist $r\ge0$ and
positive roots $\beta_1,\ldots,\beta_r
\in\Phi^+(\mf l_\zeta)$ such that, with $\nu_0=\nu$ and $\nu_i=s_{\beta_i}\cdot\nu_{i-1}$,
\[
\langle\nu_{i-1}+\rho,\beta_i^\vee\rangle\in\Z_{>0},\qquad
\nu_r\text{ is }\mf l_\zeta\text{-antidominant}.
\]
There is a homomorphism of Verma modules $M(\nu_r)\to M(\nu)$ whose value on a highest weight generator is $p v_\nu$ for a non-zero $p\in U(\mf n^-\cap\mf l_\zeta)$, where $v_\nu$ denotes a highest weight generator of $M(\nu)$. Left multiplication by $p$ on $U(\tn^-)$ is injective.
\end{lem} 
\begin{proof}
Let $\rho_{\mf l_\zeta}$ be the Weyl vector of
$\mf l_\zeta$. Since $\rho-\rho_{\mf l_\zeta}$ is
$W_\zeta$-invariant, the dot action of $W_\zeta$
agrees with the dot action defined with respect to $\rho_{\mf l_\zeta}$.

We construct the weights $\nu_i$ inductively, starting from $\nu_0:=\nu$. Suppose that $\nu_{i-1}$ is not $\mf l_\zeta$-antidominant. Then there exists $\beta_i\in\Phi^+(\mf l_\zeta)$ such that $\langle\nu_{i-1}+\rho,\beta_i^\vee\rangle\in\Z_{>0}$, and we set $\nu_i:=s_{\beta_i}\cdot\nu_{i-1}$. Since each difference $\nu_{i-1}-\nu_i$ is a positive integral multiple of the positive root $\beta_i$, the weights $\nu_i$ are pairwise distinct. As they all lie in the finite set $W_\zeta\cdot\nu$, this procedure terminates at an $\mf l_\zeta$-antidominant weight $\nu_r$.

Composing the corresponding embeddings of Verma modules over $\mf l_\zeta$ (see, e.g., \cite[Theorem~4.6]{Hu08}) and applying
the exact parabolic induction functor yields the asserted
homomorphism, with
$0\ne p\in U(\mf n^-\cap\mf l_\zeta)$.
These maps respect the parity convention by
Lemma~\ref{lem::compatible-parity-representatives}.
Finally, the PBW theorem implies that $U(\tn^-)$ is
free as a left module over the domain
$U(\mf n^-\cap\mf l_\zeta)$.
Hence left multiplication by $p$ is injective.
\end{proof}

\begin{cor} \label{cor::N-to-O}
If $\la, \mu \in \mf h^\ast$ satisfy $\la \sim \mu$ in $\tN(\zeta)$, then $\chi_\la = \chi_\mu$ and there exists an $\mf l_\zeta$-antidominant weight $\mu' \in W_\zeta \cdot \mu$ such that $\la - \mu' \in \Z\Phi$.
\end{cor}
\begin{proof}
Suppose first that $\la \leadsto \mu$, that is, $[M(\la, \zeta) : L(\mu, \zeta)] \neq 0$. By Lemma~\ref{lem::BackelinF}(iii), there exists an $\mf l_\zeta$-antidominant weight $\nu \in W_\zeta \cdot \mu$ such that $[M(\la) : L(\nu)] \neq 0$ in $\tO$. Therefore, we have $\chi_\la = \chi_\nu = \chi_\mu$ and $\la - \nu \in Q = \Z\Phi$. We consider the relation on $\mf h^\ast$ defined by the conditions $\chi_\la = \chi_\mu$ and $(\la + Q) \cap (W_\zeta \cdot \mu)\neq\emptyset$. Since $W_\zeta$ stabilizes $Q$ and the central characters of $Z(\tg)$ are invariant under the dot action of $W$, this relation is an equivalence relation. Indeed, to see the symmetry, we may note that $\la-\sigma\cdot\mu\in Q$, for $\sigma\in W_\zeta$, implies $\sigma^{-1}\cdot\la-\mu=\sigma^{-1}(\la-\sigma\cdot\mu)\in Q$. Consequently, if $\la \sim \mu$, then we have $\chi_\la = \chi_\mu$ and $\la - \mu'' \in Q$, for some $\mu'' \in W_\zeta \cdot \mu$. Let $\mu'$ be the unique $\mf l_\zeta$-antidominant weight in $(W_\zeta \cap W_{\mu''}) \cdot \mu'' \subseteq (\mu'' + \Z\Phi_\oa) \cap (W_\zeta \cdot \mu)$. Then we have $\la - \mu' \in \Z\Phi$. This completes the proof.
\end{proof}

The proof of the following proposition relies on the existence of certain homomorphisms between Verma modules, which we now record for an arbitrary triangular decomposition \eqref{eq::tridec}. For $\la\in\h^\ast$, we set
\begin{align*}
A(\la):={}&\{\alpha\in\Phi_\oa^+\mid \tfrac{1}{2}\alpha\notin\Phi_\ob,~\langle\la+\rho,\alpha^\vee\rangle\in\Z_{>0}\}\\
&\cup\{\alpha\in\Phi_\oa^+\mid \tfrac{1}{2}\alpha\in\Phi_\ob,~\langle\la+\rho,\alpha^\vee\rangle\in\tfrac{1}{2}+\Z_{\ge0}\},\\
B(\la):={}&\{\gamma\in\Phi_\ob^+\mid \langle\gamma,\gamma\rangle=0,~\langle\la+\rho,\gamma\rangle=0\}.
\end{align*}
When $\tg$ is a reductive Lie algebra, the following lemma is a classical theorem of Verma; see, e.g., \cite[Theorem~4.6]{Hu08}.
\begin{lem}\label{lem::Verma-hom}
Let $\la\in\h^\ast$. Then there is a non-zero homomorphism $M(s_\alpha\cdot\la)\to M(\la)$, for any $\alpha\in A(\la)$, and there is a non-zero homomorphism $M(\la-\gamma)\to M(\la)$, for any $\gamma\in B(\la)$.
\end{lem}
\begin{proof}
Set $Q^+:=\Z_{\ge0}\Phi^+$. For $\eta\in Q^+$, let $S_\eta$ be the set of all $\mu\in\h^\ast$ such that $M(\mu)$ contains a non-zero vector of weight $\mu-\eta$ annihilated by $\tn$. We identify $M(\mu)$ with $U(\tn^-)$ as a vector space, for each $\mu\in\h^\ast$, and denote by $U(\tn^-)_{-\eta}$ the weight space of weight $-\eta$ with respect to the adjoint action of $\h$. Under this identification, each root vector of $\tn$ of weight $\beta$ defines a linear map from the finite-dimensional space $U(\tn^-)_{-\eta}$ to $U(\tn^-)_{-\eta+\beta}$ whose matrix entries are polynomial functions of $\mu$. Since $S_\eta$ consists of the weights $\mu$ for which these maps have a non-zero common kernel, it is Zariski closed in $\h^\ast$. Furthermore, since every element of $U(\tn^-)_{-\eta}$ has parity $d(\eta)$, it follows by \eqref{eq::i-la-def} that, for $\mu\in S_\eta$, every such vector gives rise to a non-zero homomorphism $M(\mu-\eta)\to M(\mu)$.

Let $\alpha\in A(\la)$. Set $m:=\langle\la+\rho,\alpha^\vee\rangle$ and $H:=\{\mu\in\h^\ast\mid\langle\mu+\rho,\alpha^\vee\rangle=m\}$, so that $s_\alpha\cdot\mu=\mu-m\alpha$ and $m\alpha\in Q^+$, for $\mu\in H$. Following the notation of \cite[Section~3.5]{Go04}, we denote by $H$ the hyperplane attached to the root $\alpha$ and the integer $m$ when $\frac{1}{2}\alpha\notin\Phi_\ob$, and to the odd root $\frac{1}{2}\alpha$ and the odd integer $2m$ otherwise. By \cite[Corollary~4 and Section~3.6]{Go04}, there is a Zariski dense subset $H'$ of $H$ such that, for any $\mu\in H'$, the maximal submodule of $M(\mu)$ is a simple highest weight module of highest weight $\mu-m\alpha$. It follows that $H'\subseteq S_{m\alpha}$. Since $S_{m\alpha}$ is Zariski closed, we obtain $\la\in H\subseteq S_{m\alpha}$, which gives a non-zero homomorphism $M(s_\alpha\cdot\la)\to M(\la)$.

Let $\gamma\in B(\la)$. The same argument applies to the hyperplane $\{\mu\in\h^\ast\mid\langle\mu+\rho,\gamma\rangle=0\}$, on a Zariski dense subset of which the maximal submodule of $M(\mu)$ is a simple highest weight module of highest weight $\mu-\gamma$ by \cite[Corollary~4 and Section~3.6]{Go04}. This completes the proof.
\end{proof}

\begin{rem}\label{rem::sum-formula}
Suppose that $\tg$ is a basic classical Lie superalgebra and that the set of simple roots of the triangular decomposition \eqref{eq::tridec} is distinguished or anti-distinguished in the sense of \cite{Mu17}. Then the Jantzen sum formula in \cite[Theorem~1.11]{Mu17} implies that every composition factor of $M(s_\alpha\cdot\la)$, for $\alpha\in A(\la)$, and the simple module $L(\la-\gamma)$, for $\gamma\in B(\la)$, are composition factors of $M(\la)$; see \cite[Proposition~2.2]{CW22}. These two facts may be used in place of Lemma~\ref{lem::Verma-hom} in the proof of Proposition~\ref{cor::descriptions} below.
\end{rem}

The following proposition is the main step in the proof of Corollary~\ref{cor::thmA-blocks}.
\begin{prop} \label{cor::descriptions}
Let $\la \in \h^\ast$. For any $w \in W_\zeta W_\la$, $k_1,\ldots, k_\ell\in \Z$, and mutually orthogonal isotropic odd roots $\alpha_1,\ldots,\alpha_\ell \in \Phi_\ob$ such that $\langle \la + \rho, \alpha_i \rangle = 0$ for all $1 \le i \le \ell$, we have in $\tN(\zeta)$:
\[
L(\la,\zeta)\sim L\left(w\cdot\Big(\la-\sum_{i=1}^\ell k_i\alpha_i\Big),\zeta\right).
\]
\end{prop}
\begin{proof}
We first show that $L(\la,\zeta)$ and $L(s_\alpha\cdot\la,\zeta)$ lie in the same block for every reflection $s_\alpha\in W_\la$. Let $s_\alpha\in W_\la$ be a reflection, with $s_\alpha\cdot\la\ne\la$. Interchanging the two weights if necessary, we may assume $\langle\la+\rho,\alpha^\vee\rangle>0$. The relevant integrality condition is $\langle\la+\rho,\alpha^\vee\rangle\in\Z_{>0}$ when $\frac{1}{2}\alpha\notin\Phi_\ob$, and $2\langle\la+\rho,\alpha^\vee\rangle\in2\Z_{>0}-1$ otherwise. In other words, we have $\alpha\in A(\la)$. By Lemma~\ref{lem::Verma-hom}, there is a non-zero map $\varphi_0:M(s_\alpha\cdot\la)\to M(\la)$ given on a highest weight generator by $u_0v_\la$, with $0\ne u_0\in U(\tn^-)$ and $v_\la$ a highest weight generator of $M(\la)$. By Lemma~\ref{lem::Levi-antidominant-descent} applied to $\nu=s_\alpha\cdot\la$, there exist an element $\sigma\in W_\zeta$ such that $\sigma s_\alpha\cdot\la$ is $\mf l_\zeta$-antidominant and a homomorphism $M(\sigma s_\alpha\cdot\la)\to M(s_\alpha\cdot\la)$ determined by a non-zero element $p\in U(\mf n^-\cap\mf l_\zeta)$. Since left multiplication by $p$ on $U(\tn^-)$ is injective, the composition of this homomorphism with $\varphi_0$ sends a highest weight generator to $pu_0v_\la\ne0$. Therefore, we have $[M(\la):L(\sigma s_\alpha\cdot\la)]>0$, and it follows by Lemma~\ref{lem::BackelinF}(iii) and \eqref{eq::clsstdWhittaker} that

\[
[M(\la, \zeta): L(s_\alpha\cdot \la,\zeta)] = [M(\la, \zeta): L(\sigma s_\alpha\cdot \la,\zeta)] \ge [M(\la): L(\sigma s_\alpha\cdot\la)] >0.
\]

Next, we show that $L(\la,\zeta)$ and $L(\la -\alpha, \zeta)$ lie in the same block, for any isotropic odd root $\alpha$ such that $\langle \la+\rho, \alpha\rangle=0$. Replacing the pair $(\la,\alpha)$ by $(\la-\alpha,-\alpha)$ if necessary, we may assume that $\alpha \in \Phi_\ob^+$. Because $\mf l_\zeta \subseteq \g$ is a purely even Levi subalgebra of $\tg$, $\tn_\ob = \tu_\ob$ is stable under $\ad\,\mf l_\zeta$, so $W_\zeta$ stabilizes $\Phi_\ob^+ = \Phi(\tu_\ob)$. Let $w' \in W_\zeta$ be such that $w'\cdot \la -w'\alpha = w'\cdot(\la -\alpha)$ is $\mf l_\zeta$-antidominant. It follows by Lemma~\ref{lem::Verma-hom} that, for any $\xi\in\h^\ast$ and any $\gamma\in B(\xi)$, there is a non-zero map $M(\xi-\gamma)\to M(\xi)$. Since $w'\alpha \in \Phi_\ob^+$ and $\langle w'\cdot\la +\rho, w'\alpha \rangle = \langle \la + \rho, \alpha \rangle = 0$, we have
\begin{align*}
[M(\la,\zeta): L(\la-\alpha,\zeta)] &\overset{\text{by \eqref{eq::clsstdWhittaker}}}{=} [M(w'\cdot \la,\zeta): L(w'\cdot\la-w'\alpha,\zeta)] \\
&\overset{\text{by \eqref{eq::BackelinF2}}}{\ge} [M(w'\cdot \la): L(w'\cdot \la -w'\alpha)] > 0.
\end{align*} 

Since $\alpha_1, \dots, \alpha_\ell$ are mutually orthogonal isotropic odd roots with $\langle \la + \rho, \alpha_i \rangle = 0$, we have $\langle (\la - \sum_{j=1}^m k_j \alpha_j) + \rho, \alpha_i \rangle = 0$ for all $1 \le m \le \ell$ and $1 \le i \le \ell$. Applying the second step inductively gives $L(\la, \zeta) \sim L(\nu, \zeta)$ for $\nu := \la - \sum_{i=1}^\ell k_i \alpha_i$. Since $\nu - \la \in Q$ has integer pairings with $\beta^\vee$ for all $\beta \in \Phi_\oa$, we have $W_\nu = W_\la$. Similarly, we have $W_{x\cdot\nu}=W_\nu$, for $x\in W_\nu$. Since $W_\nu$ is generated by reflections, applying the first step repeatedly yields $L(\nu, \zeta) \sim L(w_0 \cdot \nu, \zeta)$ for any $w_0 \in W_\nu = W_\la$. Since $L(\sigma w_0 \cdot \nu, \zeta) \cong L(w_0 \cdot \nu, \zeta)$ for all $\sigma \in W_\zeta$ by \eqref{eq::clsstdWhittaker}, this completes the proof.
\end{proof}

\begin{proof}[Proof of Corollary~\ref{cor::thmA-blocks}]
The implication (c) $\Rightarrow$ (a) follows from Proposition~\ref{cor::descriptions}, while (a) $\Rightarrow$ (b) follows from Corollary~\ref{cor::N-to-O}. Finally, we prove (b) $\Rightarrow$ (c). Let $\mu' = \sigma^{-1} \cdot \mu \in W_\zeta \cdot \mu$, with $\sigma \in W_\zeta$, be such that $\la - \mu' \in \Z\Phi$, and note that $\chi_{\mu'} = \chi_\mu = \chi_\la$. When $\tg=\g$ is a reductive Lie algebra, we have $\Z\Phi=\Z\Phi_\oa$. It follows by \cite[Theorem 1.10(b)]{Hu08} that $\chi_\la=\chi_{\mu'}$ implies $\mu'=w_0\cdot\la$ for some $w_0\in W$. Since $\la-\mu'\in\Z\Phi_\oa$, we have $w_0\la-\la\in\Z\Phi_\oa$, that is, $w_0\in W_\la$; see also \cite[Section 3.4]{Hu08}. Therefore, (c) holds with $\ell=0$ and $w := \sigma w_0 \in W_\zeta W_\la$. When $\tg = \mf{gl}(m|n)$ and $\la, \mu \in \mf h^\ast$ are arbitrary, the same arguments as in the proof of \cite[Proposition 3.3]{CMW13} and in \cite[Section 3.2 and Theorem 3.12]{CMW13} show that $\chi_\la = \chi_{\mu'}$ and $\la - \mu' \in \Z\Phi$ imply $\mu' = w_0 \cdot (\la - \sum_{i=1}^\ell k_i \alpha_i)$ for some $w_0 \in W_\la$ and mutually orthogonal isotropic odd roots $\alpha_i$ orthogonal to $\la + \rho$. We may apply $\sigma \in W_\zeta$ to obtain (c) with $w := \sigma w_0 \in W_\zeta W_\la$. 
It remains to consider the case when $\tg$ is an arbitrary basic classical Lie superalgebra and the weights $\la$ and $\mu$ are integral. By the description of central characters in \cite[Lemma~6.1]{GHSS22} and \cite[Theorem 2.30]{CW12}, we have $\mu'=w_0\cdot\left(\la-\sum_{i=1}^\ell c_i\alpha_i\right),
~\text{ for some } w_0\in W\text{ and } c_i\in\C,$ 
where the $\alpha_i$ are linearly independent, mutually orthogonal isotropic odd roots which are orthogonal to $\la+\rho$. Since $\la$ is integral, we have $W_\la=W$ and $w_0\cdot\la-\la\in Q$, and hence $\sum_i c_i\alpha_i\in Q$. We claim that all $c_i$ are integers. When $\tg$ is of type $\mf{gl}$ or $\mf{osp}$, the roots $\alpha_i$ have pairwise disjoint supports in the standard coordinates, which implies that $c_i\in\Z$. When $\tg$ is one of $D(2,1;\alpha)$, $G(3)$ and $F(4)$, it follows from the description of the root systems that $\ell\le1$ and that $Q\cap\C\alpha=\Z\alpha$, for every isotropic root $\alpha$. Therefore, we have $c_i\in\Z$ in all cases, and we obtain (c) with $w:=\sigma w_0$ as before.
\end{proof}

\begin{cor} \label{cor::descriptions0}
Suppose that $\tg = \g$ is a reductive Lie algebra, and let $\la \in \h^\ast$. Then $[\la] = W_\zeta W_\la \cdot \la$, and $\mc N(\zeta)_{[\la]}$ is the Serre subcategory of $\mc N(\zeta)$ generated by $L(\mu,\zeta)$, for $\mu \in W_\la\cdot\la$.
\end{cor}
\begin{proof}
Since $\Phi_\ob=\emptyset$, the first assertion is the equivalence of (a) and (c) in Corollary~\ref{cor::thmA-blocks}. The second assertion follows from the first one, since $L(\sigma \cdot \nu, \zeta) \cong L(\nu, \zeta)$ for all $\sigma \in W_\zeta$ and $\nu \in \mf h^\ast$ by \eqref{eq::clsstdWhittaker}.
\end{proof}

\section{Global dimension and finitistic dimension} \label{sect::gldimfd}This section is devoted to  the global and finitistic
dimensions of the finite $W$-algebra $U(\g,e)$ and the finite
$W$-superalgebras $U(\tg,e)$ and $\mc W$. 

\subsection{Homological dimensions of abelian categories} \label{subsec::hom-dim}
Let $\mc C$ be a $\C$-linear abelian category. We do not assume that $\mc C$ has enough projective objects or injective objects. For $M\in\mc C$, the projective dimension
$\operatorname{pd}_{\mc C}M$ is the least non-negative integer $n$
such that $\Ext_{\mc C}^i(M,-)=0$ for all $i>n$,
or $\infty$ if no such integer exists. Similarly, we can define the injective dimension $\operatorname{id}_{\mathcal{C}} M$. Furthermore, we define $\operatorname{gl{.}dim}\,\mathcal{C}$ to be the global dimension of $\mathcal{C}$, namely,
\[
    \operatorname{gl{.}dim}\,\mathcal{C} := \sup_{M \in \mathcal{C}} \{ \operatorname{pd}_{\mathcal{C}}M \}.
\]
The finitistic dimension of $\mathcal{C}$ is defined as
\[
    \operatorname{fin{.}dim}\,\mathcal{C} := \sup_{M \in \mathcal{C}} \{ \operatorname{pd}_{\mathcal{C}}M \mid \operatorname{pd}_{\mathcal{C}}M < \infty \}.
\]
We refer to \cite{Co17} for more details. An associative (super)algebra $A$ is said to be of finite global dimension (resp.\ finite finitistic dimension) if the module category $A\sMod$ has finite global dimension (resp.\ finite finitistic dimension). 
For purely even $A$, we have $\operatorname{gl{.}dim}(A\sMod)=\operatorname{gl{.}dim}(A\Mod),$ and $
\operatorname{fin{.}dim}(A\sMod)=\operatorname{fin{.}dim}(A\Mod).$

\subsection{Extension fullness} \label{subsec::ext-full}
We recall the notion of extension fullness; cf.\ \cite[Section 2.2]{CM15b}. Let $\mathcal{C}$ be an abelian category and $\mathcal{C}' \subseteq \mathcal{C}$ a full abelian subcategory inheriting its abelian structure from $\mathcal{C}$. In this setting, the natural inclusion functor $\iota : \mathcal{C}' \hookrightarrow \mathcal{C}$ is exact. For any objects $M, N \in \mathcal{C}'$ and each $d \ge 0$, $\iota$ induces a homomorphism of abelian groups
$$\iota^d_{M,N} : \operatorname{Ext}^d_{\mathcal{C}'}(M, N) \to \operatorname{Ext}^d_{\mathcal{C}}(M, N).$$
The subcategory $\mathcal{C}'$ is said to be {\em extension full} in $\mathcal{C}$ if $\iota^d_{M,N}$ is an isomorphism for all $d \ge 0$ and all $M, N \in \mathcal{C}'$. In this paper, we also call an arbitrary fully faithful exact functor
\emph{extension full} if its essential image is extension full
in the target category.

The following general criterion, taken from \cite[Proposition 1]{CM15}, will play a crucial role in establishing our extension fullness results in Sections~\ref{subsec::WUge} and \ref{sec::appendix}:
\begin{lem}[Coulembier--Mazorchuk] \label{lem::Extfull}
Let $\mathcal{C}$ be an abelian category and $\mathcal{C}'$ a Serre subcategory of $\mathcal{C}$. Assume that $\mathcal{C}'$ contains a full subcategory $\mathcal{D}$ with the following properties:
\begin{itemize}
    \item[(a)] Every object in $\mathcal{C}'$ is a quotient of an object in $\mathcal{D}$.
    \item[(b)] The homomorphisms $\iota^d_{M,N}$ are bijective for all $d \in \mathbb{Z}_{\ge 0}$, $M \in \mathcal{D}$ and $N \in \mathcal{C}'$.
\end{itemize}
Then $\mathcal{C}'$ is extension full in $\mathcal{C}$.
\end{lem}

\subsection{The finite $W$-superalgebras $\mc W$ and $U(\tg,e)$} \label{subsec::WUge}

\subsubsection{Construction of finite $W$-superalgebras} \label{subsubsec::def-W-Uge}
In the remainder of Section~\ref{sect::gldimfd}, unless mentioned otherwise, we let $\tg = \g \oplus \tg_{\ob}$ be a reductive Lie algebra or a basic classical Lie superalgebra from \eqref{Kac::list1} equipped with a non-degenerate $\tg$-invariant even supersymmetric bilinear form $(\_|\_)$, where $\g = \tg_\oa$.

Fix a nilpotent element $e \in [\g,\g]$, and define the linear functional $\chi(\_) := (e|\_) : \tg \to \C$. Recall from \cite{EK05, Ho12} that a \emph{good grading} for $e$ is a $\Z$-grading
\[
\Gamma : \tg = \bigoplus_{k \in \Z} \tg(k)
\]
such that $e \in \g(2)$ and the adjoint map $\ad\, e : \tg(k) \to \tg(k+2)$ is injective for all $k \le -1$ and surjective for all $k \ge -1$. When $e \neq 0$, for any good grading $\Gamma$, there exists a $\Gamma$-graded $\mf{sl}(2)$-triple $\{e, h, f\} \subset \g$ with $h \in \g(0)$ and $f \in \g(-2)$; see \cite[Lemma 25]{Wa11}. If the grading $\Gamma$ coincides with the $\ad\, h$-eigenspace decomposition of $\tg$, then $\Gamma$ is called a \emph{Dynkin grading} for $e$.

The graded subspace $\tg(-1)$ is equipped with a non-degenerate super-symplectic bilinear form $\omega_\chi$ defined by $\omega_\chi(v,w) := \chi([v,w]) = (e|[v,w]),$ for all $v,w \in \tg(-1).$
We define
\[
r := \dim \tg(-1).
\]

For any $\Z_2$-homogeneous isotropic subspace $\fv = \fv_\oa \oplus \fv_\ob \subseteq \tg(-1)$ with respect to $\omega_\chi$, let $\fv'$ be its super-symplectic orthogonal complement in $\tg(-1)$. Define two nilpotent subalgebras of $\tg$:
\[
\tm = \tm_{\fv} := \fv \oplus \bigoplus_{k \le -2} \tg(k)
\quad \text{and} \quad
\tm' = \tm_{\fv}' := \fv' \oplus \bigoplus_{k \le -2} \tg(k),
\]
and set $\mf m := \tm_\oa = \fv_\oa \oplus \bigoplus_{k \le -2} \g(k) \subseteq \g$.
Since $e\in\g(2)$ and $\fv$ is isotropic, the restriction $\chi|_{\tm_{\fv}} : \tm_{\fv} \to \C$ is a character of $\tm_{\fv}$. Let $I_{\fv}$ be the left ideal of $U(\tg)$ generated by $\{a - \chi(a) \mid a \in \tm_{\fv}\}$, and define the generalized Gelfand--Graev module
\[
Q_{\fv} := U(\tg)/I_{\fv}
\cong U(\tg) \otimes_{U(\tm_{\fv})} \C_\chi,
\]
where $\C_\chi$ is the one-dimensional $\tm_{\fv}$-module associated with $\chi$. The adjoint action of $\tm_{\fv}'$ on $U(\tg)$ descends to a well-defined action on $Q_{\fv}$.

We now recall the isotropic subspace construction of the finite $W$-superalgebra.
Associated with any $\Z_2$-homogeneous isotropic subspace $\fv \subseteq \tg(-1)$, the Gan--Ginzburg type finite $W$-superalgebra $\mc W_{\fv}$ is defined as the $\ad\, \tm_{\fv}'$-invariant subspace
\begin{equation}\label{eq::def-W-l}
\mc W_{\fv} := Q_{\fv}^{\ad\, \tm_{\fv}'}
= \{y + I_{\fv} \in Q_{\fv} \mid [a, y] \in I_{\fv}
\text{ for all } a \in \tm_{\fv}'\},
\end{equation}
equipped with the associative superalgebra structure inherited from $U(\tg)$.

When $\tg = \g$ is a Lie algebra, Gan and Ginzburg \cite{GG02} proved that $\mc W_{\fv}$ is independent of the choice of $\fv$, up to isomorphism. In the super setting, Zhao proved this independence for queer Lie superalgebras in \cite[Theorems 3.5 and 3.6]{Zh14} and observed in \cite[Remark 3.11]{Zh14} that the same proofs establish it for basic classical Lie superalgebras under the assumption that $r$ is even. The restriction on the parity of $r$ was recently removed in \cite[Theorem 2]{CCS26b}. Accordingly, we drop the subscript $\fv$ and simply denote the Gan--Ginzburg type finite $W$-superalgebra by $\mc W$.

For the Whittaker model construction,
fix a $\Z_2$-homogeneous \emph{Lagrangian}
subspace $\fv \subseteq \tg(-1)$
with respect to $\omega_\chi$, that is, a maximal isotropic subspace.
The Premet type finite $W$-superalgebra $U(\tg,e)$ is defined by
\begin{equation}\label{eq::def-Uge}
U(\tg,e) := Q_{\fv}^{\ad\, \tm_{\fv}}
= \{y + I_{\fv} \in Q_{\fv} \mid [a, y] \in I_{\fv}
\text{ for all } a \in \tm_{\fv}\}
\cong \End_{\tg}(Q_{\fv})^{\op}.
\end{equation}
Thus $Q_{\fv}$ naturally carries the structure of a $(U(\tg), U(\tg,e))$-bimodule.

The relationship between $\mc W$ and $U(\tg,e)$ depends fundamentally on the parity of $r = \dim \tg(-1)$. If $r = \dim \tg(-1)$ is even, then $\fv' = \fv$ and $U(\tg,e) = \mc W_{\fv} \cong \mc W$. If $r = \dim \tg(-1)$ is odd, then $\dim(\fv'/\fv) = 1$.  We may choose an odd element $z \in \fv' \setminus \fv$ with $\omega_\chi(z,z) = 1$ so that $\tm_{\fv}' = \tm_{\fv} \oplus \C z$ and the image $\ov{z} := z + I_{\fv} \in Q_{\fv}$ belongs to $U(\tg,e) \setminus \mc W_{\fv}$. The following theorem is taken from \cite{CCS26b}:
\begin{thm}[{\cite[Theorem 6]{CCS26b}}]\label{thm::Clifford-structure}
Suppose that $r = \dim \tg(-1)$ is odd and $\fv \subseteq \tg(-1)$ is a $\Z_2$-homogeneous Lagrangian subspace with respect to $\omega_\chi$. Then multiplication in $U(\tg,e)$ induces an isomorphism of associative superalgebras
\begin{equation}\label{eq::Clifford-decomp}
\mc W_{\fv} \otimes \mc C\ell(1) \xrightarrow{\;\sim\;} U(\tg,e), \qquad \ov{y} \otimes 1 \longmapsto \ov{y}, \quad \ov{y} \otimes \mathsf c \longmapsto \ov{y}\ov{z},
\end{equation}
where $\mc C\ell(1) = \C[\mathsf c]/(\mathsf c^2 - \frac{1}{2})$ is the rank-one Clifford superalgebra generated by an odd element $\mathsf c$ satisfying $[\mathsf c,\mathsf c] = 1$, and $[\ov{z}, \ov{y}] = 0$ in $U(\tg,e)$ for all $\ov{y} \in \mc W_{\fv}$.
\end{thm}

\subsubsection{Skryabin equivalence and finitistic dimension of $U(\tg,e)$}
Set $\tm_\chi := \{a - \chi(a) \mid a \in \tm\} \subset U(\tm)$. Recall that a $\tg$-module $M \in \tg\sMod$ is called a \emph{generalized Whittaker module} associated with $\chi$ if $\tm_\chi$ acts locally nilpotently on $M$.   Denote by $\tg\operatorname{-Wmod}^\chi$ the full subcategory of $\tg\sMod$ consisting of all generalized Whittaker $\tg$-modules, and by $\g\operatorname{-Wmod}^\chi$ the category of  generalized Whittaker modules over the reductive Lie algebra $\g = \tg_\oa$, that is, the full subcategory of $\g\sMod$ consisting of all modules on which $\mf m_\chi := \{a - \chi(a) \mid a \in \mf m\}$ acts locally nilpotently. The \emph{Whittaker functor} and \emph{Skryabin functor} are defined respectively by
\begin{align*}
\operatorname{Wh}_\chi(\_) &: \tg\operatorname{-Wmod}^\chi \to U(\tg,e)\sMod, & M &\longmapsto \{m \in M \mid a \cdot m = \chi(a)m,\ \forall a \in \tm\}, \\
\operatorname{Sk}(\_) &: U(\tg,e)\sMod \to \tg\operatorname{-Wmod}^\chi, & V &\longmapsto Q_{\fv} \otimes_{U(\tg,e)} V.
\end{align*}
The following equivalence was originally established by Skryabin \cite{Skr} for reductive Lie algebras and generalized to     Lie superalgebras in \cite{SX20, ZS15,CCS26b}. 

\begin{thm}[Skryabin equivalence] \label{thm::Skr}
The functors $\operatorname{Wh}_\chi$ and $\operatorname{Sk}$ are mutually quasi-inverse equivalences of abelian categories between $\tg\operatorname{-Wmod}^\chi$ and $U(\tg,e)\sMod$. 
\end{thm}

It is a classical result that when $\g$ is a reductive Lie algebra, both $U(\g)$ and the polynomial algebra $Z(\g)$ possess finite global dimension; see, e.g., \cite[Chapter XIII, Theorem 8.2]{CE56}. In the case of basic classical Lie superalgebras $\tg$, although the global dimension of $U(\tg)$ may be infinite, its finitistic dimension remains finite; see \cite[Theorem 12 and Example 13]{CM23}. To compare finitistic and global dimensions between $\tg$-module and $\g$-module categories without requiring enough projectives, we first record the following general version of the argument of \cite[Theorem 12]{CM23}, which will also be applied to $\mf{pe}(n)$ in Section~\ref{subsec::proof-thmC}:

\begin{lem}\label{lem::Frobenius-findim}
Let $\tg$ be an arbitrary finite-dimensional Lie superalgebra with even part $\g=\tg_\oa$.
Let $\mc C$ and $\widetilde{\mc C}$ be full abelian subcategories of $\g\Mod$ and $\tg\sMod$, respectively, with exact inclusion functors, and set $\mc C^{\rm gr} := \mc C \oplus \Pi\mc C \subseteq \g\sMod$. Suppose that the exact functors $F := \Ind_{\g}^{\tg}$, $G := \Res_{\g}^{\tg}$, and $H := \Coind_{\g}^{\tg}$ restrict to functors between $\mc C^{\rm gr}$ and $\widetilde{\mc C}$, and that $\mc C^{\rm gr}$ is closed under tensoring with the finite-dimensional $\Z_2$-graded $\g$-modules $\Lambda(\tg_\ob)$ and $\delta := \Lambda^{\rm top}\tg_\ob$. If $\operatorname{gl{.}dim}\, \mc C < \infty$, then
\[
\operatorname{fin{.}dim}\, \widetilde{\mc C} = \operatorname{gl{.}dim}\, \mc C.
\]
\end{lem}
\begin{proof}  
Set $d := \operatorname{gl{.}dim}\, \mc C = \operatorname{gl{.}dim}\, \mc C^{\rm gr} < \infty$. Since $F$, $G$, and $H$ are exact on $\g\sMod$ and $\tg\sMod$ and both $\mc C^{\rm gr}$ and $\widetilde{\mc C}$ are full abelian subcategories with exact inclusion functors, their restrictions between $\mc C^{\rm gr}$ and $\widetilde{\mc C}$ are exact and satisfy $F \dashv G \dashv H$. Furthermore, we have an isomorphism of functors $F \cong H \circ (\delta \otimes -)$ by \cite[Theorem~2.2]{BF93}; see also \cite[Proposition~3.2.4]{Go00}, where an explicit isomorphism is constructed. By the adjunction for Yoneda extension groups in \cite[Proposition 4]{CM15}, we have, for all $k \ge 0$, $Y' \in \mc C^{\rm gr}$ and $X \in \widetilde{\mc C}$,
\begin{align}
\Ext^k_{\widetilde{\mc C}}(F Y', X) &\cong \Ext^k_{\mc C^{\rm gr}}(Y', G X), \label{eq::Frob-Ind-adj} \\
\Ext^k_{\widetilde{\mc C}}(X, H Y') &\cong \Ext^k_{\mc C^{\rm gr}}(G X, Y'). \label{eq::Frob-Coind-adj}
\end{align}
We first prove that $\operatorname{fin{.}dim}\,\widetilde{\mc C}\le d$.
Let $0 \neq X \in \widetilde{\mc C}$ have finite projective dimension $p := \operatorname{pd}_{\widetilde{\mc C}} X$, and choose $Z \in \widetilde{\mc C}$ with $\Ext^p_{\widetilde{\mc C}}(X, Z) \neq 0$. The counit $F G Z \tto Z$ is an epimorphism in $\widetilde{\mc C}$, giving a short exact sequence $0 \to K \to F G Z \to Z \to 0$ in $\widetilde{\mc C}$. Since $\Ext^{p+1}_{\widetilde{\mc C}}(X, K) = 0$, the long exact sequence yields $\Ext^p_{\widetilde{\mc C}}(X, F G Z) \tto \Ext^p_{\widetilde{\mc C}}(X, Z) \neq 0$. Using $F G Z \cong H(\delta \otimes G Z)$ and \eqref{eq::Frob-Coind-adj}, we obtain
\[
0 \neq \Ext^p_{\widetilde{\mc C}}(X, F G Z) \cong \Ext^p_{\mc C^{\rm gr}}(G X, \delta \otimes G Z),
\]
so $p \le \operatorname{gl{.}dim}\, \mc C^{\rm gr} = d$ and $\operatorname{fin{.}dim}\, \widetilde{\mc C} \le d$. Conversely, since $d = \operatorname{gl{.}dim}\, \mc C^{\rm gr} < \infty$, there exist $Y, N \in \mc C^{\rm gr}$ such that $\Ext^d_{\mc C^{\rm gr}}(Y, N) \neq 0$. Equation \eqref{eq::Frob-Ind-adj} gives $\operatorname{pd}_{\widetilde{\mc C}} F Y \le d$. By the PBW theorem and the symmetrization map $\Lambda(\tg_\ob)\to U(\tg)$, we have $G F N \cong \Lambda(\tg_\ob) \otimes N$ in $\mc C^{\rm gr}$, which contains $N$ as a direct summand, so $\Ext^d_{\widetilde{\mc C}}(F Y, F N) \cong \Ext^d_{\mc C^{\rm gr}}(Y, G F N) \neq 0$. Thus $\operatorname{pd}_{\widetilde{\mc C}} F Y = d$, and hence $\operatorname{fin{.}dim}\, \widetilde{\mc C} = d$.
\end{proof}

\begin{thm}\label{thm::Wmod-extfull}
Let $\tg = \g \oplus \tg_{\ob}$ be a reductive Lie algebra or a basic classical Lie superalgebra with even part $\g = \tg_\oa$, and let $e \in \g$ be an even nilpotent element.
\begin{enumerate}[(i)]
\item For any good $\Z$-grading of $e$, the category $\tg\operatorname{-Wmod}^\chi$ of generalized Whittaker modules is extension full in $\tg\sMod$.
\item The finite $W$-algebra $U(\g, e)$ has finite global dimension $\operatorname{gl{.}dim}\, U(\g, e) \le \dim \g$, and the finitistic dimension of the finite $W$-superalgebra $U(\tg,e)$ is given by
\[
\operatorname{fin{.}dim}\, U(\tg,e) = \operatorname{gl{.}dim}\, U(\g, e).
\]
\end{enumerate}
\end{thm}
\begin{proof}
(i) We follow the strategy of the proof of \cite[Theorem~2]{CM15}. Recall that $\mf m = \tm_\oa$ and $\mf m_{\chi} = \{a - \chi(a) \mid a \in \mf m\}$. We first show that a $\tg$-module $M$ belongs to $\tg\operatorname{-Wmod}^\chi$ if and only if $\mf m_{\chi}$ acts locally nilpotently on $M$. Suppose that $\mf m_\chi$ acts locally nilpotently on $M$, and regard $M$ as a $U(\tm)$-module on which $a\in\tm$ acts by $a-\chi(a)$. Let $v\in M$, and fix a basis of $\tm$ consisting of $\Z_2$-homogeneous elements of the subspaces $\tm\cap\tg(k)$, for $k\le-1$. Since the even basis elements act locally nilpotently and the odd ones occur with exponent at most one in the ordered PBW monomials, all but finitely many of these monomials annihilate $v$. Therefore, $v$ is annihilated by all elements of sufficiently large degree with respect to the grading of $U(\tm)$ in which $\tm\cap\tg(k)$ has degree $-k$, and hence by $(a-\chi(a))^n$, for every $a\in\tm$ and $n\gg0$.

Let $\mf m\sMod^{\mathrm{lf}}$ be the full subcategory of $\mf m\sMod$ consisting of $\mf m$-modules on which $U(\mf m)$ acts locally finitely. Denote by $\mf m\Mod^{\mathrm{lf}}_\eta$ the category of ordinary modules on which $\mf m_\eta$ acts locally nilpotently, where $\mf m_\eta:=\{a-\eta(a)\mid a\in\mf m\}$ for $\eta\in\ch\mf m$. Since $\mf m$ is a finite-dimensional nilpotent Lie algebra, every object $V$ of $\mf m\sMod^{\mathrm{lf}}$ decomposes as $V = \bigoplus_{\eta \in \ch\mf m} V_\eta$ with $V_\eta\in\mf m\sMod^{\mathrm{lf}}_\eta$, where $\mf m\sMod^{\mathrm{lf}}_\eta = \mf m\Mod^{\mathrm{lf}}_\eta \oplus \Pi(\mf m\Mod^{\mathrm{lf}}_\eta)$ is the full subcategory of $\Z_2$-graded modules on which $\mf m_\eta$ acts locally nilpotently. Applying \cite[Proposition 8]{CM15} to each parity summand shows that $\mf m\sMod^{\mathrm{lf}}$ and its direct summand $\mf m\sMod^{\mathrm{lf}}_{\chi}$ corresponding to $\eta=\chi|_{\mf m}$ are extension full in $\mf m\sMod$.

We now apply Lemma~\ref{lem::Extfull} to the category $\mc C := \tg\sMod$, the Serre subcategory $\mc C' := \tg\operatorname{-Wmod}^\chi$, and the full subcategory $\mc D$ of $\mc C'$ consisting of $U(\tg)$-modules isomorphic to $\Ind_{\mf m}^{\tg}(V)$ for some $V \in \mf m\sMod^{\mathrm{lf}}_{\chi}$. Since $\mf m \subset \bigoplus_{k \le -1} \tg(k)$ acts locally nilpotently on $U(\tg)$ via the adjoint action, $\Ind_{\mf m}^{\tg}(\_) : \mf m\sMod^{\mathrm{lf}}_{\chi} \to \tg\operatorname{-Wmod}^\chi$ and $\Res_{\mf m}^{\tg} : \tg\operatorname{-Wmod}^\chi \to \mf m\sMod^{\mathrm{lf}}_{\chi}$ are well-defined exact functors which form an adjoint pair, and every $M \in \mc C'$ is a quotient of $\Ind_{\mf m}^{\tg}(\Res_{\mf m}^{\tg} M) \in \mc D$. For any $A \in \mf m\sMod^{\mathrm{lf}}_{\chi}$, $B \in \mc C'$, and $d \in \Z_{\ge 0}$, since $U(\tg)$ is free over $U(\mf m)$, we have
\[
\begin{array}{rcl}
\Ext_{\tg\sMod}^d (\Ind_{\mf m}^{\tg} A, B) & \overset{\text{by adjunction}}{\cong} & \Ext_{\mf m\sMod}^d (A, \Res_{\mf m}^{\tg} B) \\[4pt]
& \overset{\text{by \cite[Proposition 8]{CM15}}}{\cong} & \Ext_{\mf m\sMod^{\mathrm{lf}}_{\chi}}^d (A, \Res_{\mf m}^{\tg} B) \\[4pt]
& \overset{\text{by adjunction}}{\cong} & \Ext_{\mc C'}^d (\Ind_{\mf m}^{\tg} A, B).
\end{array}
\]
By Lemma~\ref{lem::Extfull}, $\tg\operatorname{-Wmod}^\chi$ is extension full in $\tg\sMod$.

(ii) Applying (i) to objects concentrated in even parity for the reductive Lie algebra $\g = \tg_{\oa}$, we deduce from Theorem~\ref{thm::Skr} that $\mc C := (\g\operatorname{-Wmod}^{\chi})_\oa \simeq U(\g, e)\Mod$ is extension full in $\g\Mod$, and hence
\[
\operatorname{gl{.}dim}\, U(\g, e) = \operatorname{gl{.}dim}(\mc C) \le \operatorname{gl{.}dim}(\g\Mod) = \dim \g.
\]
Finally, consider the full abelian subcategories $\widetilde{\mc C} := \tg\operatorname{-Wmod}^\chi \simeq U(\tg,e)\sMod$ of $\tg\sMod$ and $\mc C^{\rm gr} := \mc C \oplus \Pi\mc C \simeq U(\g,e)\sMod$ of $\g\sMod$, whose inclusion functors are exact. By \cite[Section 3.2.2]{CCS26b}, the functors $F = \Ind_{\g}^{\tg}$ and $G = \Res_{\g}^{\tg}$ restrict to well-defined exact functors between $\mc C^{\rm gr}$ and $\widetilde{\mc C}$. Since $\mf m$ acts nilpotently on every finite-dimensional $\g$-module, it follows that $\mc C^{\rm gr}$ is closed under tensoring with finite-dimensional $\Z_2$-graded $\g$-modules. Therefore, the functor $H(\_) = \Coind_{\g}^{\tg}(\_) \cong F(\delta^\ast \otimes \_)$ restricts to a functor from $\mc C^{\rm gr}$ to $\widetilde{\mc C}$ as well. Applying Lemma~\ref{lem::Frobenius-findim} and Theorem~\ref{thm::Skr} yields $\operatorname{fin{.}dim}\, U(\tg,e) = \operatorname{fin{.}dim}(\tg\operatorname{-Wmod}^\chi) = \operatorname{gl{.}dim}\, \mc C = \operatorname{gl{.}dim}\, U(\g, e)$.
\end{proof}

\subsection{Global dimension of the finite $W$-algebra $U(\g, e)$} \label{subsec::gldim-Uge0} We continue with the construction of the preceding subsection
in the purely even case $\tg=\g$.
In this subsection, we determine the global dimension of
the finite $W$-algebra $U(\g,e)$.
Let $\{U_k(\g)\}_{k \ge 0}$ be the standard PBW filtration on $U(\g)$, and let $U(\g) = \bigoplus_{j \in \Z} U(\g)(j)$ be the $\Z$-grading induced by the good grading on $\g$.
The \emph{Kazhdan filtration} $\{F_n^K U(\g)\}_{n \in \Z}$ on $U(\g)$ is defined by setting $F_n^K U(\g)$ to be the $\C$-linear span of all elements $u \in U_k(\g) \cap U(\g)(j)$ such that $2k + j \le n$; see, e.g., \cite[Section 4.2]{Pr02}. Via the canonical projection $\pi : U(\g) \tto Q_{\fv_0} = U(\g)/I_{\fv_0}$, where $\fv_0 \subseteq \g(-1)$ is a Lagrangian subspace and $\mf m = \fv_0 \oplus \bigoplus_{j \le -2} \g(j)$, the Kazhdan filtration on $U(\g)$ induces the Kazhdan filtrations $F_\bullet^K Q_{\fv_0}$ on $Q_{\fv_0}$ and $F_\bullet^K U(\g, e)$ on $U(\g, e) \subset Q_{\fv_0}$, respectively.
Recall that $\g^e$ denotes the centralizer of $e$ in $\g$. Set $d := \dim \g^e$. We note that the centralizer $\g^e = \bigoplus_{j \ge 0} \g^e(j)$ is a graded subspace supported in non-negative degrees, where $\g^e(j) = \g^e \cap \g(j)$.

\begin{thm}[{\cite[Theorem 4.6]{Pr02}; see also \cite[Theorem~30]{Wa11}}]\label{thm::Premet-PBW}
The associated graded algebra $\gr^K U(\g, e) = \bigoplus_{n \ge 0} F_n^K U(\g, e) / F_{n-1}^K U(\g, e)$ is  isomorphic to the symmetric algebra $S(\g^e)$, which is a positively graded polynomial algebra in $d = \dim \g^e$ variables:
\[
\gr^K U(\g, e) \cong S(\g^e) \cong \C[y_1, \dots, y_d],
\]
where each subspace $\g^e(j) \subset S^1(\g^e)$, for $j \ge 0$, is homogeneous of Kazhdan degree $j + 2 \ge 2$.
\end{thm}

By Hilbert's Syzygy Theorem and the fact that the global dimension of a discretely filtered ring is bounded above by that of its associated graded ring (see \cite[Corollary 7.6.18]{MR01} and \cite[Chapter II, Theorem 3.1.4]{LVO96}), Theorem~\ref{thm::Premet-PBW} immediately yields the upper bound
\begin{equation}\label{eq::gldim-upper}
\operatorname{gl{.}dim}\, U(\g, e) \le \operatorname{gl{.}dim}(\gr^K U(\g, e)) = \operatorname{gl{.}dim}\, S(\g^e) = \dim \g^e.
\end{equation}
To establish the opposite inequality, we need the following theorem:
\begin{thm}[{\cite[Corollary 1.1]{Pre07b}, 
\cite[Theorem 1.2.3(1)]{Los10b}}]\label{thm::fd-Wmod}
Let $\g$ be a finite-dimensional complex reductive Lie algebra and $e \in [\g, \g]$ be a nilpotent element. Then the finite $W$-algebra $U(\g, e)$ admits a non-zero finite-dimensional left module $M$.
\end{thm}

In Appendix~\ref{sec::app-filtered}, we review some general results on the homological algebra of discretely filtered algebras. By Theorem~\ref{thm::Premet-PBW}, the Kazhdan filtration on $A := U(\g, e)$ is a discrete positive filtration in the sense of Definition~\ref{appB::def-filtered}, and its associated graded algebra is a positively graded polynomial algebra in $d = \dim \g^e$ variables $y_1,\dots,y_d$ of degrees $m_r:=\deg y_r \ge 2$. Therefore, Proposition~\ref{appB::prop-step-ext} applies to $A$. In particular, every non-zero finite-dimensional left $U(\g,e)$-module $M$ satisfies $\operatorname{pd}_{U(\g, e)\Mod} M = \dim \g^e$.

We are now ready to establish the main result of this subsection.

\begin{thm}\label{thm::gldim-Uge0}
Let $\g$ be a finite-dimensional complex reductive Lie algebra and $e \in [\g, \g]$ be a nilpotent element. Then the global dimension of the finite $W$-algebra $U(\g, e)$ is given by
\[
\operatorname{gl{.}dim}\, U(\g, e) = \dim \g^e.
\]
Consequently, if $\tg = \g \oplus \tg_\ob$ is a basic classical Lie superalgebra with even part $\g = \tg_\oa$ and $e \in \g$ is an even nilpotent element, then we have
\[
\operatorname{fin{.}dim}\, U(\tg, e) = \dim \g^e.
\]
\end{thm}
\begin{proof}
We have the upper bound $\operatorname{gl{.}dim}\, U(\g, e) \le \dim \g^e$ by \eqref{eq::gldim-upper}. Conversely, by Theorem~\ref{thm::fd-Wmod}, there exists a non-zero finite-dimensional left $U(\g, e)$-module $M$, which satisfies $\operatorname{pd}_{U(\g, e)\Mod} M = \dim \g^e$ by Proposition~\ref{appB::prop-step-ext}(ii). Therefore, we have  $\operatorname{gl{.}dim}\, U(\g, e) = \dim \g^e$. Combining this equality with Theorem~\ref{thm::Wmod-extfull}(ii), we may conclude that $\operatorname{fin{.}dim}\, U(\tg, e) = \operatorname{gl{.}dim}\, U(\g, e) = \dim \g^e$.
\end{proof}

We now construct a bimodule resolution of $U(\g, e)$, which   yields free resolutions of length $\dim \g^e$ for all $U(\g, e)$-modules and plays the role of the bimodule Chevalley--Eilenberg resolution of $U(\g)$. In the following theorem, we set $A := U(\g, e)$ and $d := \dim \g^e$, and we denote by $A^{\env} := A \otimes_\C A^{\rm op}$ the enveloping algebra of $A$ in the sense of \cite[Chapter~IX, Section~3]{CE56}, so that $A$-bimodules are identified with left $A^{\env}$-modules via $(a\otimes b^{\rm op})\cdot m := amb$. Fix a homogeneous basis $v_1, \dots, v_d$ of $\g^e$ with Kazhdan degrees $m_1, \dots, m_d \ge 2$ as in Theorem~\ref{thm::Premet-PBW}. For $I = \{r_j\mid 1\leq j\leq k\}$ with $1\leq r_1 < \cdots < r_k\leq d$ we  set $v_I := v_{r_1} \wedge \cdots \wedge v_{r_k} \in \Lambda(\g^e)$ and $m_I := m_{r_1} + \cdots + m_{r_k}$. Then we have:
\begin{thm}\label{thm::bimod-res}
 There exists an exact sequence of $A$-bimodules
\begin{equation}\label{eq::bimod-res}
0 \to K_d(A) \to K_{d-1}(A) \to \cdots \to K_1(A) \to K_0(A) \xrightarrow{\;\mu\;} A \to 0,
\end{equation}
where $K_k(A) := A \otimes_\C \Lambda^k(\g^e) \otimes_\C A$ and $\mu(a \otimes b) = ab$, with the following properties:
\begin{enumerate}[(i)]
\item Each $K_k(A) = \bigoplus_{|I| = k} A^{\env} \cdot (1 \otimes v_I \otimes 1)$ is a free $A^{\env}$-module of rank $\binom{d}{k}$. If the generator $1 \otimes v_I \otimes 1$ is placed in Kazhdan degree $m_I$, then all differentials in \eqref{eq::bimod-res} are strict filtered morphisms, and the associated graded complex is the Koszul resolution
\[
0 \to S(\g^e) \otimes_\C \Lambda^d(\g^e) \otimes_\C S(\g^e) \to \cdots \to S(\g^e) \otimes_\C S(\g^e) \to S(\g^e) \to 0
\]
of the diagonal $S(\g^e)$-bimodule $S(\g^e)$ with respect to the regular sequence $\big(v_r \otimes 1 - 1 \otimes v_r\big)_{r = 1}^d$ in $S(\g^e) \otimes_\C S(\g^e)$.
\item For any choice of lifts $\Theta_r \in F^K_{m_r} U(\g, e)$ of $v_r$, for $1 \le r \le d$, the differential $d_1 : K_1(A) \to K_0(A)$ may be chosen to satisfy $d_1(1 \otimes v_r \otimes 1) = \Theta_r \otimes 1 - 1 \otimes \Theta_r$.
\item For every left $A$-module $M$, the complex $K_\bullet(A) \otimes_A M$, that is,
\[
0 \to A \otimes_\C \Lambda^d(\g^e) \otimes_\C M \to \cdots \to A \otimes_\C \g^e \otimes_\C M \to A \otimes_\C M \to M \to 0,
\]
is a free resolution of the left $A$-module $M$ of length $d$, which is functorial in $M$.
\item $\operatorname{pd}_{A^{\env}\Mod} A = \operatorname{gl{.}dim}\, A = d$.
\end{enumerate}
\end{thm}
\begin{proof}
Equip $A^{\env}$ with the tensor product filtration $F^K_n A^{\env} := \sum_{i + j = n} F^K_i A \otimes_\C F^K_j A^{\rm op}$. By Theorem~\ref{thm::Premet-PBW}, this is a discrete positive $\C$-algebra filtration in the sense of Definition~\ref{appB::def-filtered}, and $\gr^K A^{\env} \cong S(\g^e) \otimes_\C S(\g^e)$ is a polynomial algebra in $2d$ variables. The left $A^{\env}$-module $A$, with filtration $F^K_\bullet A$, has a good filtration generated by $1 \in F^K_0 A$, and its associated graded module is the diagonal module $S(\g^e) \cong (S(\g^e) \otimes_\C S(\g^e))/I_\Delta$, where $I_\Delta$ is generated by $\delta_r := v_r \otimes 1 - 1 \otimes v_r$, for $1 \le r \le d$. Since $\delta_1, \dots, \delta_d$ are part of a system of homogeneous polynomial generators of $S(\g^e) \otimes_\C S(\g^e)$, they form a regular sequence of homogeneous elements with $\deg \delta_r = m_r$. Therefore, the Koszul complex on $\delta_1, \dots, \delta_d$ is a graded free resolution of $S(\g^e)$ of length $d$ whose $k$-th term is $\bigoplus_{|I| = k} (S(\g^e) \otimes_\C S(\g^e))[-m_I]$; see also \cite[Theorem 16.5(i)]{Mat89}. Applying Proposition~\ref{appB::prop-lift} to the filtered algebra $A^{\env}$ and the filtered $A^{\env}$-module $A$, we obtain an exact sequence \eqref{eq::bimod-res} satisfying (i).

We next prove (ii). Set $x_r := \Theta_r \otimes 1 - 1 \otimes \Theta_r \in F^K_{m_r} A^{\env}$, for $1 \le r \le d$. Since $F^K_n A \otimes 1 \subseteq F^K_n A^{\env}$, we have $\mu(F^K_n A^{\env}) = F^K_n A$ for all $n$, so $\mu$ is strict and $\gr^K(\ker \mu) = \ker(\gr^K \mu) = I_\Delta$. As $\mu(x_r) = 0$ and $x_r$ has symbol $\delta_r$, the filtered map $d_1 : \bigoplus_{r=1}^d A^{\env}[-m_r] \to \ker \mu$, $1_{[-m_r]} \mapsto x_r$, has surjective associated graded map and is therefore a strict surjection. Here we use the shift notation of Appendix~\ref{sec::app-filtered}. Its kernel $Z$, equipped with the induced filtration, satisfies $\gr^K Z = \ker(\gr^K d_1)$. In particular, $Z$ carries a good filtration by Lemma~\ref{appB::lem-noetherian}(ii), and $\gr^K Z$ is resolved by the Koszul complex on $\delta_1, \dots, \delta_d$ truncated to degrees $\ge 2$. Applying Proposition~\ref{appB::prop-lift} to $Z$, we obtain a strict filtered free resolution $\cdots \to K_3(A) \to K_2(A) \to Z \to 0$ of $Z$. Composing the homomorphism $K_2(A) \to Z$ with the inclusion $Z \hookrightarrow K_1(A)$, we obtain an exact sequence \eqref{eq::bimod-res} satisfying (i) with $d_1(1 \otimes v_r \otimes 1) = x_r$, which proves (ii).

For (iii), since each $K_k(A)$ is a free right $A$-module, $K_\bullet(A) \to A$ is a flat resolution of the right $A$-module $A$, so $H_i(K_\bullet(A) \otimes_A M) \cong \operatorname{Tor}^A_i(A, M) = 0$ for all $i > 0$ and $H_0(K_\bullet(A) \otimes_A M) \cong A \otimes_A M \cong M$. Moreover, $K_k(A) \otimes_A M \cong A \otimes_\C \Lambda^k(\g^e) \otimes_\C M$ is a free left $A$-module. Functoriality in $M$ is clear, since the differentials of $K_\bullet(A)$ do not depend on $M$.

Finally, we prove (iv). We may note that  \eqref{eq::bimod-res} gives $\operatorname{pd}_{A^{\env}\Mod} A \le d$. Conversely, if $P_\bullet \to A$ is any projective $A^{\env}$-resolution of length $n$, then each $P_k$ is a direct summand of a free $A^{\env}$-module, hence projective, and in particular flat, as a right $A$-module, and $P_k \otimes_A M$ is a direct summand of a direct sum of copies of the free left $A$-module $A^{\env} \otimes_A M \cong A \otimes_\C M$.  The argument of (iii) shows that $P_\bullet \otimes_A M \to M$ is a projective resolution of length $n$ of any left $A$-module $M$. Therefore, $\operatorname{gl{.}dim}\, A \le \operatorname{pd}_{A^{\env}\Mod} A$; cf.\ \cite[Chapter IX, Proposition 7.6]{CE56}. Combining this inequality with Theorem~\ref{thm::gldim-Uge0}, we obtain $d = \operatorname{gl{.}dim}\, A \le \operatorname{pd}_{A^{\env}\Mod} A \le d$, proving (iv).
\end{proof}

\begin{rem}\label{rem::bimod-res}
Theorem~\ref{thm::bimod-res} does not provide explicit formulas for the differentials $d_k : K_k(A) \to K_{k-1}(A)$ with $k \ge 2$, and these differentials depend on the choices made in the proof. The associated graded map of each $d_k$ is the Koszul differential. However, additional terms of lower Kazhdan degree, which depend on the choice of the lifts $\Theta_r$ and on the commutation relations among them, are in general needed to ensure that $d_{k-1} \circ d_k = 0$. For instance, by Theorem~\ref{thm::Premet-PBW} the ordered monomials $\Theta_{r_1} \cdots \Theta_{r_n}$, for $n \ge 0$ and $r_1 \le \cdots \le r_n$, form a basis of $A$. Define $D : A \to A \otimes_\C \g^e \otimes_\C A$ on this basis by
\[
D(\Theta_{r_1} \cdots \Theta_{r_n}) := \sum_{s=1}^n \Theta_{r_1} \cdots \Theta_{r_{s-1}} \otimes v_{r_s} \otimes \Theta_{r_{s+1}} \cdots \Theta_{r_n},
\]
so that $d_1 \circ D(a) = a \otimes 1 - 1 \otimes a$ for all $a \in A$, with $d_1$ as in Theorem~\ref{thm::bimod-res}(ii). Then one may take
\[
\begin{aligned}
d_2(1 \otimes v_i \wedge v_j \otimes 1) = {} & \Theta_i \otimes v_j \otimes 1 - 1 \otimes v_j \otimes \Theta_i - \Theta_j \otimes v_i \otimes 1 + 1 \otimes v_i \otimes \Theta_j \\
& - D([\Theta_i, \Theta_j]),
\end{aligned}
\]
where the additional term $D([\Theta_i, \Theta_j])$ has Kazhdan degree at most $m_i + m_j - 2$, because $[F^K_pA, F^K_qA] \subseteq F^K_{p+q-2}A$ and $D$ preserves the Kazhdan degree. It follows that the associated graded map of $d_2$ is the Koszul differential, and that $d_1$ and $d_2$ extend to a resolution \eqref{eq::bimod-res} by successive filtered lifting of kernels, as in the proof of Theorem~\ref{thm::bimod-res}.
\end{rem}
 
\begin{cor}\label{cor::auslander-Uge0}
Let $V \in \g\operatorname{-Wmod}^{\chi}$ be a non-zero purely even generalized Whittaker module such that $m := \dim_\C \operatorname{Wh}_{\chi}(V) < \infty$. Then $V$ admits a projective resolution in $\g\operatorname{-Wmod}^{\chi}$ of length $d = \dim \g^e$ by finite direct sums of the generalized Gelfand--Graev module $Q_{\fv_0}$:
\[
0 \to Q_{\fv_0}^{\oplus m\binom{d}{d}} \to Q_{\fv_0}^{\oplus m\binom{d}{d-1}} \to \cdots \to Q_{\fv_0}^{\oplus m\binom{d}{0}} \to V \to 0.
\]
Moreover, we have $\operatorname{pd}_{\g\operatorname{-Wmod}^{\chi}} V = \dim \g^e \le \operatorname{pd}_{\g\Mod} V$.
\end{cor}
\begin{proof}
Set $M:=\operatorname{Wh}_{\chi}(V)$, so that $\dim_\C M=m$ and $V\cong\operatorname{Sk}(M)$ by Theorem~\ref{thm::Skr}. Since $\operatorname{Sk}=Q_{\fv_0}\otimes_{U(\g,e)}\_$ is an exact equivalence with $\operatorname{Sk}(U(\g,e))=Q_{\fv_0}$, applying it to the free resolution $K_\bullet(A)\otimes_AM\to M$ from Theorem~\ref{thm::bimod-res}(iii) gives the displayed resolution, whose terms are projective in $\g\operatorname{-Wmod}^{\chi}$. It follows by Proposition~\ref{appB::prop-step-ext} that $\operatorname{pd}_{\g\operatorname{-Wmod}^{\chi}}V=\operatorname{pd}_{U(\g,e)\Mod}M=d$. Finally, since $\g\operatorname{-Wmod}^{\chi}$ is extension full in $\g\sMod$ by Theorem~\ref{thm::Wmod-extfull}(i), a non-zero class in $\Ext^d_{\g\operatorname{-Wmod}^{\chi}}(V,N)$, for a suitable $N$, remains non-zero in $\Ext^d_{\g}(V,N)$. Therefore, we have $d\le\operatorname{pd}_{\g\Mod}V$.
\end{proof}

\begin{rem}\label{rem::CE-Koszul}
The two boundary cases of Theorems~\ref{thm::gldim-Uge0} and \ref{thm::bimod-res} recover classical results. When $e = 0$, we have $U(\g, 0) = U(\g)$ and $\g^e = \g$, the Kazhdan filtration is the PBW filtration with degrees doubled, and the bimodule Chevalley--Eilenberg resolution $U(\g) \otimes_\C \Lambda^\bullet \g \otimes_\C U(\g) \to U(\g)$ may be taken as the exact sequence \eqref{eq::bimod-res}. In this case, we recover the theorem of Cartan and Eilenberg \cite[Chapter XIII, Theorem 8.2]{CE56} that $\operatorname{gl{.}dim}\, U(\g) = \dim \g$, as well as the well-known fact that every non-zero finite-dimensional $\g$-module has projective dimension $\dim \g$. When $e = e_{\rm reg}$ is a regular nilpotent element of $\g$, the algebra $U(\g, e_{\rm reg}) \cong Z(\g)$ is a polynomial algebra in $\dim\mf h$ variables by Kostant's theorem \cite{Ko78}, and the Koszul resolution of the diagonal $Z(\g)$-bimodule $Z(\g)$ may be taken as the exact sequence \eqref{eq::bimod-res}. In this case, we recover Hilbert's Syzygy Theorem $\operatorname{gl{.}dim}\, Z(\g) = \dim\mf h$.
\end{rem}

\subsection{Homological properties of the finite $W$-superalgebra $\mc W$} \label{subsec::GG-W-findim}
We retain the notation and setup from Section~\ref{subsec::WUge}. This subsection is devoted to the homological properties and the finitistic dimension of the Gan--Ginzburg finite $W$-superalgebra $\mc W$. If $r=\dim\tg(-1)$ is even, then $\mc W\cong U(\tg,e)$ and there is nothing new to prove. In the remainder of this subsection, we therefore assume that $r = \dim \tg(-1)$ is odd. Let
\[
\begin{aligned}
F(\_)&:=U(\tg,e)\otimes_{\mc W}\ \_:
\mc W\sMod\longrightarrow U(\tg,e)\sMod,\\
G(\_)&:U(\tg,e)\sMod\longrightarrow\mc W\sMod
\end{aligned}
\]
denote the induction and restriction functors via the inclusion $\mc W = \mc W_{\fv} \hookrightarrow U(\tg,e)$. By \cite[Lemma 12]{CCS26b}, for any $X \in U(\tg,e)\sMod$ and $Y \in \mc W\sMod$, there are natural isomorphisms
\begin{equation}\label{eq::FG-GF}
F(G(X)) \cong X \oplus \Pi X \quad \text{and} \quad G(F(Y)) \cong Y \oplus \Pi Y.
\end{equation}

By Theorem~\ref{thm::Clifford-structure}, we can identify the Clifford generator $\mathsf c$ with its image in $U(\tg,e)$. Then $U(\tg,e) = \mc W \oplus \mc W\mathsf c$, $\mathsf c^2 = \frac12$, and $\mathsf c w = (-1)^{|w|}w\mathsf c$ for all homogeneous $w\in\mc W$. In particular, $U(\tg,e)$ is free of rank two both as a left and as a right $\mc W$-module, with basis $\{1,\mathsf c\}$. It follows that the functors $F$ and $G$ are exact, and that the coinduction functor
\[
\Coind(\_):=\Hom_{\mc W}(U(\tg,e),\_):\mc W\sMod\longrightarrow U(\tg,e)\sMod
\]
is exact as well. Since $F$ is left adjoint to $G$ and $G$ is left adjoint to $\Coind$ by the standard tensor-Hom adjunction, we may conclude that both $F$ and $G$ preserve projective objects.

We are now ready to compare the homological dimensions of $\mc W$ and $U(\tg,e)$ and complete the proof of Theorem~\ref{main::thmB}.

\begin{thm}\label{thm::global-dim}
Let $X \in U(\tg,e)\sMod$ and $Y \in \mc W\sMod$. Then
\begin{enumerate}[(i)]
\item The projective dimensions are preserved under $F$ and $G$, that is,
\[
\operatorname{pd}_{U(\tg,e)\sMod} X = \operatorname{pd}_{\mc W\sMod} G(X) \qquad\text{and}\qquad \operatorname{pd}_{\mc W\sMod} Y = \operatorname{pd}_{U(\tg,e)\sMod} F(Y).
\]
\item The finitistic dimensions of $\mc W$ and $U(\tg,e)$ coincide and are given by
\[
\operatorname{fin{.}dim}\, \mc W = \operatorname{fin{.}dim}\, U(\tg,e) = \operatorname{gl{.}dim}\, U(\g,e) = \dim \g^e.
\]
In particular, Theorem~\ref{main::thmB} holds.
\end{enumerate}
\end{thm}

\begin{proof}
(i) Since $G$ and $F$ are exact and preserve projectives by the discussion above, we have $\operatorname{pd}_{\mc W\sMod} G(X) \le \operatorname{pd}_{U(\tg,e)\sMod} X$ and $\operatorname{pd}_{U(\tg,e)\sMod} F(Y) \le \operatorname{pd}_{\mc W\sMod} Y$. Combining these inequalities with the isomorphism $F(G(X)) \cong X \oplus \Pi X$ from \eqref{eq::FG-GF} and $\operatorname{pd}_{U(\tg,e)\sMod} \Pi X = \operatorname{pd}_{U(\tg,e)\sMod} X$, we obtain
\[
\begin{aligned}
\operatorname{pd}_{U(\tg,e)\sMod}X
 &=\operatorname{pd}_{U(\tg,e)\sMod}(X\oplus\Pi X)
  =\operatorname{pd}_{U(\tg,e)\sMod}F(G(X))\\
 &\leq\operatorname{pd}_{\mc W\sMod}G(X)
  \leq\operatorname{pd}_{U(\tg,e)\sMod}X,
\end{aligned}
\]
so $\operatorname{pd}_{U(\tg,e)\sMod} X = \operatorname{pd}_{\mc W\sMod} G(X)$. Similarly, $G(F(Y)) \cong Y \oplus \Pi Y$ implies $\operatorname{pd}_{\mc W\sMod} Y = \operatorname{pd}_{U(\tg,e)\sMod} F(Y)$.

(ii) By (i), $F$ and $G$ preserve finite projective dimensions, and hence $\operatorname{fin{.}dim}\, \mc W = \operatorname{fin{.}dim}\, U(\tg,e)$. Combining Theorem~\ref{thm::Wmod-extfull}(ii) and Theorem~\ref{thm::gldim-Uge0} yields $\operatorname{fin{.}dim}\, \mc W = \operatorname{fin{.}dim}\, U(\tg,e) = \operatorname{gl{.}dim}\, U(\g, e) = \dim \g^e$, proving (ii) and Theorem~\ref{main::thmB}.
\end{proof}

\begin{rem}\label{rem::Frobenius}
The projection $p_0 : U(\tg,e) = \mc W \oplus \mc W\mathsf c \to \mc W$ onto the first summand is an even homomorphism of $(\mc W,\mc W)$-bimodules, and one can check directly that the assignment
\[
x \otimes y\longmapsto \big(u\mapsto (-1)^{|u|(|x|+|y|)} p_0(ux) y\big), \text{ for }u, x \in U(\tg,e),\ y \in Y,
\]
defines an isomorphism $F(Y)\cong\Coind(Y)$ which is natural in $Y \in \mc W\sMod$. Therefore, $U(\tg,e)$ is a Frobenius extension of $\mc W$, the functors $F$ and $G$ also preserve injective objects, and the equalities in Theorem~\ref{thm::global-dim}(i) remain valid for injective dimensions.
\end{rem}

\section{Extension fullness and homological dimensions of Whittaker categories} \label{sec::appendix}

In this section, we establish the extension fullness of the Whittaker category $\mc N(\zeta)$ inside $U(\g, e)\sMod$, where $e$ is the regular nilpotent element in the Levi subalgebra $\fl = \fl_\zeta \subseteq \g$ determined by $\zeta$, thereby proving Theorem~\ref{main::thmC}. Combining this extension full embedding with our global dimension formula $\operatorname{gl{.}dim}\, U(\g, e) = \dim \g^e$ from Theorem~\ref{thm::gldim-Uge0}, we then determine the global dimension of $\mc N(\zeta)$ and the finitistic dimension of $\tN(\zeta)$. We will complete the proof of Corollary~\ref{main::corC} and deduce the corresponding results for the BGK category $\mc O^{\rm fin}(\theta, e)$.

\subsection{Setup and the categorical embedding $\Upsilon$} \label{subsec::setup-Phi}
Let $\g$ be a complex reductive Lie algebra with a fixed triangular decomposition $\g = \mf n^- \oplus \h \oplus \mf n$, and let $\zeta : \mf n \to \C$ be an arbitrary  character. Recall from Section~\ref{subsec::MMS} that the support $\Sigma_\zeta = \{\alpha \in \Sigma_\oa \mid \zeta(\g^\alpha) \neq 0\}$ of $\zeta$ determines a   parabolic subalgebra $\fp = \fl_\zeta \oplus \fu$ with Levi subalgebra $ \mf l:=\fl_\zeta$ and nilradical $\fu$. Let $\fp^- = \fl_\zeta \oplus \fu^-$ be the opposite parabolic subalgebra, and set $\mf n_{\fl} := \mf n \cap \fl$ and $\mf n_{\fl}^- := \mf n^- \cap \fl$.  We may note that the restriction $\zeta|_{\mf n_{\fl}}$ is non-singular, and $\zeta|_{\fu} = 0$.

Fix a non-degenerate $\g$-invariant symmetric bilinear form $(\_|\_)$ on $\g$, and choose root vectors $e_\alpha \in \g^\alpha \subset \mf n$ and $f_\alpha \in \g^{-\alpha} \subset \mf n^-$ for each $\alpha \in \Sigma_\oa$. Since $\zeta|_{\mf n_{\fl}}$ is non-singular, there exists a   principal nilpotent element $e$ of $\fl$ lying in $\mf n_{\fl}^-$ 
such that the linear functional $\chi(\_) := (e|\_) \in \g^\ast$ satisfies
\begin{equation}\label{app::eq-chi}
\chi|_{\mf n_{\fl}} = \zeta|_{\mf n_{\fl}} \quad \text{and} \quad \chi|_{\fu \oplus \h \oplus \mf n^-} = 0.
\end{equation}
When $e=0$, we set $h=f=0$. Otherwise, we embed $e$ into the principal $\mf{sl}(2)$-triple $\{e, h, f\} \subset [\fl, \fl]$ with $h = -2\rho_{\fl}^\vee \in \h \cap [\fl, \fl]$ and $f \in \mf n_{\fl}$, where $\rho_{\fl}^\vee\in\h$ denotes the half-sum of the positive coroots of $\fl$. The $\ad\, h$-eigenspace decomposition $\Gamma : \g = \bigoplus_{k \in \Z} \g(k)$ defines the Dynkin good $\Z$-grading for $e$.   Fixing an $\ad\,\mf z(\fl)$-invariant Lagrangian subspace $\fv_0 \subseteq \g(-1)$ with respect to the symplectic form $\omega_\chi(v,w) = \chi([v,w])$ as in Section~\ref{subsubsec::def-W-Uge}, we obtain the nilpotent subalgebra
\[
\mf m = \fv_0 \oplus \bigoplus_{k \le -2} \g(k),
\]
the generalized Gelfand--Graev module $Q_{\fv_0} = U(\g)/I_{\fv_0} \cong \Ind_{\mf m}^{\g} \C_\chi$, and the finite $W$-algebra $U(\g, e) = \End_{\g}(Q_{\fv_0})^{\op}$.  
By Skryabin's equivalence (see Theorem~\ref{thm::Skr}), the functors
\[
\begin{aligned}
\operatorname{Sk}&=Q_{\fv_0}\otimes_{U(\g,e)}\ \_:
U(\g,e)\sMod\xrightarrow{\;\sim\;}\g\operatorname{-Wmod}^\chi,\\
\operatorname{Wh}_\chi&:\g\operatorname{-Wmod}^\chi
\xrightarrow{\;\sim\;}U(\g,e){\sMod}
\end{aligned}
\]
are mutually quasi-inverse equivalences of abelian categories.

Let $\mf t := \mf z(\fl) \subset \h^e$ denote the center of the Levi subalgebra $\fl$. Since $\mf t \subset \g^e(0)$ and $\mf m$ is $\ad\,\mf t$-stable, there is a canonical Lie algebra embedding $\mf t \hookrightarrow U(\g, e)$; see \cite[Theorem 3.3]{BGK08} and  \cite[Section 2]{Los12}. Following \cite{CW25, Los12}, we  fix an integral element $\theta \in \mf t \subset \h^e$ such that
\[
\fl = \g_{\theta, 0}, \qquad \fu = \bigoplus_{k > 0} \g_{\theta, k}, \qquad \fu^- = \bigoplus_{k < 0} \g_{\theta, k},
\]
where $\g_{\theta, k} := \{x \in \g \mid [\theta, x] = k x\}$. Under the adjoint action of $\theta$, the finite $W$-algebra $U(\g, e)$ acquires a $\Z$-grading
\[
U(\g, e) = \bigoplus_{k \in \Z} U(\g, e)_k, \qquad U(\g, e)_k := \{ u \in U(\g, e) \mid [\theta, u] = k u \}.
\]
    Set $U(\g, e)_{>0} := \bigoplus_{k > 0} U(\g, e)_k$ and $U(\g, e)_{\ge r} := \bigoplus_{k \ge r} U(\g, e)_k$ for $r \ge 1$. Following \cite[Section 3]{Los12},  we consider finitely generated $U(\g,e)$-modules $V$ satisfying $U(\g,e)_{\ge r}v=0$ for every $v\in V$ and $r\gg0$. Denote by $\mc O(\theta,e)$ the full subcategory of those modules $V$ for which $\dim_\C V^{U(\g,e)_{>0}}<\infty$, and let $\mc O^{\rm fin}(\theta,e)$ be the full subcategory of finite-length objects in  $\mc O(\theta,e)$. We may note that $\mf t=\mf z(\fl)$ acts locally finitely, but not necessarily semisimply, on the objects of $\mc O(\theta,e)$, so that $\mc O(\theta,e)$ is the thick version of the category $\mc O$ of \cite{BGK08}.\footnote{This category is denoted by $\mc O(\theta)$ in \cite{Los12}, and its full subcategory of finite-length objects is denoted by $\mc O(\theta,e)^{\rm fin}$ in \cite{CC25}.}

Since $Z(\g)$ acts on $Q_{\fv_0}$ by $\g$-module endomorphisms, there is a natural homomorphism $Z(\g)\to U(\g,e)$. This homomorphism is injective and its image is the center of $U(\g,e)$; see \cite[Section~2]{Los12}. We shall identify $Z(\g)$ with the center of $U(\g,e)$.

For reductive $\g$, it follows by \cite[Propositions 3.3--3.4, Lemma 3.5 and Corollary 3.6]{Los12} that $\mf t$ acts locally finitely, the generalized $\theta$-weight spaces are finite-dimensional, their weights lie in a finite union of sets $c-\Z_{\ge0}$ with $c\in\C$, and every object has finite length. Therefore,  $\mc O^{\rm fin}(\theta,e)=\mc O(\theta,e)$. When $e$ is principal in $\fl$, the equivalence in \cite[Theorem 4.1 and Proposition 4.2]{Los12} identifies this category with the Whittaker category $\mc N(\zeta)$. In particular, when $e=0$, we recover the thick category $\mc N(0)$.  Under the standing assumption that $e$ is principal in $\fl$, a $U(\g,e)$-module $V$ belongs to $\mc O^{\rm fin}(\theta,e)$ if and only if $V$ is finitely generated, $Z(\g)$ and $\mf t$ act locally finitely on $V$, and $U(\g,e)_{\ge r}v=0$ for every $v\in V$ and all sufficiently large $r$.

By Losev's equivalence \eqref{eq::Losev-intro} from \cite[Theorem 4.1]{Los12}, there is an equivalence of abelian categories
\begin{equation}\label{app::eq-Losev}
\mc L : \mc O^{\rm fin}(\theta, e) \xrightarrow{\;\sim\;} \mc N(\zeta)
\end{equation}
such that $\operatorname{Ann}_{Z(\g)}(V)=\operatorname{Ann}_{Z(\g)}(\mc L(V))$, for $V\in\mc O^{\rm fin}(\theta,e)$; see \cite[Theorem~4.1(1)]{Los12} and \cite[Theorem~1.2.2(iii)]{Los10b}. Composing $\mc L^{-1}$ with the natural inclusion $\iota : \mc O^{\rm fin}(\theta, e) \hookrightarrow U(\g, e)\sMod$ and Skryabin's equivalence $\operatorname{Sk}$ yields a fully faithful exact embedding of abelian categories:
\begin{equation}\label{app::eq-Phi}
\Upsilon := \operatorname{Sk} \circ \iota \circ \mc L^{-1} : \mc N(\zeta) \xrightarrow[\sim]{\;\mc L^{-1}\;} \mc O^{\rm fin}(\theta, e) \overset{\iota}{\hookrightarrow} U(\g, e){\sMod} \xrightarrow[\sim]{\;\operatorname{Sk}\;} \g\operatorname{-Wmod}^\chi.
\end{equation}

\subsection{Extension fullness of $\mc O^{\rm fin}(\theta, e)$ and $\mc N(\zeta)$}\label{subsec::ext-full-proof}

We now establish the extension fullness of the embeddings $\iota$ and $\Upsilon$ constructed in \eqref{app::eq-Phi}. In the rest of the paper, we use the fixed Dynkin grading and $\mf t$-stable Lagrangian of Section~\ref{subsec::setup-Phi}. 

\begin{thm}\label{app::thm-main}
Let $\g$ be a complex reductive Lie algebra, $\zeta : \mf n \to \C$ an arbitrary character, $\fp = \fl \oplus \fu$ the standard parabolic subalgebra associated with $\zeta$, and $e$ the corresponding regular nilpotent element in $\fl$. Then the inclusion $\iota : \mc O^{\rm fin}(\theta, e) \hookrightarrow U(\g, e)\sMod$ and the categorical embedding $\Upsilon : \mc N(\zeta) \hookrightarrow \g\operatorname{-Wmod}^\chi$ in \eqref{app::eq-Phi} are \emph{extension full}. Consequently, for all $M, N \in \mc N(\zeta)$ and all $d \ge 0$, we have canonical isomorphisms
\[
\Ext^d_{\mc N(\zeta)}(M, N) \cong \Ext^d_{\mc O^{\rm fin}(\theta, e)}(\mc L^{-1}M, \mc L^{-1}N) \cong \Ext^d_{U(\g, e)\sMod}(\mc L^{-1}M, \mc L^{-1}N).
\]
\end{thm}

For any associative $\C$-algebra $A$, let $A\mod$ denote
the full subcategory of $A\Mod$ consisting of finitely
generated modules.

The proof of Theorem~\ref{app::thm-main} proceeds in three steps. Recall that $Z(\g)$ is identified with the center of $A=U(\g,e)$, and that every object of $\mc O^{\rm fin}(\theta,e)$ is a finite direct sum of objects annihilated by powers of maximal ideals $\mmax_\xi$ of $Z(\g)$. In the first step, we consider the objects annihilated by $\mmax_\xi$ itself, which form the category $\mc O$ for the central reduction $A_\xi=A/\mmax_\xi A$. For regular central characters $\xi$ which are sufficiently dominant, the algebra $A_\xi$ is the algebra of global sections of a quantization of the resolved nilpotent Slodowy slice for which abelian localization holds, and it follows by the results of \cite{BLPW16} that this category has a projective generator and is extension full in $A_\xi\Mod$; see Lemma~\ref{lem:regular-fibre}. In the second step, we use the freeness of $A$ over $Z(\g)$ to lift projective objects along the quotients $A/\mmax_\xi^nA$, and we deduce that the category of objects annihilated by some power of $\mmax_\xi$ is extension full in $A\Mod$; see Proposition~\ref{prop:central-thickening} and Corollary~\ref{cor:regular-thick-block}. In the third step, we use translation functors to pass from these central characters to arbitrary ones; see Proposition~\ref{prop::C-translation-descent}.

\subsubsection{Auxiliary lemmas} We begin with the following useful lemma on extension fullness.

\begin{lem}\label{lem:central-torsion}
Let $A$ be a left Noetherian algebra and let $I$ be a two-sided ideal generated by finitely many central elements. Let $\mc T_I$ denote the full subcategory of $A\Mod$ consisting of all modules $M$ such that every $v\in M$ is annihilated by some power of $I$, and let $\mc C_I$ denote its full subcategory of finitely generated modules. Then both inclusions
\[
 \mc C_I\hookrightarrow\mc T_I\hookrightarrow A\Mod
\]
are extension full.  
\end{lem}

\begin{proof}
Write $I=(z_1,\ldots,z_r)A$, with all $z_j$ central. We first claim that the injective envelope $E$ in $A\Mod$ of any $T\in\mc T_I$ again belongs to $\mc T_I$. Let $x\in E$, and set $L:=Ax$ and $K:=L\cap T$. Since $L$ is Noetherian, the submodule $K\subseteq T$ is finitely generated, and so there exists $n\geq1$ such that $I^nK=0$. We may note that $K$ is essential in $L$, since $T$ is essential in $E$, and that the ideal $I^n$ is generated by central elements. Therefore, it follows by the left-hand version of \cite[Theorem~4.2.2 and Proposition~4.2.6]{MR01} that $I^{nm}L=0$, for some $m\geq1$. This proves the claim. Consequently, by successively taking injective envelopes and cokernels, we obtain, for every object of $\mc T_I$, an injective resolution in $A\Mod$ whose terms belong to $\mc T_I$. Since these terms are also injective in $\mc T_I$, this resolution computes the extension groups both in $\mc T_I$ and in $A\Mod$. Therefore, $\mc T_I$ is extension full in $A\Mod$.

To show that $\mc C_I\hookrightarrow\mc T_I$ is extension full, we may note that $\mc C_I$ is a Serre subcategory of $A\Mod$, since $A$ is left Noetherian. Let $M\in\mc C_I$, and let $X\twoheadrightarrow M$ be an epimorphism in $\mc T_I$. Then there exists a finitely generated submodule $X'\subseteq X$ such that the restriction $X'\to M$ is an epimorphism, and we have $X'\in\mc C_I$. It follows by \cite[Proposition~3]{CM15} that $\mc C_I\hookrightarrow\mc T_I$ is extension full.   This completes the proof.
\end{proof}

\begin{lem}\label{lem:flat-module-lift}
Let $R'\twoheadrightarrow R$ be a surjection of local Artinian $\C$-algebras with residue field $\C$, with kernel $J$ satisfying $\mf r'J=0$, where $\mf r'$ is the maximal ideal of $R'$. Let $A'$ be an $R'$-flat algebra with central $R'$-action. Put \[
 A_R=R\otimes_{R'}A',\qquad A_0=\C\otimes_{R'}A'.
\]
Let $P_R$ be an $R$-flat $A_R$-module, with special fiber $P=\C\otimes_RP_R$. If $\Ext^2_{A_0}(P,P)=0$, then there exist an $R'$-flat $A'$-module $P_{R'}$ and an isomorphism $R\otimes_{R'}P_{R'}\simeq P_R$.  If, in addition, $P$ is finitely generated over $A_0$, then $P_{R'}$ is finitely generated over $A'$.
\end{lem}

\begin{proof}
Since $J$ is a proper ideal of the local ring $R'$, we have $J\subseteq\mf r'$, and hence $J^2\subseteq\mf r'J=0$. Recall that a flat module over a local Artinian ring is free. Therefore, we may choose an isomorphism of $R$-modules $P_R\simeq R\otimes_\C P$. We define the free $R'$-module
\[
 P_{R'}^{\mathrm{lin}}:=R'\otimes_\C P,
\]
so that $R\otimes_{R'}P_{R'}^{\mathrm{lin}}\simeq P_R$ as $R$-modules. Similarly, the $R'$-module $A'$ is free. By choosing an $R'$-basis of $A'$ containing $1$ and lifting the matrices by which the images of its elements in $A_R$ act on $P_R$, with the identity matrix for $1$, we obtain a unital $R'$-linear map
\[
 \widetilde\rho:A'\longrightarrow
 \End_{R'}(P_{R'}^{\mathrm{lin}})
\]
whose reduction is the given action on $P_R$. We may note that such a lifting exists even when the bases are infinite, since each column of a matrix representing a linear map has finite support and its finitely many entries can be lifted. The defect
\[c(a,b)=\widetilde\rho(a)\widetilde\rho(b)-\widetilde\rho(ab)
\]
of $\widetilde\rho$ has image in $J\otimes_\C P$. Since $\mf r'J=0$, it follows that $c(a,b)$ depends only on the images of $a,b$ in $A_0$ and on the image of its argument in $P$. Therefore, $c$ defines a normalized Hochschild two-cochain with values in
\[
 H=\Hom_\C(P,J\otimes_\C P),
\]
where the left and right $A_0$-actions are induced by the original action on $P$. By the associativity of the multiplication in $A'$, we have
\[
 a\,c(b,d)-c(ab,d)+c(a,bd)-c(a,b)\,d=0.
\] Therefore, $c$ is a Hochschild cocycle.

Let $\operatorname{HH}^\bullet$ denote Hochschild cohomology, and let $\delta$ denote its cochain differential. It follows by \cite[Theorem~8.7.10 and Lemma~9.1.9]{W94} that
\[
 \operatorname{HH}^2(A_0,H)
 \simeq \Ext^2_{A_0}(P,J\otimes_\C P)
 \simeq J\otimes_\C\Ext^2_{A_0}(P,P)=0.
\] 
Therefore, there exists a normalized one-cochain $\phi:A_0\to H$ such that $\delta\phi=c$. Regarding $\phi$ as an $R'$-linear map on $A'$ via the reduction $A'\to A_0$, we set $\rho':=\widetilde\rho-\phi$. Since $J^2=0$, the defect of $\rho'$ is $c-\delta\phi=0$, and we have $\rho'(1)=1$. Therefore, $\rho'$ defines the required $A'$-module structure on the free $R'$-module $P_{R'}^{\mathrm{lin}}$, which we denote by $P_{R'}$. Finally, suppose that $P$ is generated by finitely many elements over $A_0$, and let $L$ be the $A'$-submodule of $P_{R'}$ generated by lifts of these elements. Then we have $P_{R'}/L=\mf r'(P_{R'}/L)$. Since $\mf r'$ is nilpotent, it follows that $P_{R'}=L$. This completes the proof.
\end{proof}

\begin{prop}
\label{prop:central-thickening}
Let $A$ be a left Noetherian $\C$-algebra. Suppose that $A$ is  flat over a finitely generated commutative central subalgebra $Z$. Fix a maximal ideal $\mmax\subset Z$ such that  $Z/\mmax=\C$. 
Let $\mc C_{\mmax}$ be the category of finitely generated $A$-modules annihilated by some power of $\mmax$. Let $\mc B$ be a full Serre subcategory of $\mc C_{\mmax}$, and define
\[
 \mc B_n=\{M\in\mc B:\mmax^nM=0\}.
\]  
Assume that $\mc B_1$ has enough projectives and that $\mc B_1\hookrightarrow A/\mmax A\Mod$ is extension full. Then $\mc B\hookrightarrow A\Mod$ is extension full.
\end{prop}
\begin{proof}
In this proof, we set 
\[
 R_n=Z/\mmax^n,\qquad A_n=A/\mmax^nA, \text{ for }n\geq1.
\] 
Since $\mc B_1$ is extension full in $A_1\Mod$, for every projective object $P\in\mc B_1$, we have 
\begin{equation}\label{eq:fibre-projective-acyclic}
 \Ext^q_{A_1}(P,N)=0, \text{ for }q>0,\ N\in\mc B_1.
\end{equation}
In particular, we have $\Ext^2_{A_1}(P,P)=0$. We may note that each $A_n$ is $R_n$-flat and that the kernel of $R_{n+1}\twoheadrightarrow R_n$ is $\mmax^n/\mmax^{n+1}$. Therefore, by applying Lemma~\ref{lem:flat-module-lift} repeatedly, we obtain $R_n$-flat, finitely generated $A_n$-modules $P_n$ such that $P_1=P$ and $R_n\otimes_{R_{n+1}}P_{n+1}\simeq P_n$, for $n\geq1$. Since $P_n$ is $R_n$-flat, its $\mmax$-adic subquotients are given by
\begin{equation}\label{eq:lift-filtration}
 \mmax^jP_n/\mmax^{j+1}P_n
 \simeq (\mmax^j/\mmax^{j+1})\otimes_\C P, \text{ for }0\leq j<n,
\end{equation}
each of which is a finite direct sum of copies of $P$. Since $\mc B$ is closed under extensions, it follows that $P_n\in\mc B_n$.
 
We next show that $\Ext^q_{A_n}(P_n,N)=0$, for all $q>0$ and $N\in\mc B_n$. Suppose first that $N\in\mc B_1$. Let $\otimes^{\mathbf L}$ denote the derived tensor product. By flatness and derived base change, we have
\begin{align*}
 A_1\otimes^{\mathbf L}_{A_n}P_n
 &\simeq (\C\otimes^{\mathbf L}_{R_n}A_n)
                 \otimes^{\mathbf L}_{A_n}P_n
 \simeq \C\otimes^{\mathbf L}_{R_n}P_n\simeq P,
\end{align*}
and so it follows by the derived tensor-Hom adjunction that 
\begin{equation}\label{eq:finite-thickening-adjunction}
 \Ext^q_{A_n}(P_n,N)\simeq\Ext^q_{A_1}(P,N)=0, 
 \text{ for }q>0.
\end{equation}
In general, any $N\in\mc B_n$ has a finite $\mmax$-adic filtration with subquotients in $\mc B_1$. Therefore, by \eqref{eq:finite-thickening-adjunction} and the long exact sequences of extension groups, we obtain
\begin{equation}\label{eq:finite-thickening-acyclic}
 \Ext^q_{A_n}(P_n,N)=0, \text{ for }q>0 \text{ and } N\in\mc B_n.
\end{equation}

We now show that every object $N$ of $\mc B_n$ is a quotient of a module of the form $P_n$. Let $P\twoheadrightarrow N/\mmax N$ be an epimorphism with $P$ projective in $\mc B_1$. Since $\Ext^1_{A_n}(P_n,\mmax N)=0$ by \eqref{eq:finite-thickening-acyclic}, the induced homomorphism $P_n\to N/\mmax N$ lifts to a homomorphism $P_n\to N$, whose cokernel $D$ satisfies $D=\mmax D$. Since $\mmax^nD=0$, it follows that $D=0$, and so $N$ is a quotient of $P_n$. We may note that $\mc B_n$ is a Serre subcategory of $A_n\mod$. Therefore, the case $q=1$ of \eqref{eq:finite-thickening-acyclic} implies that each $P_n$ is projective in $\mc B_n$, and hence every object of $\mc B_n$ has a projective resolution in $\mc B_n$ by modules of the form $P_n$.

Let $M,N\in\mc B_n$, and fix such a projective resolution of $M$. By \eqref{eq:finite-thickening-acyclic}, applying $\Hom_{A_n}(-,N)$ to this resolution computes both the extension groups in $\mc B_n$ and the extension groups over $A_n$. Therefore, the canonical maps
\begin{equation}\label{eq:fixed-n-comparison}
 \Ext^q_{\mc B_n}(M,N)\xrightarrow{\sim}\Ext^q_{A_n}(M,N)
\end{equation}
are isomorphisms, for $q\geq0$.

We now pass to $\mc B$. Let $M,N\in\mc B$, and fix an integer $n_0\ge1$ such that $\mmax^{n_0}M=\mmax^{n_0}N=0$, so that $M,N\in\mc B_n$, for every $n\ge n_0$. For each $q\ge0$, we claim that the inclusions of the corresponding categories induce isomorphisms
\begin{align}
 \Ext^q_{\mc B}(M,N)
 &\simeq\varinjlim_{n\ge n_0}
 \Ext^q_{\mc B_n}(M,N),\label{eq:colim-small}\\
 \Ext^q_{\mc C_{\mmax}}(M,N)
 &\simeq\varinjlim_{n\ge n_0}
 \Ext^q_{A_n\mod}(M,N).
 \label{eq:colim-large}
\end{align}
It suffices to show that the natural maps from the direct limits to the corresponding extension groups are bijective. The case $q=0$ follows from the fullness of the inclusions. Suppose that $q\ge1$. Then every extension class is represented by an exact sequence
\[
0\longrightarrow N\longrightarrow E_{q-1}\longrightarrow\cdots
\longrightarrow E_0\longrightarrow M\longrightarrow0.
\]
Since there exists $n\ge n_0$ such that $\mmax^nE_i=0$, for all $i$, this sequence lies in $\mc B_n$ (resp., $A_n\mod$), which proves the surjectivity. To prove the injectivity, recall that two such exact sequences represent the same extension class if and only if they are connected by a finite chain of morphisms of exact sequences, in either direction, which restrict to the identity maps on $M$ and $N$. Since all modules occurring in such a chain are annihilated by a common power of $\mmax$, the same chain shows that the two sequences represent the same extension class in $\mc B_n$ (resp., $A_n\mod$), for $n$ sufficiently large. This proves \eqref{eq:colim-small} and \eqref{eq:colim-large}.

Since $A_n$ is left Noetherian, the category $A_n\mod$ is extension full in $A_n\Mod$ by \cite[Corollary~1(ii)]{CM15}. Therefore, by taking the direct limit of the isomorphisms \eqref{eq:fixed-n-comparison}, we obtain
\[
 \Ext^q_{\mc B}(M,N)
 \simeq\Ext^q_{\mc C_{\mmax}}(M,N).
\]
Finally, we may note that $\mc C_{\mmax}$ is the category $\mc C_I$ of Lemma~\ref{lem:central-torsion} for $I=\mmax A$, since a power of $\mmax$ which annihilates a finite set of generators of a module annihilates the whole module. Therefore, it follows by Lemma~\ref{lem:central-torsion} that $\Ext^q_{\mc C_{\mmax}}(M,N)\simeq\Ext^q_A(M,N)$. This completes the proof.
\end{proof} 

\subsubsection{Regular central fibers}\label{subsubsec::regular-fibres}
In this subsection, we establish several useful results needed for the proof of Theorem~\ref{app::thm-main}.  Let $\xi:Z(\g)\to\C$ be an arbitrary central character. We retain the setup of Section~\ref{subsec::setup-Phi} and set
\[
 A=U(\g,e),\qquad Z=Z(\g)\simeq Z(A),\qquad
 \mc B=\mc O^{\mathrm{fin}}(\theta,e)_\oa.
\]
We define $\mmax_\xi:=\ker\xi$, which is a maximal ideal of $Z$ and should not be confused with the nilpotent subalgebra $\mf m$, and set 
\[
 A_{\xi}=A/\mmax_{\xi} A,\qquad
 \mc B_{\xi,1}=\{M\in\mc B:\mmax_\xi M=0\}.
\]

The first step of the proof of Theorem~\ref{app::thm-main} relies on the theory of quantizations of conical symplectic resolutions developed in \cite{BLPW16}. Recall that the central reduction $A_\xi$ is a quantization of the nilpotent Slodowy slice, that is, of the intersection of $e+\g^f$ with the nilpotent cone of $\g$, and that the preimage $X$ of this slice under the Springer resolution is a symplectic resolution of it; see \cite{Gin09}. Under this identification, the category $\mc B_{\xi,1}$ is the algebraic category $\mc O$ of \cite{BLPW16} associated with the Hamiltonian action on $X$ of the cocharacter determined by $\theta$. We shall use two results from \cite{BLPW16}. The first one asserts that this category has a projective generator and is extension full, provided that abelian localization holds and the Hamiltonian action has finitely many fixed points. The second one asserts that abelian localization holds for all sufficiently positive periods. We verify the finiteness of the fixed points in Lemma~\ref{lem:finite-fixed}, recall the general statement in Proposition~\ref{prop::BLPW-input}, and apply it to $A_\xi$ in Lemma~\ref{lem:regular-fibre}.

For a reductive Lie algebra $\mf a$, we denote by $\operatorname{Nil}(\mf a)$ its nilpotent cone. Let $\mc F$ denote the variety of Borel subalgebras of $\g$, and for $\mf b'\in\mc F$, let $\mf n_{\mf b'}$ denote its nilradical. We set
\[
 X_0:=(e+\g^f)\cap\operatorname{Nil}(\g),\qquad X:=\{(x,\mf b')\in X_0\times\mc F: x\in\mf n_{\mf b'}\},
\]
and we refer to $X_0$ and $X$ as the nilpotent Slodowy slice and the resolved nilpotent Slodowy slice, respectively. Since $\theta$ is integral, there is a cocharacter of the adjoint group of $\g$ whose differential sends $1$ to $\ad\,\theta$. We denote its image by $T_\theta$, which acts on $X_0$ and on $X$ by the adjoint action.

\begin{lem}\label{lem:finite-fixed}
Let $W_{\fl}=W_\zeta$ be the Weyl group of $\fl$. Then $T_\theta$ has exactly $\lvert W\rvert/\lvert W_{\fl}\rvert$ fixed points on $X$.
\end{lem}

\begin{proof}
We may note that the nilpotent cone and the flag variety of $\g$ coincide with those of $[\g,\g]$, and so we may assume that $\g$ is semisimple. Since $\g^{T_\theta}=\fl$, the first coordinate of a $T_\theta$-fixed point of $X$ belongs to
\[
 (e+\g^f)\cap\fl\cap\operatorname{Nil}(\g)
   =(e+\fl^f)\cap\operatorname{Nil}(\fl)=\{e\}.
\] Here the last equality follows from Kostant's theorem that the slice $e+\fl^f$ meets $\operatorname{Nil}(\fl)$ only at $e$, since $e$ is regular nilpotent in $\fl$. We may note that the orbits of the Levi subgroup with Lie algebra $\fl$ on $\mc F^{T_\theta}$ are indexed by $W_{\fl}\backslash W$, and that, on each orbit, the map $\mf b'\mapsto\mf b'\cap\fl$ is an isomorphism onto the flag variety of $\fl$. Therefore, $\mc F^{T_\theta}$ is a disjoint union of $\lvert W\rvert/\lvert W_{\fl}\rvert$ copies of the flag variety of $\fl$.

Since $e$ is regular nilpotent in $\fl$, it lies in a unique Borel subalgebra of $\fl$. Therefore, each of these copies contains exactly one point $\mf b'$ such that $e\in\mf n_{\mf b'}$, and so $X^{T_\theta}$ consists of $\lvert W\rvert/\lvert W_{\fl}\rvert$ points. This completes the proof.
\end{proof}

In this paragraph and in Proposition~\ref{prop::BLPW-input}, we let $X\to X_0$ denote an arbitrary conical
symplectic resolution equipped with a Hamiltonian $\C^\times$-action commuting with the conical action and having finitely many fixed points. We follow the quantization conventions of \cite[Sections~2.1, 2.3, 2.5--2.6 and~3.1]{BLPW16} below. 
Let $\mc D_\lambda$ be a quantization of period
$\lambda\in H^2(X;\C)$, and let $A_\lambda$ be its algebra of global sections invariant under the conical action. Let $\mc D_\lambda\text{-}\mathrm{mod}$ be
the category of good $\mc D_\lambda$-modules equivariant under that action. We say that \emph{abelian localization holds} for $\mc D_\lambda$, or at $\lambda$, if the functor of invariant global sections is an equivalence of categories from $\mc D_\lambda\text{-}\mathrm{mod}$ to $A_\lambda\mod$, with quasi-inverse given by the localization functor; see \cite[Section~2.6]{BLPW16}. Denote by $\mc O_a(A_\lambda)$ the full subcategory of $A_\lambda\mod$ consisting of the modules on which the non-negatively graded part of $A_\lambda$, with respect to the grading induced by the Hamiltonian action, acts locally finitely.
Finally, we denote by $\mc O_g(\mc D_\lambda)$ the category from \cite[Definition~3.15]{BLPW16}, which is defined in terms of the support on the relative core and the existence of a lattice preserved by the quantized moment map.

\begin{prop}\label{prop::BLPW-input}
With the above notation, if abelian localization holds
for $\mc D_\lambda$, then $\mc O_a(A_\lambda)$ has
a projective generator and the inclusion
$\mc O_a(A_\lambda)\hookrightarrow A_\lambda\mod$
is extension full.
For every initial period $\lambda_0$ and every ample
integral class $\eta$, these conclusions hold at
$\lambda_0+n\eta$ for all sufficiently large integers $n$.
\end{prop}
\begin{proof}
For an abelian category $\mc C$, we denote by $D^b(\mc C)$ its bounded derived category, and we recall that $\Ext^d_{\mc C}(M,N)\cong\Hom_{D^b(\mc C)}(M,N[d])$, for $M,N\in\mc C$ and $d\ge0$. By \cite[Proposition~5.17]{BLPW16}, the category $\mc O_g(\mc D_\lambda)$ is a highest weight category with finitely many simple objects, and the natural functor $D^b(\mc O_g(\mc D_\lambda))\to D^b(\mc D_\lambda\text{-}\mathrm{mod})$ is fully faithful. Therefore, $\mc O_g(\mc D_\lambda)$ has a projective generator and is extension full in $\mc D_\lambda\text{-}\mathrm{mod}$. Since abelian localization holds for $\mc D_\lambda$, it follows by \cite[Corollary~3.19]{BLPW16} that the equivalence between $\mc D_\lambda\text{-}\mathrm{mod}$ and $A_\lambda\mod$ restricts to an equivalence between $\mc O_g(\mc D_\lambda)$ and $\mc O_a(A_\lambda)$. This proves the first assertion. The second assertion follows from the first one, since abelian localization holds at $\lambda_0+n\eta$, for all sufficiently large integers $n$, by \cite[Theorem~2.8]{BLPW16}.
\end{proof}

\begin{lem}\label{lem:regular-fibre} 
Let $\lambda_0 \in \h^*$, and let $\eta_0\in\h^*$ be a weight vanishing on $\mf z(\g)$ such that $\langle\eta_0,\alpha^\vee\rangle\in\Z_{>0}$, for all $\alpha\in\Phi_\oa^+$. Then there exists an integer $N = N(\lambda_0, \eta_0) \ge 1$ such that, for every integer $n \ge N$, the Harish--Chandra central character $\xi$ with parameter $\varpi = \lambda_0 + n\eta_0$, that is, the central character of the Verma $\g$-module of highest weight $\varpi-\rho_\oa$, is regular, the category $\mc B_{\xi,1}$ has a projective generator and its inclusion in $A_\xi\Mod$ is extension full.
\end{lem}

\begin{proof}
We may assume that $\g$ is semisimple, since the central character $\xi$ specializes the factor $U(\mf z(\g))$ of $U(\g)$ to $\C$. 

We first show that $\mc B_{\xi,1} = \mc O_a(A_\xi)$. By \cite[Propositions~3.3--3.4 and Lemma~3.5]{Los12} and \cite[Lemma~3.13]{BLPW16}, each of these categories consists of the finitely generated $A_\xi$-modules that decompose into finite-dimensional generalized $\theta$-weight spaces with weights in a finite union of sets of the form $c-\Z_{\ge0}$. Therefore, we have $\mc B_{\xi,1}=\mc O_a(A_\xi)$.

We now return to the resolved nilpotent Slodowy slice $X$, whose projection $\pi:X\to X_0$ is a conical symplectic resolution by \cite[Section~2]{Gin09}. Since $\theta$ centralizes the $\mf{sl}(2)$-triple $\{e,h,f\}$, the Hamiltonian action of $T_\theta$ commutes with the Kazhdan action, and it has finitely many fixed points by Lemma~\ref{lem:finite-fixed}. Recall that $A_\xi$ is the algebra of invariant global sections of the quantization of $X$ whose period $\lambda$ is the image of the unshifted Harish--Chandra parameter $\varpi$ in $H^2(X;\C)$, that is, $A_\xi=A_\lambda$ in the notation of Proposition~\ref{prop::BLPW-input}, and that the action of $T_\theta$ on $X$ lifts to this quantization and induces the $\theta$-grading on $A_\xi$; see \cite[Sections~2.3 and~9.2(iii)--(v)]{BLPW16} and \cite[Sections~5--6]{Gin09}. We may note that the line bundle on the flag variety associated with $\eta_0$ pulls back to a line bundle on $X$ which is relatively ample over the affine variety $X_0$, and hence ample. Therefore, it follows by \cite[Theorem~2.8]{BLPW16} that abelian localization holds at $\lambda_0+n\eta_0$, for all sufficiently large integers $n$. Since $\langle\eta_0,\alpha^\vee\rangle>0$, for every $\alpha\in\Phi_\oa^+$, there exists $N\ge1$ such that, for every $n\ge N$, abelian localization holds at $\lambda_0+n\eta_0$ and
\begin{equation}\label{eq:localization-chamber}
\langle\lambda_0+n\eta_0,\alpha^\vee\rangle
\notin\Z_{\le0}, \text{ for }\alpha\in\Phi_\oa^+.
\end{equation}
In particular, the central character $\xi$ is regular, for $n\ge N$.

Let $n\ge N$. By Proposition~\ref{prop::BLPW-input} and the equality $\mc B_{\xi,1}=\mc O_a(A_\xi)$, the category $\mc B_{\xi,1}$ has a projective generator and is extension full in $A_\xi\mod$. Since $A_\xi$ is left Noetherian, the category $A_\xi\mod$ is extension full in $A_\xi\Mod$ by \cite[Corollary~1(ii)]{CM15}. This completes the proof.
\end{proof}

\begin{lem}\label{lem:free-over-center}
The algebra $A=U(\g,e)$ is free as a module over its central subalgebra $Z=Z(\g)$.
\end{lem}

\begin{proof}
Let $G$ be the adjoint group of $[\g,\g]$, acting on $\g$ by the adjoint action. We equip $Z$ with the filtration induced by the Kazhdan filtration on $A$, so that the symbols of the elements of $Z$ are the restrictions of the invariant polynomials to $e+\g^f$. Then we have $\gr^K Z \cong S(\g)^G \cong \C[\mf g]^G$ and $\gr^K A \cong S(\g^e) \cong \C[e + \g^f]$. Let $\g/\!/G:=\operatorname{Spec}\C[\g]^G$ denote the adjoint quotient of $\g$. Since the adjoint quotient morphism $e + \g^f \to \mf g/\!/G \cong \mf h/W$ on the Slodowy slice is flat by \cite[Section~7.4, Corollary~1]{Slo80}, it follows that $\gr^K A$ is flat over $\gr^K Z$; see also \cite[Lemma 3.4]{ACET24}. Recall that a graded flat module over the connected graded polynomial ring $\gr^K Z$ whose grading is bounded below is graded free. Indeed, by the graded Nakayama lemma, the lifts of a homogeneous basis of such a module modulo the ideal of elements of positive degree define a surjection from a graded free module. Since the module is flat, the kernel of this surjection vanishes modulo the same ideal, and hence it is zero by the graded Nakayama lemma again. Therefore, $\gr^K A$ has a homogeneous basis over $\gr^K Z$. We may note that lifts in $A$ of the elements of such a basis span $A$ over $Z$ by induction on the filtration degree, and that they are linearly independent over $Z$ by comparing symbols. This completes the proof.
\end{proof}

\begin{cor}\label{cor:regular-thick-block}
Let $\xi$ be a regular central character as in
Lemma~\ref{lem:regular-fibre} with Harish--Chandra
parameter $\varpi=\lambda_0+n\eta_0$ for
$n\ge N(\lambda_0,\eta_0)$.
Then the category
\[
\mc B_\xi
=\{M\in\mc O^{\mathrm{fin}}(\theta,e)_\oa:
  \mmax_\xi^k M=0 \text{ for some }k\ge1\}
\]
is extension full in $A\Mod$.
\end{cor}

\begin{proof}
By Theorem~\ref{thm::Premet-PBW}, it follows that $A = U(\g, e)$ is left Noetherian, and $A$ is free over its central subalgebra $Z$ by Lemma~\ref{lem:free-over-center}. We next show that $\mc O^{\mathrm{fin}}(\theta,e)_\oa$ is closed under subquotients and extensions in $A\mod$. Indeed, its objects are precisely the finitely generated $A$-modules that decompose into finite-dimensional generalized $\theta$-weight spaces with weights in a finite union of sets of the form $c-\Z_{\ge0}$, and these conditions are preserved under taking subquotients and extensions. Therefore, $\mc B_\xi$ is a Serre subcategory of the category of finitely generated $A$-modules annihilated by some power of $\mmax_\xi$. Since $\mc B_{\xi,1}$ has a projective generator and is extension full in $A_\xi\Mod$ by Lemma~\ref{lem:regular-fibre}, the conclusion follows by Proposition~\ref{prop:central-thickening}.
\end{proof}

\subsubsection{Translation to arbitrary central characters} The goal of this subsection is to give a complete proof of Theorem~\ref{app::thm-main}. 

\begin{lem}
\label{lem::C-adjoint-descent}
Let $\mc B_i$ be a Serre subcategory of an abelian category $\mc A_i$, for $i=0,1$. Suppose that
\[
 F:\mc A_0\longrightarrow\mc A_1,
 \qquad G:\mc A_1\longrightarrow\mc A_0
\]
are exact functors, that $F$ is left adjoint to $G$, and that $G$ is faithful. Assume also that $F(\mc B_0)\subseteq\mc B_1$ and $G(\mc B_1)\subseteq\mc B_0$. If $\mc B_0$ is extension full in $\mc A_0$, then $\mc B_1$ is extension full in $\mc A_1$.
\end{lem}

\begin{proof}
By assumption, the functors $F$ and $G$ restrict to an adjoint pair of exact functors between $\mc B_0$ and $\mc B_1$. Since $\mc B_0$ is extension full in $\mc A_0$, it follows by \cite[Proposition~4]{CM15} that
\[
\begin{aligned}
\Ext^q_{\mc B_1}(FX,Y)
&\cong\Ext^q_{\mc B_0}(X,GY)\\
&\cong\Ext^q_{\mc A_0}(X,GY)
\cong\Ext^q_{\mc A_1}(FX,Y),
\end{aligned}
\]
for $X\in\mc B_0$, $Y\in\mc B_1$ and $q\ge0$. We may note that the composition of these isomorphisms is the map induced by the inclusion $\mc B_1\hookrightarrow\mc A_1$. Let $Y\in\mc B_1$, and let $\epsilon_Y:FGY\to Y$ be the counit of the adjunction. By the triangular identities, the morphism $G\epsilon_Y$ is a split epimorphism. Since $G$ is exact and faithful, it follows that $\epsilon_Y$ is an epimorphism. Therefore, every object of $\mc B_1$ is a quotient of an object of $F(\mc B_0)$, and the conclusion follows by Lemma~\ref{lem::Extfull}.
\end{proof}

\begin{lem}
\label{lem::C-translation-thick-O}
Set $A=U(\mf g,e)$, and let
$\mc O^{\rm fin}=\mc O^{\rm fin}(\theta,e)_\oa$
denote the finite-length BGK category with locally finite $\mf t$-action, where
$\mf t=\mf z(\fl)$ is as in
Section~\ref{subsec::setup-Phi}. 
Let $V$ be a finite-dimensional $\g$-module.
Then the translation functor
\[
 M\longmapsto M\circledast V
 :=\operatorname{Wh}_{\chi}
       \bigl((Q_{\fv_0}\otimes_A M)\otimes_{\C}V\bigr)
\]
is exact and preserves $\mc O^{\rm fin}$.
Furthermore, the functor $-\circledast V^*$ is both left and right adjoint to $-\circledast V$. The same statements hold for the functors obtained from these translation functors by restricting to a generalized central-character block and projecting onto another generalized central-character block.
\end{lem}

\begin{proof}
Let $M$ be an $A$-module, and set $N:=Q_{\fv_0}\otimes_A M$. We first show that $N\otimes_\C V$ is again a generalized Whittaker module, so that the functor $-\circledast V$ is well-defined. Indeed, for $x\in\mf m$, the two summands in
\[
 (x-\chi(x))_{N\otimes V}
 =(x-\chi(x))_N\otimes1+1\otimes x_V
\]
commute and are locally nilpotent. Therefore, the functor $-\circledast V$ corresponds to the functor $-\otimes_\C V$ on $\g\operatorname{-Wmod}^\chi$ under Skryabin's equivalence, and hence it is exact. We may note that this functor is the translation of \cite[Definition~4.2]{Goodwin11} for the Lagrangian subspace $\fv_0$, which is identified with the translation of \cite[Definition~4.3]{Goodwin11} by \cite[Lemma~4.5 and Proposition~11.1]{Goodwin11}. The assertion on adjoints follows by the usual adjunctions between the functors $-\otimes_\C V$ and $-\otimes_\C V^*$ on $\g\operatorname{-Wmod}^\chi$; see also \cite[Lemma~6.3]{Goodwin11}.

Let $\mc O^{\rm ss}$ denote the full subcategory of $\mc O^{\rm fin}$ consisting of modules on which $\mf t$ acts semisimply. We now extend the translation result of \cite[Proposition~7.11]{Goodwin11} from $\mc O^{\rm ss}$ to $\mc O^{\rm fin}$. We claim that every simple object $S$ of $\mc O^{\rm fin}$ belongs to $\mc O^{\rm ss}$. For $t\in\mf t$, let $t_s$ be the operator on $S$ which acts by $\gamma(t)$ on each generalized $\mf t$-weight space $S_\gamma$, for $\gamma\in\mf t^*$. If $a\in A$ is homogeneous of $\mf t$-weight $\alpha$, then we have $aS_\gamma\subseteq S_{\gamma+\alpha}$, and hence
\[
 [t_s,a]=\alpha(t)a=[t,a].
\]
Therefore, $t-t_s$ is an $A$-module endomorphism of $S$. Since it is locally nilpotent, it has a non-zero kernel, and it follows by the simplicity of $S$ that $t=t_s$. This proves the claim.

Now, let $M\in\mc O^{\rm fin}$. By the claim above, $M$ has a finite composition series whose composition factors lie in $\mc O^{\rm ss}$. Suppose first that $\mf h$ acts semisimply on $V$, which is the case when $V$ is irreducible. By \cite[Proposition~7.11]{Goodwin11}, the functor $-\circledast V$ sends each of these composition factors to an object of $\mc O^{\rm ss}$. Since $-\circledast V$ is exact, it follows that $M\circledast V$ has a finite filtration with subquotients in $\mc O^{\rm ss}$, and therefore it belongs to $\mc O^{\rm fin}$. In general, the functor $M\circledast-$ is exact on finite-dimensional $\g$-modules, since the functors $(Q_{\fv_0}\otimes_A M)\otimes_\C-$ and $\operatorname{Wh}_\chi$ are exact. Therefore, a composition series of $V$ gives a finite filtration of $M\circledast V$ whose subquotients belong to $\mc O^{\rm fin}$ by the case already treated, and we may conclude that $M\circledast V\in\mc O^{\rm fin}$.

Finally, we may note that the projections onto generalized central-character blocks are exact functors given by taking direct summands. Therefore, they preserve $\mc O^{\rm fin}$, and the adjunctions above restrict to the corresponding blocks.
\end{proof}

For $\nu\in\h^\ast$, we define $M_\g(\nu)$
as the Verma module over $\g$ with highest weight $\nu$.
Let $\mmax_\nu:=\operatorname{Ann}_{Z(\g)}M_\g(\nu)$.
The central character of $M_\g(\nu)$ corresponds to
the orbit $W(\nu+\rho_\oa)$ under the Harish--Chandra
parametrization, where $W$ acts by its ordinary action.
We take $\nu+\rho_\oa$ as its unshifted
Harish--Chandra parameter.
We write
$w\cdot_\oa\nu:=w(\nu+\rho_\oa)-\rho_\oa$
for the dot action of $\g$, and let $W_\nu^\circ
 :=\{w\in W\mid w(\nu+\rho_\oa)=\nu+\rho_\oa\}$
denote the stabilizer of $\nu+\rho_\oa$ under the
ordinary action of $W$.
We call $\nu\in\mf h^*$ \emph{$\g$-dominant} if
$\langle\nu+\rho_\oa,\alpha^\vee\rangle\notin\Z_{<0}$
for every $\alpha\in\Phi^+_\oa$, and \emph{regular} if
$W_\nu^\circ=\{1\}$. Every maximal ideal of $Z(\g)$ is of the
form $\mmax_\nu$ for some $\g$-dominant $\nu$; see \cite[Theorem~1.10(c) and Section~3.5]{Hu08}. We say that a $U(\g)$-module has \emph{generalized central character} $\widehat\nu$ if each of its elements is annihilated by some power of $\mmax_\nu$.

\begin{prop}
\label{prop::C-translation-descent}
Let $A=U(\mf g,e)$ and identify its center with $Z(\mf g)$.
For $\nu\in\mf h^*$, write $\mc A_{\widehat\nu}$ for the
category of finitely generated $A$-modules annihilated by
a power of $\mmax_\nu$, and put
\[
 \mc B_{\widehat\nu}
   =\mc O^{\rm fin}(\theta,e)_\oa\cap\mc A_{\widehat\nu}.
\]
Thus $\mc A_{\widehat\nu}$ is the category $\mc C_{\mmax_\nu}$ of
Proposition~\ref{prop:central-thickening}, and $\mc B_{\widehat\nu}$ is the
category $\mc B_\xi$ of Corollary~\ref{cor:regular-thick-block} for the
central character $\xi$ with $\ker\xi=\mmax_\nu$.
Suppose that for every $\g$-dominant $\mu\in\mf h^*$ there
exists an integer $k_0\ge1$ such that
$\mc B_{\widehat\lambda}$ is extension full in
$\mc A_{\widehat\lambda}$ for all $\lambda=\mu+2k\rho_\oa$
with $k\ge k_0$. Then $\mc B_{\widehat\mu}$ is extension full in
$\mc A_{\widehat\mu}$ for every $\mu\in\h^*$.
\end{prop}

\begin{proof}
Since every maximal ideal of $Z(\g)$ is of the form $\mmax_\mu$, for some $\g$-dominant weight $\mu$, we may assume that $\mu$ is $\g$-dominant. Let $k_0$ be as in the hypothesis for $\mu$, and fix an integer $k\ge k_0$. We set $\eta:=2k\rho_\oa$ and $\lambda:=\mu+\eta$, so that $\mc B_{\widehat\lambda}$ is extension full in $\mc A_{\widehat\lambda}$ by assumption. Since $\mu$ is $\g$-dominant, the weight $\lambda$ is regular and $\g$-dominant, and so we have $W_\lambda^\circ=\{1\}\subseteq W_\mu^\circ$. Furthermore, since $\lambda-\mu$ is integral, the weights $\lambda$ and $\mu$ have the same integral root system, with respect to which $\mu$ lies in the closure of the dominant chamber containing $\lambda$.

Let $V$ be the finite-dimensional irreducible $[\g,\g]$-module
with highest weight $\eta$, regarded as a $\g$-module with
trivial central action.
Let $\operatorname{pr}_{\widehat\nu}$ denote projection
onto the generalized central-character block of
$U(\g)$-modules determined by $\mmax_\nu$.
We define {\em translation functors} on generalized
central-character blocks of arbitrary $U(\g)$-modules by
\[
 T_{\rm out}(X)
   =\operatorname{pr}_{\widehat\lambda}(X\otimes V),
 \qquad
 T_{\rm on}(Y)
   =\operatorname{pr}_{\widehat\mu}(Y\otimes V^*),
\]
where $X$ and $Y$ are arbitrary $U(\g)$-modules with
generalized central characters $\widehat\mu$ and
$\widehat\lambda$, respectively.
Here $T_{\rm out}$ is translation out of the wall
from $\widehat\mu$ to $\widehat\lambda$, and
$T_{\rm on}$ is translation onto the wall in the
reverse direction.
Since $\mf z(\g)$ acts trivially on $V$ and $V^*$, the modules $X\otimes V$ and $Y\otimes V^*$ are locally finite over $Z(\g)$ by \cite[Corollary~2.6(ii)]{BG80}, applied to $[\g,\g]$. Therefore, these functors are well-defined, and they are exact and biadjoint.
Their restrictions to category $\mc O$ are the usual
translation functors of \cite[Sections~7.1--7.2]{Hu08}.

We claim that $T_{\rm out}$ is faithful on the category of all $U(\g)$-modules with generalized central character $\widehat\mu$. Since $\mu$ is $\g$-dominant and $W_\lambda^\circ=\{1\}\subseteq W_\mu^\circ$, it follows by the standard results on translation of Verma modules out of and onto the wall (see \cite[Section~7.4, Theorems~7.6 and~7.12]{Hu08}) that $T_{\rm out}(M_\g(\mu))$ has a Verma filtration of length $|W_\mu^\circ|$ with subquotients $M_\g(x\cdot_\oa\lambda)$, for $x\in W_\mu^\circ$, and that $T_{\rm on}(M_\g(x\cdot_\oa\lambda))\cong M_\g(\mu)$, for each $x\in W_\mu^\circ$. Therefore, $T_{\rm on}(T_{\rm out}(M_\g(\mu)))$ has a filtration with $|W_\mu^\circ|$ subquotients isomorphic to $M_\g(\mu)$. Since $\mu$ is $\g$-dominant, the Verma module $M_\g(\mu)$ is projective in category $\mc O$; see \cite[Proposition~3.8(a)]{Hu08}. Therefore, this filtration splits, and we obtain
\[
 T_{\rm on}\bigl(T_{\rm out}(M_\g(\mu))\bigr)
 \cong M_\g(\mu)^{\oplus |W_\mu^\circ|}.
\]
We may note that $\mf z(\g)$ acts by scalars on every module annihilated by $\mmax_\mu$, so that the results of \cite{BG80} apply to these modules, regarded as modules over the semisimple Lie algebra $[\g,\g]$. Since the restrictions of $T_{\rm on}\circ T_{\rm out}$ and of $\id^{\oplus |W_\mu^\circ|}$ to these modules are direct summands of functors of the form $-\otimes E$, for finite-dimensional modules $E$, it follows by \cite[Theorem~3.5]{BG80} that this isomorphism extends to an isomorphism of functors $T_{\rm on}\circ T_{\rm out}\cong \id^{\oplus |W_\mu^\circ|}$ on the category of all $U(\g)$-modules annihilated by $\mmax_\mu$; see also \cite[Remark~4.2(b)]{BG80}. In particular, we have $T_{\rm out}(X_1)\neq0$, for any non-zero $U(\g)$-module $X_1$ such that $\mmax_\mu X_1=0$. Now, let $X$ be an arbitrary non-zero $U(\g)$-module with generalized central character $\widehat\mu$. Then the submodule $X_1:=\{x\in X\mid\mmax_\mu x=0\}$ is non-zero, and since $T_{\rm out}$ is exact, we have $0\neq T_{\rm out}(X_1)\subseteq T_{\rm out}(X)$. Therefore, the exact functor $T_{\rm out}$ sends non-zero modules to non-zero modules, and hence it is faithful. Indeed, if a homomorphism $f:X\to Y$ satisfies $T_{\rm out}(f)=0$, then we have $T_{\rm out}(\operatorname{im}f)\cong\operatorname{im}T_{\rm out}(f)=0$, which implies that $f=0$.

As in the proof of Lemma~\ref{lem::C-translation-thick-O}, the functors $T_{\rm on}$ and $T_{\rm out}$ preserve the category $\g\operatorname{-Wmod}^\chi$. Therefore, under Skryabin's equivalence, they correspond to functors
\[
 F:\mc A_{\widehat\lambda}\longrightarrow
        \mc A_{\widehat\mu},
 \qquad
 G:\mc A_{\widehat\mu}\longrightarrow
        \mc A_{\widehat\lambda},
\]
where $F$ corresponds to $T_{\rm on}$ and $G$ corresponds to $T_{\rm out}$. In other words, $F$ and $G$ are obtained from the translation functors $-\circledast V^*$ and $-\circledast V$ in Lemma~\ref{lem::C-translation-thick-O}, respectively, by restricting to the source central blocks and projecting onto the target central blocks. We may note that $F$ and $G$ preserve finitely generated modules. Indeed, for every finitely generated $A$-module $M$, the $U(\g)$-module $Q_{\fv_0}\otimes_A M$ is finitely generated, tensoring with a finite-dimensional $\g$-module preserves finitely generated $U(\g)$-modules, and Skryabin's equivalence sends finitely generated objects to finitely generated objects. By the discussion above, the functors $F$ and $G$ are exact and biadjoint, and $G$ is faithful.

By Lemma~\ref{lem::C-translation-thick-O}, we have $F(\mc B_{\widehat\lambda}) \subseteq \mc B_{\widehat\mu}$ and $G(\mc B_{\widehat\mu}) \subseteq \mc B_{\widehat\lambda}$. Therefore, the conclusion follows by applying Lemma~\ref{lem::C-adjoint-descent} to the categories $\mc A_0:=\mc A_{\widehat\lambda}$ and $\mc A_1:=\mc A_{\widehat\mu}$, together with their subcategories $\mc B_0:=\mc B_{\widehat\lambda}$ and $\mc B_1:=\mc B_{\widehat\mu}$.
\end{proof}

We are now in a position to complete the proof of Theorem~\ref{app::thm-main}. 
\begin{proof}[Proof of Theorem~\ref{app::thm-main}]
We first prove that $\iota$ is extension full. Since every object of $\mc O^{\rm fin}(\theta,e)$ is the direct sum of its even and odd parts, it suffices to show that $\mc B:=\mc O^{\rm fin}(\theta,e)_{\oa}$ is extension full in $A\Mod$, where $A:=U(\g,e)$. We use the notation of Proposition~\ref{prop::C-translation-descent}.

Let $\mu\in\mf h^*$ be $\g$-dominant, and let $\lambda:=\mu+2k\rho_\oa$, for $k\ge1$. We may note that the unshifted Harish--Chandra parameter $\lambda+\rho_\oa=(\mu+\rho_\oa)+k(2\rho_\oa)$ is of the form $\lambda_0+n\eta_0$ in Lemma~\ref{lem:regular-fibre}. Therefore, it follows by Corollary~\ref{cor:regular-thick-block} that $\mc B_{\widehat\lambda}$ is extension full in $A\Mod$, for all $k\ge k_0:=N(\mu+\rho_\oa,2\rho_\oa)$. Since $\mc A_{\widehat\lambda}$ is extension full in $A\Mod$ by Lemma~\ref{lem:central-torsion}, we may conclude that $\mc B_{\widehat\lambda}$ is extension full in $\mc A_{\widehat\lambda}$, for all $k\ge k_0$. Consequently, it follows by Proposition~\ref{prop::C-translation-descent} that $\mc B_{\widehat\mu}$ is extension full in $\mc A_{\widehat\mu}$, for every $\mu\in\mf h^*$. Applying Lemma~\ref{lem:central-torsion} again, we conclude that $\mc B_{\widehat\mu}$ is extension full in $A\Mod$, for every $\mu\in\mf h^*$.

Next, we may note that every object of $\mc B$ is finitely generated and locally finite over $Z(\g)$, and hence it decomposes into a finite direct sum of objects of the categories $\mc B_{\widehat\mu}$. We claim that there are no non-trivial extensions, either in $\mc B$ or in $A\Mod$, between modules $M$ and $N$ such that $\mmax_{\xi}^aM=0$ and $\mmax_\psi^bN=0$, for some $a,b\ge1$ and central characters $\xi\ne\psi$. Indeed, since $\mmax_\xi^a+\mmax_\psi^b=Z(\g)$, there exists $z\in Z(\g)$ which acts as zero on $M$ and as the identity on $N$. Since the two actions of $z$ on $\Ext^q(M,N)$ induced by its actions on $M$ and on $N$ coincide, it follows that $\Ext^q(M,N)=0$, for all $q\ge0$. Therefore, $\mc B$ is the direct sum of the subcategories $\mc B_{\widehat\mu}$, and it is extension full in $A\Mod$. This proves that $\iota$ is extension full.

Finally, since $\mc L^{-1}$ and $\operatorname{Sk}$ are equivalences of abelian categories, it follows that $\Upsilon=\operatorname{Sk}\circ\iota\circ\mc L^{-1}$ is extension full. The last assertion of the theorem follows immediately. This completes the proof.
\end{proof}

\subsection{Global and finitistic dimensions of Whittaker categories} \label{subsec::proof-thmC}

In this subsection, we let $\tg = \g \oplus \tg_\ob$ be a reductive Lie algebra, a basic classical Lie superalgebra from \eqref{Kac::list1}, or a periplectic Lie superalgebra $\mf{pe}(n)$, with even part $\g = \tg_\oa$ and triangular decomposition $\tg = \tn \oplus \mf h \oplus \tn^-$. Let $\zeta : \mf n \to \C$ be an arbitrary Lie algebra character of $\mf n = \tn_\oa$. As in Sections~\ref{subsec::MMS} and \ref{subsec::setup-Phi}, let $\mf l_\zeta \subseteq \g$ be the Levi subalgebra determined by $\Sigma_\zeta = \{\alpha \in \Sigma_\oa \mid \zeta(\g^\alpha) \neq 0\}$, and let $e \in \mf l_\zeta \cap \mf n^-$ be the corresponding regular nilpotent element in $\mf l_\zeta$. 

 In the first part of this subsection, we do not assume that $\mf l_\zeta$ is a Levi subalgebra of $\tg$. This assumption is imposed only from Section~\ref{subsec::BGK} on. The goal of this subsection is to combine
Theorems~\ref{thm::gldim-Uge0} and \ref{app::thm-main}
to prove Corollary~\ref{main::corC}.

\subsubsection{Homological dimensions of $\mc N(\zeta)$ and $\tN(\zeta)$}

The following theorem establishes the first part of Corollary~\ref{main::corC}.

\begin{thm}\label{thm::mainC-body}
We have
\[
 \operatorname{fin{.}dim}\,\tN(\zeta)
 =
 \operatorname{gl{.}dim}\,\mc N(\zeta)
 =
 \dim\g^e.
\]
\end{thm}

\begin{proof}
Set $A:=U(\g,e)$ and $d:=\dim\g^e$.
Recall from Theorem~\ref{app::thm-main} that $\mc O^{\rm fin}(\theta,e)$ is extension full in $A\sMod$. Combining this fact with Losev's equivalence \eqref{app::eq-Losev} and Theorem~\ref{thm::gldim-Uge0}, we obtain
\begin{equation}\label{eq::N0-upper}
 \operatorname{gl{.}dim}\,\mc N(\zeta)  =  \operatorname{gl{.}dim}\,\mc O^{\rm fin}(\theta,e)  \le  \operatorname{gl{.}dim}\,U(\g,e)
 =\dim\g^e.
\end{equation}

 To establish the opposite inequality $\operatorname{gl{.}dim}\, \mc N(\zeta) \ge d$, observe first that every finite-dimensional left $A$-module $V$ belongs to $\mc O^{\rm fin}(\theta, e)$. Indeed, since $\dim_\C V < \infty$, the module $V$ has finite length over $A$, and both $Z(\g)$ and $\mf t = \mf z(\mf l_\zeta)$ act locally finitely on $V$. Moreover, $V$ has only finitely many generalized $\theta$-weights. Therefore, we have $U(\g, e)_{\ge r} V = 0$ for $r \gg 0$. By Theorem~\ref{thm::fd-Wmod} and Proposition~\ref{appB::prop-step-ext}(iii), there exist non-zero finite-dimensional left $A$-modules $M, N \in \mc O^{\rm fin}(\theta, e)$ such that $\Ext^d_{A\Mod}(M, N) \neq 0$. Since $\mc O^{\rm fin}(\theta, e)$ is extension full in $A\sMod$, we have
\[
\Ext^d_{\mc O^{\rm fin}(\theta, e)}(M, N) \cong \Ext^d_{A\Mod}(M, N) \neq 0,
\]
which implies $\operatorname{pd}_{\mc O^{\rm fin}(\theta, e)} M = \operatorname{pd}_{A\Mod} M = d$. Combining this equality with \eqref{eq::N0-upper}, we obtain
\begin{equation}\label{eq::N0-exact}
\operatorname{gl{.}dim}\, \mc N(\zeta) = \operatorname{gl{.}dim}\, \mc O^{\rm fin}(\theta, e) = \dim \g^e.
\end{equation}

Finally, we apply Lemma~\ref{lem::Frobenius-findim} with $\mc C:=\mc N(\zeta)_\oa$, $\mc C^{\rm gr}=\mc N(\zeta)$ and $\widetilde{\mc C}:=\tN(\zeta)$. Its hypotheses hold for every $\tg$ under consideration. First, $\Res^{\tg}_{\g}$ maps $\tN(\zeta)$ to $\mc N(\zeta)$, because $U(\tg)$ is a finitely generated $U(\g)$-module. Second, $\mc N(\zeta)$ is closed under tensoring with a finite-dimensional $\Z_2$-graded $\g$-module $E$. Indeed, for $M\in\mc N(\zeta)$, the module $M\otimes E$ is finitely generated, it is locally finite over $Z(\g)$ by a theorem of Kostant (see, e.g., \cite{BG80}), and, for $x\in\mf n$, the element $x-\zeta(x)$ acts on it as the sum of the commuting locally nilpotent operators $(x-\zeta(x))\otimes1$ and $1\otimes x$. Consequently, $\Res^{\tg}_{\g}\Ind^{\tg}_{\g}N\cong\Lambda(\tg_\ob)\otimes N$ lies in $\mc N(\zeta)$ for every $N\in\mc N(\zeta)$, so $\Ind^{\tg}_{\g}$ maps $\mc N(\zeta)$ to $\tN(\zeta)$, and so does $\Coind^{\tg}_{\g}\cong\Ind^{\tg}_{\g}(\delta^{*}\otimes\_)$. Since $\operatorname{gl{.}dim}\,\mc N(\zeta)=\dim\g^e<\infty$ by \eqref{eq::N0-exact}, we conclude that $\operatorname{fin{.}dim}\, \tN(\zeta) = \operatorname{gl{.}dim}\, \mc N(\zeta) = \dim \g^e$. This completes the proof.
\end{proof}

\subsubsection{Connection with the BGK category $\tO(\theta, e)$ and projective dimensions of structural modules} \label{subsec::BGK} Recall that $e \in \mf l_\zeta \cap \mf n^-$ is the regular nilpotent element in $\mf l_\zeta \subseteq \g$ associated with $\zeta : \mf n \to \C$. From now on, we assume that $\tg$ is a reductive Lie algebra or a basic classical Lie superalgebra, and that $\mf l_\zeta$ is a Levi subalgebra of $\tg$ in a parabolic decomposition $\tg=\tu^-\oplus\mf l_\zeta\oplus\tu$ as in \eqref{eq::parabolic-decomp}. Choose the integral grading element $\theta \in \mf t = \mf z(\mf l_\zeta) \subset \mf h^e$ so that $\alpha(\theta) \in \Z$ for all $\alpha \in \Phi$, with $\mf l_\zeta = \tg_{\theta, 0}$ and $\tu^{\pm} = \bigoplus_{\pm k \in \Z_{>0}} \tg_{\theta, k}$.   
Thus $\mf l_\zeta=\tg_{\theta,0}$ is purely even and
$e$ is principal nilpotent in $\mf l_\zeta$.
Whenever the super analogue of Losev's equivalence from \cite{CW25} is
used below, namely in Lemma~\ref{lem::super-Losev-finite-length},
in \eqref{eq::super-Losev}, in Corollary~\ref{cor::BGK-dim}(i) and in the
last assertion of Theorem~\ref{thm::pd-standard}, we assume in addition
that $\tg$ is a reductive Lie algebra, $\mf{gl}(m|n)$ or
$\mf{osp}(m|2n)$, which is the setting of \cite{CW25}.

Note that $\dim\tg(-1)_\ob$ is even in the present setting, which is
the parity assumption imposed in \cite[(5.3)]{CW25}. Indeed, the
Dynkin grading is even on $\mf l_\zeta=\tg_{\theta,0}$, so
$\tg(-1)=\bigoplus_{k\neq0}\tg(-1)\cap\tg_{\theta,k}$, and since
$e\in\tg_{\theta,0}$ the form $\omega_\chi$ pairs
$\tg(-1)\cap\tg_{\theta,k}$ non-degenerately with
$\tg(-1)\cap\tg_{\theta,-k}$. In particular, $r=\dim\tg(-1)$ is even and $U(\tg,e)\cong\mc W$. When $\tg$ is a basic classical Lie superalgebra, we take the bilinear form on $\g$ fixed in Section~\ref{subsec::setup-Phi} to be the restriction of the invariant form $(\_|\_)$ on $\tg$, so that the linear functional $(e|\_)$ on $\tg$ restricts to the functional $\chi$ of \eqref{app::eq-chi} on $\g$. Furthermore, we define $U(\tg,e)$ using the $\ad\,\mf t$-stable Lagrangian subspace of $\tg(-1)$ which is the sum of $\fv_0$ and of the subspaces $\tg(-1)_\ob\cap\tg_{\theta,k}$, for $k>0$.

Let $\tO(\theta,e)$ denote the super analogue of
the category $\mc O(\theta,e)$ defined in
Section~\ref{subsec::setup-Phi}.
Let $\tO^{\rm fin}(\theta,e)$ be its full subcategory
of finite-length objects. 
In the super case, Cheng and Wang \cite{CW25}
established an analogue of Losev's equivalence, which we shall denote by $\mc K$, from
the generalized Whittaker category to the corresponding
category of $U(\tg,e)$-modules.
By \cite[Theorem~4.1]{Los12} in the reductive case and
\cite[(6.6) and Theorem~6.11]{CW25} in the super case, the functor
$\mc K$ sends $\tN(\zeta)$ into $\tO(\theta,e)$.
Let $\tO'(\theta,e)$ denote the full subcategory of
$\tO(\theta,e)$ consisting of objects isomorphic to
$\mc K(M)$ for $M\in\tN(\zeta)$.
Therefore, $\mc K$ restricts to an equivalence
$\tN(\zeta)\simeq\tO'(\theta,e)$.

\begin{lem}\label{lem::super-Losev-finite-length}
With this notation, we have
\[
 \tO'(\theta,e)=\tO^{\rm fin}(\theta,e).
\]
\end{lem}
\begin{proof}
The equivalence $\mc K$ is exact.
The category $\tN(\zeta)$ is a Serre subcategory of
the corresponding generalized Whittaker category.
Indeed, finite generation, local finiteness for $Z(\g)$,
and the defining generalized Whittaker condition are
preserved under subquotients and extensions.
Thus its image $\tO'(\theta,e)$ is extension closed
in $\tO(\theta,e)$.
Since every object of $\tN(\zeta)$ has finite length
and $\mc K$ is exact, we have
$\tO'(\theta,e)\subseteq\tO^{\rm fin}(\theta,e)$.

By \cite[Corollary~6.14 and Remark~6.15]{CW25}
in the super case, and by the correspondence of Verma modules
in \cite[Theorem~4.1]{Los12} in the reductive case,
every simple object of $\tO(\theta,e)$ belongs to
$\tO'(\theta,e)$.
Since $\tO'(\theta,e)$ is extension closed, it follows by induction on the composition length that
$\tO^{\rm fin}(\theta,e)\subseteq\tO'(\theta,e)$.
The same argument applies to the parity shifts.
\end{proof}

We remark that an analogue of Lemma~\ref{lem::super-Losev-finite-length} for queer Lie superalgebras has been proved in \cite[Lemma~24 and Theorem~25]{CC25}.

By Lemma~\ref{lem::super-Losev-finite-length},
$\mc K$ restricts to an equivalence
$\tN(\zeta)\xrightarrow{\sim}\tO^{\rm fin}(\theta,e)$.
Choose a quasi-inverse $\widetilde{\mc L}$ of this restriction, so that
\begin{equation}\label{eq::super-Losev}
 \widetilde{\mc L}:\tO^{\rm fin}(\theta,e)
 \xrightarrow{\sim}\tN(\zeta).
\end{equation}
Combining \eqref{eq::super-Losev} with Theorem~\ref{main::thmA}, Corollary~\ref{cor::thmA-blocks} and Theorem~\ref{thm::mainC-body}, we obtain the corresponding block descriptions  
and homological dimensions for
$\tO^{\rm fin}(\theta,e)$.

\begin{cor}\label{cor::BGK-dim} We have the following properties:
\begin{enumerate}[(i)]
\item
The finitistic dimension of $\tO^{\rm fin}(\theta,e)$
and the global dimension of
$\mc O^{\rm fin}(\theta,e)$ are given by
\[
 \operatorname{fin{.}dim}\,\tO^{\rm fin}(\theta,e)
 =
 \operatorname{gl{.}dim}\,\mc O^{\rm fin}(\theta,e)
 =
 \dim\g^e.
\]

\item
Every non-zero finite-dimensional module
$M\in\mc O^{\rm fin}(\theta,e)$ satisfies
\[
 \operatorname{pd}_{\mc O^{\rm fin}(\theta,e)}M
 =
 \operatorname{id}_{\mc O^{\rm fin}(\theta,e)}M
 =
 \operatorname{pd}_{U(\g,e)\sMod}M
 =
 \dim\g^e.
\]
In particular, this applies to every finite-dimensional
simple $U(\g,e)$-module.

Moreover, let $\mc L(M)\in\mc N(\zeta)$ be the image
of $M$ under the purely even equivalence
\eqref{app::eq-Losev}.
Then $\Ind_{\g}^{\tg}\mc L(M)$ belongs to $\tN(\zeta)$
and satisfies
\[
 \operatorname{pd}_{\tN(\zeta)}
 \bigl(\Ind_{\g}^{\tg}\mc L(M)\bigr)
 =
 \dim\g^e.
\]
\end{enumerate}
\end{cor}

\begin{proof}
Part (i) follows immediately from
\eqref{eq::super-Losev} and
Theorem~\ref{thm::mainC-body}. To show Part (ii), we set $A:=U(\g,e)$ and $d:=\dim\g^e$.
By Proposition~\ref{appB::prop-step-ext}(iii) and the proof of
Theorem~\ref{thm::mainC-body}, for any non-zero
finite-dimensional left $A$-module
$M\in\mc O^{\rm fin}(\theta,e)$, the finite-dimensional
left $A$-module $
 N:=\Hom_\C\bigl(\Ext^d_A(M,A),\C\bigr)
 \in\mc O^{\rm fin}(\theta,e)$, equipped with the $\Z_2$-grading induced by that of $M$, satisfies
$\Ext^d_{\mc O^{\rm fin}(\theta,e)}(M,N)\neq0$.
Since $\operatorname{gl{.}dim}\,\mc O^{\rm fin}(\theta,e)=d$ by \eqref{eq::N0-exact}, it follows that
\[
 \operatorname{pd}_{\mc O^{\rm fin}(\theta,e)}M
 =
 \operatorname{id}_{\mc O^{\rm fin}(\theta,e)}N
 =
 d.
\]

We next show that $M$ also has injective dimension $d$ in $\mc O^{\rm fin}(\theta,e)$. Let $P_\bullet\to M$ be a resolution of length $d$ by finitely generated free left $A$-modules as in the proof of Proposition~\ref{appB::prop-step-ext}. It follows by Proposition~\ref{appB::prop-step-ext}(i) that $\Hom_A(P_\bullet,A)$, with the degrees reversed, is a finitely generated free resolution of the finite-dimensional right $A$-module $\Ext^d_A(M,A)$. Since $\Hom_{\rMod A}\bigl(\Hom_A(P_\bullet,A),A\bigr)\cong P_\bullet$, we obtain $\Ext^d_{\rMod A}\bigl(\Ext^d_A(M,A),A\bigr)\cong M$; cf.\ \cite[Chapter 2, Theorem 4.15]{Bjo79}. The same argument applies to finite-dimensional right $A$-modules, since the opposite algebra $A^{\op}$, equipped with the same filtration, also satisfies the hypotheses of Proposition~\ref{appB::prop-step-ext}. Therefore, we have $M\cong\Hom_\C\bigl(\Ext^d_A(M',A),\C\bigr)$ for the non-zero finite-dimensional left $A$-module $M':=\Ext^d_{\rMod A}\bigl(\Hom_\C(M,\C),A\bigr)$, and the preceding paragraph applied to $M'$ gives $\operatorname{id}_{\mc O^{\rm fin}(\theta,e)}M=d$.
Finally, since $\operatorname{pd}_{\mc N(\zeta)}\mc L(M)=d$, the assertion for $\Ind_{\g}^{\tg}\mc L(M)$ follows by the last part of the proof of Lemma~\ref{lem::Frobenius-findim}, applied to $Y:=\mc L(M)$ in the setting of the proof of Theorem~\ref{thm::mainC-body}. 
\end{proof} 

Finally, we determine the higher extensions and projective dimensions of the standard Whittaker modules $M(\la, \zeta) \in \tN(\zeta)$ and, whenever \eqref{eq::super-Losev} is available, of the corresponding Verma modules $\Delta(\la, e) := \widetilde{\mc L}^{-1}(M(\la, \zeta)) \in \tO^{\rm fin}(\theta, e)$; see \cite{BGK08, CW25, Los12}.

\begin{thm}\label{thm::pd-standard}
Let $\tg$ be a reductive Lie algebra or a basic classical
Lie superalgebra. Let $\la,\mu\in\mf h^*$ satisfy
$\la(\theta)-\mu(\theta)\notin\Z_{<0}$, and let
$N\in\{M(\mu,\zeta),L(\mu,\zeta)\}$.
Then, for every integer $d\ge0$,
\[
 \Ext^d_{\tN(\zeta)}(M(\la,\zeta),N)
 \cong
 \begin{cases}
  \C^{\binom{\dim\mf h}{d}},&\mu\in W_\zeta\cdot\la,\\
  0,&\mu\notin W_\zeta\cdot\la.
 \end{cases}
\]
If $\la(\theta)-\mu(\theta)\notin\Z_{<0}$ for every
$\mu\in[\la]$, then
\[
 \operatorname{pd}_{\tN(\zeta)}M(\la,\zeta)=\dim\mf h.
\]
When $\tg$ is a reductive Lie algebra,
$\mf{gl}(m|n)$, or $\mf{osp}(m|2n)$, write
$\Delta(\la,e):=\widetilde{\mc L}^{-1}(M(\la,\zeta))$.
Under the same condition on $\la$, we also have
\[
 \operatorname{pd}_{\tO^{\rm fin}(\theta,e)}\Delta(\la,e)
 =\dim\mf h.
\]
\end{thm}

\begin{proof}
For $\nu\in\{\la,\mu\}$, set
$Y_\nu:=\Pi^{i_\nu}Y(\zeta,\chi^{\mf l}_\nu)$.
Then $M(\la,\zeta)=\Ind_{\tp}^{\tg}Y_\la$ and
$\tu Y_\la=0$. By 
Lemma~\ref{lem::extfull}, Shapiro's lemma and the
Hochschild--Serre spectral sequence for $\tu\subset\tp$ from 
\cite[Section~16.6]{Mu12} give
\begin{equation}\label{eq::HS-standard}
 E_2^{p,q}
 =\Ext^p_{\mf l_\zeta\sMod}(Y_\la,H^q(\tu,N))
 \Longrightarrow
 \Ext^{p+q}_{\tN(\zeta)}(M(\la,\zeta),N).
\end{equation}
Here $H^q(\tu,N)$ is the full $\Z_2$-graded cohomology
of the super Chevalley--Eilenberg complex
$C^q(\tu,N)=\Hom_\C(\Lambda_{\rm s}^q\tu,N)$,
where $\Lambda_{\rm s}^q$ denotes the super exterior power
and $\Hom_\C$ includes maps of both parities. We may note that \eqref{eq::HS-standard} is the Grothendieck spectral sequence for the composition of the functor of $\tu$-invariants from $\tp\sMod$ to $\mf l_\zeta\sMod$, which preserves injective objects, with the functor $\Hom_{\mf l_\zeta\sMod}(Y_\la,-)$.

We claim that only the highest $\theta$-weight space
of $N$ contributes to \eqref{eq::HS-standard}.
By the PBW theorem, the $\theta$-weights of $N$ lie in
$\mu(\theta)-\Z_{\ge0}$, and
$N_{\mu(\theta)}\cong Y_\mu$ is annihilated by $\tu$.
Since $\tu$ has positive integral $\theta$-weights,
the weights of $C^q(\tu,N)$ lie in
$\mu(\theta)-q-\Z_{\ge0}$ for every $q\ge0$.
By the assumption on $\la(\theta)-\mu(\theta)$,
the central element $\theta-\la(\theta)$ annihilates
$Y_\la$ and acts invertibly on $H^q(\tu,N)$ for $q>0$
and on the lower $\theta$-weight subspace of $N^{\tu}$.
Hence all extension groups from $Y_\la$ to these modules vanish.
Thus $E_2^{p,q}=0$ for $q>0$, and only
$N_{\mu(\theta)}\cong Y_\mu$ contributes to the row $q=0$.
The spectral sequence therefore gives
\[
 \Ext^d_{\tN(\zeta)}(M(\la,\zeta),N)
 \cong\Ext^d_{\mf l_\zeta\sMod}(Y_\la,Y_\mu).
\]

We compute the remaining group using Kostant's
equivalence \cite{Ko78}.
When $\mu\in W_\zeta\cdot\la$, the parity shifts agree
by Lemma~\ref{lem::compatible-parity-representatives}
and can be removed. Otherwise, the central characters of $Z(\mf l_\zeta)$ are distinct and the extension groups vanish.
Together with Lemmas~\ref{lem::extfull} and
\ref{lem:central-torsion}, applied to the Whittaker category of $\mf l_\zeta$ and the generalized central-character summands
of finite-dimensional $Z(\mf l_\zeta)$-modules,
Kostant's equivalence therefore gives $\Ext^d_{\mf l_\zeta\sMod}(Y_\la,Y_\mu)
 \cong
 \Ext^d_{Z(\mf l_\zeta)}
 (\C_{\chi^{\mf l}_\la},\C_{\chi^{\mf l}_\mu}).$
Since $Z(\mf l_\zeta)$ is a polynomial algebra in
$\dim\mf h$ variables, it follows from the Koszul resolution that the asserted formula holds.

Under the additional condition on $\la$, this formula
and Theorem~\ref{main::thmA} imply that
$\Ext^d_{\tN(\zeta)}(M(\la,\zeta),S)=0$
for $d>\dim\mf h$ and every simple object $S$,
including the parity shifts $\Pi L(\mu,\zeta)$.
Induction on composition length gives
$\operatorname{pd}_{\tN(\zeta)}M(\la,\zeta)\le\dim\mf h$.
The reverse inequality follows from $\Ext^{\dim\mf h}_{\tN(\zeta)}
 (M(\la,\zeta),L(\la,\zeta))\cong\C.$
The assertion for $\Delta(\la,e)$ follows from
the exact equivalence \eqref{eq::super-Losev}.
\end{proof}

When $\zeta=0$ and $\tg=\g$, the formula $\operatorname{pd}_{\tN(\zeta)}M(\la,\zeta)=\dim\mf h$ in Theorem~\ref{thm::pd-standard} is the case of dominant Verma modules in the formula for the projective dimensions of Verma modules in the thick category $\mc O$, that is, in $\mc N(0)$, obtained in \cite[Theorem~21 and Corollary~22]{CM15b}. We refer to \cite[Section~6.9]{Hu08} and \cite[Section~3]{Maz07} for the classical results in category $\mc O$, and to \cite[Sections~5.3--5.4]{CM23} for the case of Lie superalgebras.

\begin{rem}\label{rem::pd-standard-hyp}
The hypothesis ``$\la(\theta)-\mu(\theta)\notin\Z_{<0}$ for every $\mu\in[\la]$'' in Theorem~\ref{thm::pd-standard} can only hold for typical $\la$, that is, for $\la$ with $\langle\la+\rho,\alpha\rangle\neq0$ for all isotropic $\alpha\in\Phi_\ob$. Indeed, $\mf l_\zeta=\tg_{\theta,0}$ is purely even, so $\alpha(\theta)\in\Z\setminus\{0\}$ for every $\alpha\in\Phi_\ob$. If $\langle\la+\rho,\alpha\rangle=0$ for some isotropic $\alpha\in\Phi_\ob$, then $\la-k\alpha\in[\la]$ for all $k\in\Z$ by Proposition~\ref{cor::descriptions}, and $\la(\theta)-(\la-k\alpha)(\theta)=k\alpha(\theta)$ is a negative integer for a suitable $k$.

Conversely, the hypothesis holds whenever $[\la]=W_\zeta W_\la\cdot\la$ and $\langle\la+\rho,\alpha^\vee\rangle\ge0$ for all $\alpha\in\Phi_\oa^+$ with $s_\alpha\in W_\la$. Indeed, in this case the weight $\la-w\cdot\la$ lies in $Q$ and is a non-negative real combination of roots in $\Phi_\oa^+$ for every $w\in W_\la$, while $\alpha(\theta)\ge0$ for all $\alpha\in\Phi_\oa^+$ and $(\sigma\cdot\nu)(\theta)=\nu(\theta)$ for all $\sigma\in W_\zeta$ and $\nu\in\mf h^*$. We may note that, if $\la\in\mc P$, then $[\la]\subseteq\mc P$ by Corollary~\ref{cor::N-to-O}, since $Q\subseteq\mc P$ and the dot action of $W_\zeta$ preserves $\mc P$. By Corollaries~\ref{cor::thmA-blocks} and \ref{cor::descriptions0}, the equality $[\la]=W_\zeta W_\la\cdot\la$ holds if $\tg$ is a reductive Lie algebra, and if $\la$ is typical and either $\tg=\mf{gl}(m|n)$ or $\la\in\mc P$.
\end{rem}

\appendix
\section{Homological algebra of discretely filtered rings} \label{sec::app-filtered}

The goal of this appendix is to collect the results on the homological algebra of discretely filtered algebras that are used in Sections~\ref{subsec::gldim-Uge0} and~\ref{subsec::proof-thmC} to determine the homological dimensions of finite $W$-algebras and of Whittaker categories. Throughout this appendix, unless mentioned otherwise, all algebras are assumed to be associative and unital over $\C$, and for any $\C$-algebra $A$, recall  that $\operatorname{gl{.}dim}\, A := \operatorname{gl{.}dim}(A\Mod) = \sup \{ \operatorname{pd}_{A\Mod} M \mid M \in A\Mod \}.$

\subsection{Discretely filtered algebras and good filtrations}
In this subsection, we first review some basic notions concerning discretely filtered algebras and good filtrations. We refer the reader to \cite[Chapters I--II]{LVO96} and \cite[Sections 1.6 and 7.6]{MR01} for further details.

\begin{df}\label{appB::def-filtered}
An increasing filtration $F_\bullet A = \{F_p A\}_{p \in \Z}$ on a $\C$-algebra $A$ is called a \emph{discrete positive $\C$-algebra filtration} if:
\begin{enumerate}[(i)]
\item $F_p A \subseteq F_{p+1} A$ are $\C$-subspaces for all $p \in \Z$;
\item $F_p A = 0$ for all $p < 0$, and $F_0 A = \C \cdot 1_A$;
\item $F_p A \cdot F_q A \subseteq F_{p+q} A$ for all $p, q \in \Z$;
\item $A = \bigcup_{p \ge 0} F_p A$.
\end{enumerate}
The \emph{associated graded algebra} is the $\N$-graded $\C$-algebra $\gr^F A := \bigoplus_{p \ge 0} \gr_p^F A$, where $\gr_p^F A := F_p A / F_{p-1} A$. A $\C$-algebra equipped with such a filtration is called a \emph{discretely filtered $\C$-algebra}.
\end{df}

Let $(A, F_\bullet A)$ be a discretely filtered $\C$-algebra and write $S := \gr^F A$. A \emph{filtered left $A$-module} is a left $A$-module $M$ equipped with an increasing exhaustive sequence of $\C$-subspaces $F_\bullet M = \{F_q M\}_{q \in \Z}$ such that $F_p A \cdot F_q M \subseteq F_{p+q} M$ for all $p, q \in \Z$. Its \emph{associated graded module} is the $\Z$-graded left $S$-module $\gr^F M := \bigoplus_{q \in \Z} \gr_q^F M$, where $\gr_q^F M := F_q M / F_{q-1} M$. For a vector space $V$ equipped with an increasing filtration $F_\bullet V$ and an element $v \in F_q V \setminus F_{q-1} V$, we call the image of $v$ in $F_q V / F_{q-1} V$ the \emph{symbol} of $v$. The filtration $F_\bullet M$ is called \emph{discrete} if $F_q M = 0$ for all $q \ll 0$, and it is called a \emph{good filtration} if there exist elements $m_1, \dots, m_r \in M$ and integers $k_1, \dots, k_r \in \Z$ such that $F_q M = \sum_{s=1}^r F_{q - k_s} A \cdot m_s$ for all $q \in \Z$.

\begin{lem}[{\cite[Theorem 1.6.9]{MR01}, cf.\ \cite[Lemma 7.6.11]{MR01}}]\label{appB::lem-noetherian}
Let $(A, F_\bullet A)$ be a discretely filtered $\C$-algebra such that $S = \gr^F A$ is a Noetherian ring. Then:
\begin{enumerate}[(i)]
\item $A$ is a left and right Noetherian ring.
\item A discrete filtration $F_\bullet M$ on a left $A$-module $M$ is a good filtration if and only if $\gr^F M$ is a finitely generated graded $S$-module.
\end{enumerate}
\end{lem}

\subsection{Strict filtered free resolutions}

For each $k \in \Z$, let $A[-k]$ denote the shifted filtered free left $A$-module of rank $1$ with filtration $F_q(A[-k]) := F_{q-k} A$ and canonical generator $1_{[-k]} := 1_A \in F_k(A[-k])$, so that $\gr^F(A[-k]) = S[-k]$, that is, $\gr_q^F(A[-k]) = \gr_{q-k}^F A$ for all $q\in\Z$. A morphism of filtered $A$-modules $f : M \to N$ is \emph{filtered} if $f(F_q M) \subseteq F_q N$ for all $q \in \Z$, and \emph{strict} if $f(F_q M) = \operatorname{Im}(f) \cap F_q N$ for all $q \in \Z$.

\begin{prop}[{\cite[Theorem 7.6.17]{MR01}}]\label{appB::prop-lift}
Let $(A, F_\bullet A)$ be a discretely filtered $\C$-algebra with $S = \gr^F A$ Noetherian, and let $M$ be a left $A$-module equipped with a good filtration $F_\bullet M$. Suppose that
\begin{equation}\label{appB::eq-gr-res}
0 \to \widetilde{P}_L\xrightarrow{\;\widetilde{d}_{L}\;} \widetilde{P}_{L-1} \to \cdots \to \widetilde{P}_1 \xrightarrow{\;\widetilde{d}_1\;} \widetilde{P}_0 \xrightarrow{\;\widetilde{\varepsilon}\;} \gr^F M \to 0
\end{equation}
is a graded free resolution of $\gr^F M$ over $S$, where $\widetilde{P}_i = \bigoplus_{s=1}^{b_i} S[-k_{i,s}]$. Then there exists a strict filtered free resolution of $M$ over $A$:
\begin{equation}\label{appB::eq-filt-res}
0 \to P_{L} \xrightarrow{\;d_{L}\;} P_{{L}-1} \to \cdots \to P_1 \xrightarrow{\;d_1\;} P_0 \xrightarrow{\;\varepsilon\;} M \to 0,
\end{equation}
where $P_i = \bigoplus_{s=1}^{b_i} A[-k_{i,s}]$, whose associated graded complex recovers \eqref{appB::eq-gr-res}.
\end{prop}

\subsection{Finite-dimensional modules}

Let $P_\bullet\to M$ be a strict filtered free resolution of length $L$ as in Proposition~\ref{appB::prop-lift}, with $P_i=\bigoplus_{s=1}^{b_i}A[-k_{i,s}]$. On the complex $C^\bullet:=\Hom_A(P_\bullet,A)$, we consider the increasing filtration
\[
G_rC^i:=\{f\in C^i\mid f(F_qP_i)\subseteq F_{q+r}A\ \text{for all }q\}
\cong\bigoplus_{s=1}^{b_i}F_{k_{i,s}+r}A, \text{ for }r\in\Z,
\]
which is exhaustive, bounded below in each degree and preserved by the differential. Its associated graded complex is $\gr_G C^\bullet=\Hom_S(\gr P_\bullet,S)$.

Finally, we establish the key homological calculation for finite-dimensional modules over $A$ used in Sections~\ref{subsec::gldim-Uge0} and \ref{subsec::proof-thmC}; cf.\ \cite[Chapter 2, Proposition 4.14]{Bjo79}.

\begin{prop}\label{appB::prop-step-ext}
Let $(A, F_\bullet A)$ be a discretely filtered $\C$-algebra such that $S = \gr^F A \cong \C[y_1, \dots, y_d]$ is a positively graded polynomial algebra in $d$ variables with $\deg(y_r) = m_r \ge 1$. Let $M$ be any non-zero finite-dimensional  left $A$-module with $m := \dim_\C M > 0$. Then:
\begin{enumerate}[(i)]
\item $\Ext_A^i(M, A) = 0$ for all $i \neq d$, and $\dim_\C \Ext_A^d(M, A) = \dim_\C M = m > 0$;
\item $\operatorname{pd}_{A\Mod} M = d$;
\item The finite-dimensional left $A$-module $N := \Hom_\C\big(\Ext_A^d(M, A), \C\big)$ satisfies $\Ext_A^d(M, N) \neq 0$.
\end{enumerate}
\end{prop}
\begin{proof}
Define the filtration $F_\bullet M$ on $M$ by $F_q M := M$ for $q \ge 0$ and $F_q M := 0$ for $q < 0$. Since $F_p A = 0$ for $p < 0$, $F_\bullet M$ is a discrete filtration compatible with $F_\bullet A$ satisfying $\gr_0^F M = M$ and $\gr_q^F M = 0$ for all $q \neq 0$. Thus the graded maximal ideal $S_+ = (y_1, \dots, y_d) = \bigoplus_{p \ge 1} S_p$ annihilates $\gr^F M$, so $\gr^F M \cong \C^{\oplus m}$ as a graded $S$-module, where $\C = S/S_+$ sits in degree $0$, and a $\C$-basis of $M$, placed in degree zero, generates this good filtration. Set $\ell := \sum_{r=1}^d m_r$.

Since $y_1,\dots,y_d$ is a regular sequence in $S=\C[y_1,\dots,y_d]$, it follows by \cite[Theorem 16.5(i)]{Mat89} that the Koszul complex on $y_1,\dots,y_d$ is a graded free resolution of $\C$ of length $d$, with $i$-th term of rank $\binom{d}{i}$ and top term $S[-\ell]$. Applying $\Hom_S(\_,S)$ to this resolution, we obtain the Koszul complex on $y_1,\dots,y_d$ again, with the homological degrees reversed and the internal grading shifted by $\ell$; see also \cite[Exercise 4.5.2 and Corollary 4.5.5]{W94}. Therefore, we have $\Ext_S^i(\C,S)=0$ for $i\neq d$, and $\Ext_S^d(\C,S)\cong\C[\ell]$ is concentrated in internal degree $-\ell$. By Proposition~\ref{appB::prop-lift}, the corresponding graded free resolution of $\gr^F M \cong \C^{\oplus m}$ lifts to a strict filtered resolution
\[
0 \to P_d \xrightarrow{\;d_d\;} P_{d-1} \to \cdots \to P_1 \xrightarrow{\;d_1\;} P_0 \xrightarrow{\;\varepsilon\;} M \to 0
\]
of $M$ by finitely generated free left $A$-modules with $P_i \cong A^{\oplus m\binom{d}{i}}$, so $\operatorname{pd}_{A\Mod} M \le d$. 
We now prove (i). Put $C^\bullet=\Hom_A(P_\bullet,A)$ with the increasing filtration $G$ defined above. The cohomology of its associated graded complex is zero outside degree $d$ and equals $\C^{\oplus m}[\ell]$ in degree $d$. The symbol of a cocycle in any other degree is a boundary of the associated graded complex. We can therefore subtract a coboundary with the
same symbol and repeat the argument in strictly
smaller filtration degree. Since the filtration is bounded below, this process terminates. We may therefore conclude that $H^i(C^\bullet)=0$ for $i\ne d$. The same correction in degree $d-1$ shows that the last differential is strict onto its image. Indeed, a preimage whose filtration degree exceeds that of its image can be lowered using exactness of the associated graded complex in degree $d-1$. Therefore
\[
\gr_G H^d(C^\bullet)\cong\Ext_S^d(\gr M,S)
\cong\C^{\oplus m}[\ell].
\]
Thus, $\Ext_A^d(M,A)$ has dimension $m>0$, proving (i).

 Since $\Ext_A^d(M, A) \neq 0$ and $\operatorname{pd}_{A\Mod} M \le d$, we conclude that $\operatorname{pd}_{A\Mod} M = d$, proving (ii).

It remains to prove (iii). Set $E := \Ext_A^d(M, A)$, which is a right $A$-module of dimension $m$ by (i). Therefore, $N=\Hom_\C(E,\C)$ is a left $A$-module of dimension $m$. Since each $P_i$ is a finitely generated free $A$-module and $P_{d+1} = 0$, it follows by the right exactness of $\_ \otimes_A N$ that $\Ext_A^d(M, N) \cong \Ext_A^d(M, A) \otimes_A N = E \otimes_A \Hom_\C(E, \C).$
We may note that $\Hom_\C(E \otimes_A \Hom_\C(E, \C), \C) \cong \End_{\rMod A}(E) \neq 0$. Therefore, $\Ext_A^d(M, N)\neq 0$, which proves (iii).
\end{proof}

\end{document}